\documentclass[11pt,reqno]{amsart}

\usepackage[margin=1.1in]{geometry}
\usepackage[T1]{fontenc}
\usepackage{lmodern}
\usepackage{amsmath,amssymb,amsthm,mathtools,mathrsfs,tikz}
\usepackage{xcolor}
\usepackage{microtype}
\usepackage[hidelinks]{hyperref}
\usepackage{orcidlink}
\definecolor{vegasgold}{rgb}{0.77, 0.7, 0.35}
\definecolor{darkgoldenrod}{rgb}{0.72, 0.53, 0.04}
\definecolor{gold(metallic)}{rgb}{0.83, 0.69, 0.22}

\hypersetup{
 colorlinks=true,
 linkcolor=darkgoldenrod,
 filecolor=brown,
 urlcolor=gold(metallic),
 citecolor=darkgoldenrod,
}

\usepackage{enumitem}
\usepackage[nameinlink,capitalize]{cleveref}

\numberwithin{equation}{section}

\newtheorem{theorem}{Theorem}[section]
\newtheorem{proposition}[theorem]{Proposition}
\newtheorem{lemma}[theorem]{Lemma}
\newtheorem{corollary}[theorem]{Corollary}

\newtheorem{question}[theorem]{Question}
\theoremstyle{definition}
\newtheorem{definition}[theorem]{Definition}
\newtheorem{remark}[theorem]{Remark}

\newcommand{\Q}{\mathbb Q}
\newcommand{\Z}{\mathbb Z}
\newcommand{\cO}{\mathcal O}

\newcommand{\Tr}{\operatorname{Tr}}

\author[A.~Ray]{Anwesh Ray\, \orcidlink{0000-0001-6946-1559}}
\address{Chennai Mathematical Institute, H1, SIPCOT IT Park, Siruseri, Kelambakkam 603103, Tamil Nadu, India.}
\email{anwesh@cmi.ac.in}

\DeclareMathOperator{\ord}{ord}

\DeclareMathOperator{\Span}{Span}
\DeclareMathOperator{\Gal}{Gal}

\newcommand{\F}{\mathbb F}

\usepackage{booktabs}
\newcommand{\A}{\mathbb A}

\newcommand{\Pp}{\mathbb P}
\newcommand{\LL}{\mathbb L}
\newcommand{\cD}{\mathcal D}
\newcommand{\cE}{\mathcal E}

\newcommand{\cM}{\mathcal M}
\newcommand{\Gr}{\operatorname{Gr}}
\newcommand{\Pic}{\operatorname{Pic}}
\newcommand{\Col}{\operatorname{Col}}
\newcommand{\Sym}{\operatorname{Sym}}
\newcommand{\Frob}{\operatorname{Frob}}

\newcommand{\lev}{\operatorname{lev}}
\newcommand{\Spec}{\operatorname{Spec}}

\newcommand{\Hom}{\operatorname{Hom}}
\newcommand{\circled}{\mathbin{\circ}}
\newcommand{\bfone}{\mathbf 1}

\title[Subrings of prime-power index and modular forms]
{Subrings of $\mathbb{Z}^n$ of prime-power index and modular forms}
\date{8 Nov, 2026}
\subjclass[2020]{Primary 11R45; Secondary 14G10, 14H10, 11F11}
\keywords{Subring growth, Hermite normal form, local-field comparison, elliptic curves, point counts}
\hypersetup{
 pdftitle={subrings of prime power index},
 pdfauthor={Anwesh Ray},
 pdfsubject={Finite-index subrings and local-field comparison},
 pdfkeywords={subrings, Hermite normal form, elliptic normal quartics}
}

\begin{document}

\begin{abstract}
Let $f_n(m)$ denote the number of unital subrings of index
$m$ in $\mathbb{Z}^n$, with coordinatewise multiplication, and let
$g_n(p^e)$ count those whose reduction modulo $p$ is the
diagonal copy of $\mathbb{F}_p$. Voll's uniformity question asks
whether the local subring zeta functions can be described
by a single rational function in $p$ and $p^{-s}$.
Polynomial formulas for $f_n(p^e)$ are known for $e\le9$.
We prove that neither $f_{10}(p^{17})$ nor
$g_{10}(p^{17})$ agrees with a polynomial in $p$ for all
sufficiently large primes. We introduce new geometric and cohomological methods
for this problem, moving beyond the earlier combinatorial
calculations. We compare the counts over $\mathbb{Z}_p$ and
$\mathbb{F}_p[[t]]$ and, for all sufficiently large primes,
express them as point counts on reductions of varieties
over $\mathbb{Q}$. The Grothendieck--Lefschetz trace
formula relates these counts to compactly supported
$\ell$-adic \'etale cohomology. We identify a contribution from
Tate twists of the two-dimensional Galois representation
attached to the weight-twelve cusp form $\Delta$. We show that this modular contribution does not cancel
when all parts of the count are combined. Consequently,
there is no polynomial $P\in\mathbb{Q}[X]$ such that
$f_{10}(p^{17})=P(p)$ for all but finitely many primes $p$.
This gives a negative answer to Voll's uniformity
question even when finitely many exceptional primes
are allowed.
\end{abstract}

\maketitle

\section{Introduction}

\subsection{Motivation}

Given a group, module or ring, one may ask how many
subgroups, submodules or subrings respectively it has of a fixed
finite index. Let $A$ be a ring whose additive group is free of
finite rank over $\Z$, and let $a_n$ denote the number
of unital subrings $S$ of index $[A:S]=n$. The subring zeta function of $A$ is
the Dirichlet series
\[
 \zeta_A^R(s)=\sum_{n\ge1}a_n n^{-s}.
\]
Its analytic properties can be
used to determine the growth of
$f(x):=\sum_{n\le X}a_n$, the number of such subrings
of index at most $X$. Tauberian theorems relate the poles the zeta function
to the growth of $f(x)$. Suppose that
$\zeta_A^R(s)$ has abscissa of convergence
$\alpha>0$ and extends meromorphically to a
neighbourhood of the closed half-plane
$\Re(s)\ge\alpha$, with its only pole there at
$s=\alpha$, of order $b$. Let
$c=\lim_{s\to\alpha}(s-\alpha)^b\zeta_A^R(s)$
be its leading Laurent coefficient. Then the
Ikehara--Delange Tauberian theorem implies that
\[
 f(x)
 \sim \frac{c}{\alpha(b-1)!}\,
       X^\alpha(\log X)^{b-1}
\]
as $X\rightarrow \infty$. Analogous zeta functions have been studied to study subgroup growth and submodule growth, cf.
\cite{LubotzkySegal2003,Voll2011}. The word growth series of a finitely generated
group counts its elements by word length with respect
to a fixed finite generating set
\cite{GrigorchukNagnibeda1997}. Representation zeta
functions count irreducible complex representations,
up to isomorphism, by their dimension, provided
there are only finitely many in each dimension
\cite{LarsenLubotzky2008}. Such generating functions arise naturally in number theory. The prototype is
the Dedekind zeta function of a number field $K$, whose coefficients count ideals $I$ by their norm.

The study of zeta functions associated to algebraic structures has led to many questions. Grunewald, Segal and Smith \cite[Section~3]{GSS1988} showed that local factors of
subgroup zeta functions are $p$-adic integrals, and hence rational functions of
$p^{-s}$ by the work of Denef \cite{Denef1991}. On the other hand, du Sautoy and Grunewald
\cite{duSautoyGrunewald2000} studied the analytic properties of these functions, and
Voll \cite{Voll2010,Voll2015} studied the functional equations they satisfy. A natural question arises from the study of local factors. For a fixed ring $A$, does there
exist a rational function $W(X,Y)\in\Q(X,Y)$ such
that $\zeta^R_{A,p}(s)=W(p,p^{-s})$ for every
prime $p$? When such a function exists, the
subring zeta function of $A$ is called
\emph{uniform}. For $A=\Z^n$, this question was posed explicitly by
Voll \cite[Question~3.7]{Voll2015}, and again by
Atanasov, Kaplan, Krakoff and Menzel
\cite[Question~1.12]{AKKM}.

Let
$A$ be a ring whose additive group is free of finite rank, and let $f_A(m)$ denote the
number of unital subrings of index $m$. Then
$\zeta^R_A(s)=\sum_{m\ge1}f_A(m)m^{-s}$ is the subring zeta function of $A$; since
$f_A$ is multiplicative, it is an Euler product $\prod_p\zeta^R_{A,p}(s)$. For fixed $n$, uniformity is equivalent to the assertion
that, for every $e\ge0$, there is a polynomial $P_{n,e}$ with rational coefficients for which $f_n(p^e)=P_{n,e}(p)$
for every prime $p$. Voll's uniformity question can therefore be stated as follows.
\begin{question}
For each fixed pair $(n,e)$, does there exist a polynomial
$P_{n,e}\in\Q[X]$ such that $f_n(p^e)=P_{n,e}(p)$
for every prime $p$?
\end{question}

 Work on this question has proceeded by establishing polynomial
formulas for successively larger exponents $e$. Liu \cite{Liu}
introduced a decomposition into irreducible subrings and obtained
formulas for $e\le5$. Atanasov, Kaplan, Krakoff and Menzel
\cite[Proposition~1.2 and Theorem~1.3]{AKKM} extended these
calculations to $e\le8$, correcting Liu's formula for $e=5$.
Mishra and Ray \cite[Theorem~1.4]{MishraRay} subsequently
treated $e=9$. These computations have supported the expectation that the question
has an affirmative answer. 

These arguments are combinatorial in nature. Liu \cite{Liu}
represents each finite-index additive subgroup of $\Z^n$ by its
unique Hermite normal form matrix, whose columns form a basis
of the subgroup. The product of the diagonal entries is the
index. Thus, for index $p^e$, the diagonal entries are powers
of $p$ whose exponents sum to $e$. There are finitely many
possible diagonals, and for each diagonal the remaining matrix
entries lie in prescribed finite ranges. To determine which matrices give subrings, one checks that
the subgroup contains the identity and that the coordinatewise
product of every pair of columns is an integer linear
combination of the columns.

Isham
\cite{Isham} proves that
the number of matrices satisfying any one multiplication condition
is polynomial in $p$. Here a multiplication condition requires
the coordinatewise product of two columns to belong to the lattice
spanned by the columns. Isham's calculations also illustrate a
difficulty with imposing several multiplication conditions
simultaneously. In \cite{IshamLowerBounds}, Isham obtains explicit lower bounds
for $f_n(p^e)$ valid for $e\ge n-1$. Using constructions of
Brakenhoff, she improves the earlier general lower bounds for
the number of subrings of index at most $X$ when $n\ge7$,
and derives consequences for the convergence of the associated
zeta functions.

A subring of $\Z^n$ of $p$-power index is called
\emph{irreducible} if every element has all its coordinates
congruent modulo $p$. Let $g_n(p^e)$ count the irreducible
subrings of index $p^e$. Liu \cite[Theorem~3.4]{Liu} proves
that every subring of $p$-power index decomposes uniquely
as a product of irreducible subrings on disjoint blocks
of coordinates. Liu also proves the formula
\[f_n(p^e)=\sum_{j=1}^{n}\binom{n-1}{j-1}
\sum_{i=0}^{e}g_j(p^i)f_{n-j}(p^{e-i}),\]
where $f_0(1)=1$ and $f_0(p^e)=0$ for $e>0$.
Since the term with $j=n$ is $g_n(p^e)$, induction on $n$
shows that polynomiality of all the counts $f_n(p^e)$
is equivalent to polynomiality of all the irreducible
counts $g_n(p^e)$.

\subsection{Main results}

Our main result gives a negative answer to Voll's question
even when finitely many exceptional primes are allowed.

\begin{theorem}\label{thm:total-main}
The following assertions hold.
\begin{enumerate}[label=\textup{(\roman*)}]
\item No polynomial $P\in\Q[T]$ satisfies
$g_{10}(p^{17})=P(p)$ for every sufficiently large prime $p$.
\item No polynomial $P\in\Q[T]$ satisfies
$f_{10}(p^{17})=P(p)$ for every sufficiently large prime $p$.
\end{enumerate}
\end{theorem}

The obstruction can stated more precisely. For a composition
$\alpha=(\alpha_1,\ldots,\alpha_{n-1})$ of $e$, let $g_\alpha(p)$ count the
irreducible subrings whose column Hermite normal form has diagonal
$(p^{\alpha_1},\ldots,p^{\alpha_{n-1}},1)$. By uniqueness of the normal form,
$g_n(p^e)$ is the sum of $g_\alpha(p)$ over all such compositions.

\begin{theorem}\label{thm:main}
Let $n=10$ and $\alpha_0=(3,3,2,2,2,2,1,1,1)$. There is no polynomial
$P\in\Q[T]$ for which $g_{\alpha_0}(p)=P(p)$ for every sufficiently large prime
$p$.
\end{theorem}

We obtain the following result for subring zeta functions.

\begin{corollary}\label{cor:nonuniform-local-zeta}
There is no rational function $W(X,Y)\in\Q(X,Y)$ such that
$\zeta^R_{\Z^{10},p}(s)=W(p,p^{-s})$ for every sufficiently large prime $p$.
\end{corollary}

\subsection{Methodology}

The key idea is to study the counting problem over $\F_p[[t]]$.
For fixed $n$ and $e$, we prove that, for all sufficiently large
primes $p$, the counts $f_n(p^e)$ and $g_n(p^e)$ agree with the
corresponding counts of unital $\F_p[[t]]$-subalgebras of
$\F_p[[t]]^n$ (see Section~\ref{sec:comparison}). Every such subalgebra contains $t^e\F_p[[t]]^n$, so
it is determined by its image in the finite-dimensional algebra
$(\F_p[t]/(t^e))^n$. Containment of the identity, stability under
multiplication by $t$, and closure under coordinatewise
multiplication give polynomial conditions on this image.
Thus there are schemes over $\Z$ whose
$\F_p$-points give the counts $f_n(p^e)$ and $g_n(p^e)$. Their reduced generic
fibers are varieties over $\Q$, which we study using cohomology. For a variety $X/\Q$ and a prime $\ell$, the compactly supported
\'etale cohomology groups $H_c^i(X_{\overline\Q},\Q_\ell)$
are finite-dimensional vector spaces with a continuous action
of $G_\Q=\operatorname{Gal}(\overline\Q/\Q)$. These Galois
representations determine the point counts. Indeed, if
$\mathscr X$ is a model over $\Z[1/N]$, then, after enlarging
$N$, the Grothendieck--Lefschetz trace formula gives
\[
 \#\mathscr X(\F_p)
 =\sum_i(-1)^i
 \operatorname{Tr}\!\left(
 \operatorname{Frob}_p\mid
 H_c^i(X_{\overline\Q},\Q_\ell)\right)
\]
for $p\nmid N\ell$, where $\operatorname{Frob}_p$ denotes
geometric Frobenius; see \cite[\S29]{MilneLEC}.

Let $\chi_\ell:G_\Q\to\Z_\ell^\times$ be the
$\ell$-adic cyclotomic character, defined by
$\sigma(\zeta)=\zeta^{\chi_\ell(\sigma)}$ for every root
of unity $\zeta$ of $\ell$-power order. The one-dimensional
representation $\Q_\ell(r)$ has Galois action given by
$\chi_\ell^r$. Since
$\chi_\ell(\operatorname{Frob}_p)=p^{-1}$ for geometric
Frobenius at $p\ne\ell$, its action on $\Q_\ell(-r)$
is multiplication by $p^r$.  We call $X$ Tate if each of its compactly supported
cohomology groups has a filtration whose successive quotients
are Tate representations. Its point count is then polynomial
in $p$. For the counting problem, however, it is the alternating
sum of the cohomology groups that matters and contributions in
even and odd degrees may cancel. We show that there is a non-Tate contribution that
survives this alternating sum.

The relevant representation comes from the weight-twelve cusp
form $\Delta(q)=\sum_{m\ge1}\tau(m)q^m$. Its associated
Galois representation $S_{12,\ell}$ has dimension two and
geometric-Frobenius trace $\tau(p)$ (see \cite{Deligne}).
It is irreducible, so it cannot be built from one-dimensional
Tate representations. The same holds for each Tate twist
$S_{12,\ell}(-r)=S_{12,\ell}\otimes\Q_\ell(-r)$, whose
Frobenius trace is $p^r\tau(p)$.

These representations enter through a locus describing smooth
genus-one curves with ten marked points, a degree-four line
bundle, and a section nonzero at the markings. Its cohomology contains
the modular contribution associated to $\Delta$, as described
by Eichler--Shimura theory and Getzler's calculation
\cite{Deligne,Getzler99}. This is the crucial ingredient that shows that the point counts are not eventually polynomial.

\subsection{Organization of the paper}

Section~\ref{sec:prelim} is preliminary in nature and recalls basic combinatorial results and the relationship with the subring zeta function. The lattice reductions and
cohomological tools introduced here will be used throughout the article. We discuss Galois representations on the \'etale cohomology of a variety and its compactly supported Euler classes in the K group of representations. This trace of the geometric Frobenius at $p$ on this class gives the number of $\mathbb{F}_p$-points on the variety. Section~\ref{sec:hnf} expresses the subring conditions
as congruences on the entries of Hermite normal form matrices.
Separating the matrices according to their diagonals gives
the counts $g_\alpha(p)$. We first study the composition
$\alpha_0=(3,3,2,2,2,2,1,1,1)$, before returning to the
full irreducible count. Section~\ref{sec:comparison} proves that, for each fixed
diagonal $\alpha$, the counts over $\Z_p$ and $\F_p[[t]]$ agree
for all sufficiently large primes. We express both counts
as local integrals defined by polynomial valuation conditions
and use resolution of singularities to compare them.
The passage to $\F_p[[t]]$ is crucial since it allows us to describe $f_n(p^e)$ and $g_n(p^e)$ as $\mathbb{F}_p$-point counts on varieties which depend only on $n$ and $e$.

Section~\ref{sec:eqchar} constructs the parameter space
for the Hilbert normal form diagonal $\alpha_0$. There is a natural
$\mathbb G_m$-action on this space. We consider the fixed locus of
this action. Its points correspond to graded subalgebras,
which have the form
$k\bfone\oplus tU\oplus t^2V\oplus t^3k[[t]]^{10}$. Here $\bfone\in U\subseteq V\subseteq k^{10}$,
with $\dim U=4$ and $\dim V=8$. The product of two
degree-one terms must belong to the degree-two part,
so every coordinatewise product of vectors in $U$
must lie in $V$. 

Section~\ref{sec:elliptic} explains how elliptic curves arise
from these flags. The ten coordinate evaluations on $U$
define ten points in $\Pp^3$. If the quadratic forms vanishing at the ten points form
a two-dimensional space, their
common zero locus is the intersection of two quadric surfaces. When smooth,
$C$ is a genus-one curve equipped with a degree $4$ line bundle.
Varying the degree-four line bundle amounts to choosing
an additional point on the curve. When this point is
distinct from the ten markings, the resulting data are
parametrized by $\cM_{1,11}$, the space of smooth genus-one
curves with eleven ordered distinct marked points.
Its cohomology contains a two-dimensional Galois
representation associated to the modular form $\Delta$.
The trace of geometric Frobenius at $p$ on this
representation is the Fourier coefficient $\tau(p)$.
This explains how the coefficients of $\Delta$ enter
our point counts.

Section~\ref{sec:boundary} studies the part of the fixed
locus outside the smooth elliptic-curve locus described
above. This includes configurations where some of the
ten points coincide, where the quadrics fail to cut out
a smooth curve, or where the points satisfy more than
two independent quadratic relations. We show that the compactly supported Euler class of this
boundary has no contribution from any Tate twist of the
representation attached to $\Delta$. It therefore cannot
cancel the modular contribution from the smooth
elliptic-curve locus.

In Section~\ref{sec:final}, we introduce the linear
functional $\varepsilon_{12}$. On the compactly supported
Euler class, it counts each copy of a Tate twist of the
representation attached to $\Delta$ with sign $+1$ in
even degree and $-1$ in odd degree, ignoring all other
irreducible Galois constituents. Since every twist is
counted equally, its value is unchanged by Tate twisting.

Write $X$ for the parameter variety and $F$ for its
$\mathbb G_m$-fixed locus. The complement $X\setminus F$
admits a finite partition into locally closed subsets
$\mathbb G_m\times Y_i$. Since $[\mathbb G_m]=\LL-1$,
where $\LL=[\A^1]$, this gives
$[X]=[F]+(\LL-1)[Y]$ for a suitable variety $Y$.
Multiplication by $\LL$ becomes Tate twisting in
cohomology, so the second term has zero
$\varepsilon_{12}$ value. Sections~\ref{sec:elliptic}
and~\ref{sec:boundary} show that the smooth elliptic-curve
locus in $F$ contributes $56$, while its complement
contributes zero. Thus
$\varepsilon_{12}(\chi_c^\ell(X))
=\varepsilon_{12}(\chi_c^\ell(F))=56$.
Since an eventual polynomial point count would force
this value to vanish, this proves Theorem~\ref{thm:main}.

To study the full irreducible count, we construct a
projective parameter space containing every HNF diagonal
of the given rank and index. Its $\mathbb G_m$-fixed
points are graded subalgebras, described by nested
subspaces specifying the coefficients allowed at
successive powers of $t$. In rank ten and colength
seventeen, the scalar degree-zero part contributes
nine to the colength. The remaining codimensions sum
to eight, so their nonincreasing sequences are indexed
by the twenty-two partitions of eight. The partition
$(6,2)$ gives the flag incidence variety already studied.
Section~\ref{total:sec-profiles} treats the other
twenty-one possibilities and shows that each has zero
$\varepsilon_{12}$ contribution. The value $56$ therefore
survives in $g_{10}(p^{17})$, proving
Theorem~\ref{thm:total-main}\textup{(i)}.

Section~\ref{total:sec-low-rank} establishes the corresponding
vanishing results in lower ranks, which are needed for
Liu's decomposition into irreducible subrings.
Finally, Section~\ref{total:sec:ordinary} passes from
irreducible subrings to all subrings counted by
$f_{10}(p^{17})$. If a subring splits into two or more
irreducible factors, each factor involves at most nine
coordinates. The exponents of their indices add up to
seventeen, so at most one factor can have index
$p^a$ with $a\ge9$. All the other factors fall within
the range covered by the known polynomial formulas.
We combine these formulas with the lower-rank results
to show that the subrings which split contribute zero
to $\varepsilon_{12}$. Adding them to the irreducible
count proves Theorem~\ref{thm:total-main}\textup{(ii)}.

\subsection{Further questions}

The failure of polynomiality raises the question of how
the functions $f_n(p^e)$ can be described more precisely.
For the case considered here, can one find polynomials
$P,Q\in\Q[X]$ such that
$f_{10}(p^{17})=P(p)+Q(p)\tau(p)$ for all sufficiently
large primes $p$? Our results do not establish such a
formula. The functional $\varepsilon_{12}$ records the
total signed multiplicity of the Tate twists of
$S_{12,\ell}$, but does not determine their individual
multiplicities or exclude other non-Tate constituents.

More generally, one can ask which modular forms occur
as $n$ and $e$ vary. Can the functions $f_n(p^e)$ be
expressed using polynomials in $p$ and Fourier coefficients
of a finite number of modular forms? The marked elliptic curves appearing
here explain the contribution of $\Delta$. It would be
interesting to identify other geometric configurations
that produce further modular forms. One should also
ask whether modular forms suffice to describe these
counts, or whether larger values of $n$ and $e$ involve
Galois representations arising from other motives.

Similar questions can be posed for a wider range of
algebraic structures. Examples include finite-index
subrings of other rings whose additive groups are free
of finite rank, orders in number fields, and finite-index
subalgebras or ideals of Lie rings. There are already
examples relating local normal-subgroup zeta functions
of nilpotent groups to point counts on elliptic curves;
see \cite[Theorem~1.1]{duSautoy2002}.
\subsection*{Declarations}
\begin{description}
     \item[Conflict of interest] There is no conflict of interest to report.
    \item[Availability of data and materials] No data was generated or analyzed in obtaining the results in this article.
    \item[Funding] No funding was received during the preparation of this article.
    \item[Use of artificial intelligence]
The author used ChatGPT 6.1 Sol as an exploratory tool to study related papers and to assist in correcting mistakes in the article. It was not used to assist in writing the paper or in proving the results.
\end{description}

\section{Preliminaries}\label{sec:prelim}
In this section, we discuss preliminary notions and set up notation which will be used throughout the article.
\subsection{Combinatorial preliminaries on subrings of $\Z^n$}

Given a commutative ring $A$, multiplication on $A^n$ is coordinatewise:
\[
 (x_1,\ldots,x_n)\circled(y_1,\ldots,y_n)
 =(x_1y_1,\ldots,x_ny_n).
\]
All subrings contain the identity $\bfone=(1,\ldots,1)$. For submodules $U,V$ of $A^n$, let $U\circled V$ be the submodule spanned by $u\circ v$ where $u\in U$ and $v\in V$, and write $U^{\circled2}=U\circled U$.

Let $f_n(m)$ count the subrings $R\subseteq\Z^n$ with
$\#(\Z^n/R)=m$. Associated with this arithmetical function is the zeta subring zeta function
\[
 \zeta_{\Z^n}^{R}(s)=\sum_{m\ge1}f_n(m)m^{-s}.\]Given a prime number $p$, let
 \[Z_{n,p}(T)=\sum_{e\ge0}f_n(p^e)T^e,\]and set
\[\zeta_{\Z^n,p}^{R}(s)=Z_{n,p}(p^{-s}).
\]
It is easy to see that the function $f_n$ is multiplicative. Hence
\[
 f_n(m)=\prod_{p\mid m}f_n(p^{v_p(m)})\] and consequently,\[\zeta_{\Z^n}^{R}(s)=\prod_p\zeta_{\Z^n,p}^{R}(s).
\]
For $n\ge2$, the series and product converge absolutely when
$\Re(s)>n-1$. To see this, each $R$ contains $\Z\bfone$, and
$R/\Z\bfone$ has index $m$ in
$\Z^n/\Z\bfone\simeq\Z^{n-1}$. If $a_{n-1}(m)$ counts all
subgroups of this index, then $f_n(m)\le a_{n-1}(m)$ and
\[
 \sum_{m\ge1}f_n(m)m^{-\sigma}
 \le\sum_{m\ge1}a_{n-1}(m)m^{-\sigma}
 =\prod_{j=0}^{n-2}\zeta(\sigma-j)<\infty
\]
for $\sigma>n-1$. We refer to \cite[Section~1.1, equation~(1.2)]{AKKM} for further details. For $n=1$ the
subring zeta function is $1$.

Let $\cO$ be a discrete valuation ring with uniformizer $\varpi$
and residue field $k=\cO/(\varpi)$. We set $q=\#k$. The main examples that we work with in this paper are $\Z_p$ and $k[[t]]$.
A full $\cO$-lattice $L\subseteq\cO^n$ is a free rank-$n$
submodule with finite-length quotient. Its colength is then defined to be $\operatorname{length}_{\cO}(\cO^n/L)$. A quotient of length $e$
has $e$ composition factors isomorphic to $k$, its
cardinality is $q^e$. A full unital $\cO$-subalgebra of $\cO^n$ is a full lattice containing
$\bfone$, which is closed under multiplication. Such an algebra is said to be \emph{irreducible}
if its image
\[
 \overline R=(R+\varpi\cO^n)/\varpi\cO^n\subseteq k^n
\]
is $k\bfone$. Let $g_n(p^e)$ be the number of index-$p^e$ irreducible unital full $\Z_p$-subalgebras of $\Z_p^n$.

\begin{lemma}\label{lem:direct-lattice-reduction}
Let $\cO$ be a discrete valuation ring with uniformizer $\varpi$
and residue field $k$. Set
\[
 N=\{(x_1,\ldots,x_{n-1},0):x_i\in\cO\}\subseteq\cO^n.
\]
The assignment
\[
 M\longmapsto R_M=\cO\bfone\oplus\varpi M
\]
is a bijection between full lattices $M\subseteq N$ satisfying
\[
 \varpi(M\circled M)\subseteq M
\]
and irreducible full unital $\cO$-subalgebras of $\cO^n$.
Its inverse is
\[
 R\longmapsto M_R=\{x\in N:\varpi x\in R\}.
\]
For corresponding $M$ and $R$, we have
\[
 \operatorname{length}_{\cO}(\cO^n/R)
 =n-1+\operatorname{length}_{\cO}(N/M).
\]
\end{lemma}

\begin{proof}
The proof of this result is straightforward and is thus ommitted. 
\end{proof}

\begin{lemma}\label{lem:two-layer-lattices}
Let $N=\cO^m$ and let $M$ be a lattice with
$\varpi^2N\subseteq M\subseteq N$. Let $U$ and $V$ be the $k$-vector spaces defined by
\[
 U=(M+\varpi N)/\varpi N\] and \[V=\{\bar x\in N/\varpi N:\varpi x\in M\}.
\]
Then $U\subseteq V$, and, for $r=\dim U$ and $s=\dim V$,
\[
 \operatorname{length}_{\cO}(N/M)=2m-r-s.
\]
Fix a flag $U\subseteq V\subseteq k^m$, with $\dim U=r$
and $\dim V=s$. Choose a basis of $k^m$ whose first $r$
vectors span $U$ and whose first $s$ vectors span $V$, and
choose lifts of these basis vectors to $N$.

These choices give a bijection between the lattices
$\varpi^2N\subseteq M\subseteq N$ inducing this flag and
\[
 \operatorname{Hom}_k(U,k^m/V).
\]
This vector space has dimension $r(m-s)$. Hence,
exactly $q^{r(m-s)}$ lattices induce the prescribed flag.

The multiplication condition depends only on the flag. Indeed, we have that $\varpi(M\circled M)\subseteq M$ if and only if $ U^{\circled2}\subseteq V$. Thus all $q^{r(m-s)}$ lattices satisfy this condition when
$U^{\circled2}\subseteq V$, and none do otherwise.
\end{lemma}

\begin{proof}
The containment $\varpi^2N\subseteq M$ makes $V$ well defined,
and $\varpi M\subseteq M$ gives $U\subseteq V$. In the short exact sequence
\[
 0\longrightarrow\varpi N/(M\cap\varpi N)
 \longrightarrow N/M\longrightarrow N/(M+\varpi N)
 \longrightarrow0,
\]
we have that 
\[\dim_k \varpi N/(M\cap\varpi N)=m-s\] and 
\[\dim_k N/(M+\varpi N)=m-r.\]
This proves the length formula.

Choose a basis $u_1,\ldots,u_r$ of $U$, extend it to bases of
$V$ and $k^m$, and lift this basis to $N$. Every desired lattice
contains
$K=\{\varpi x:\bar x\in V\}$ and is generated modulo $K$ by $\widetilde u_i+\varpi a_i$ for $1\le i\le r$. Because $U\subseteq V$, multiplying these generators by $\varpi$
gives elements of $K$. Thus the residues of $a_i$ in $k^m/V$
are arbitrary and determine the lattice uniquely: differences of
two lifts of the same $u_i$ belong to $M\cap\varpi N$, whose image
is $\varpi V$ modulo $\varpi^2N$. These $r$ residues give the
stated parameter space.

Finally, $\varpi z\in M$ is equivalent to $\bar z\in V$ for
$z\in N$. Apply this to products of elements of $M$, whose
reductions fill $U$, to obtain the closure criterion.
\end{proof}

\subsection{Grothendieck groups and Euler characteristics}

A $k$-variety is a reduced separated scheme of finite type over $k$.
When a scheme $X$ over $k$ is not reduced, we replace it by its
reduced scheme before taking its variety $X^{\text{red}}$. Let $K_{\mathrm{var},k}=K_0(\operatorname{Var}_k)\otimes_{\Z}\Q$ be the Grothendieck $\Q$-algebra of $k$-varieties. It is generated
by isomorphism classes $[X]$, subject to the relation
\[
 [X]=[Z]+[X\setminus Z]
\]
where $Z\subseteq X$ is a closed subvariety.
Multiplication is defined by $[X][Y]=[X\times_kY]$, and the
identity $1=[\Spec k]$. A finite stratification of $X$ is a
decomposition $X=\bigsqcup_iX_i$ into locally closed subvarieties.
Applying the relation successively gives $[X]=\sum_i[X_i]$.

Write $\A^a_k$ for affine $a$-space, $\Pp^a_k$ for projective
$a$-space, and $\mathbb G_m=\A^1_k\setminus\{0\}$. We set $\LL=[\A^1_k]$. The decomposition of projective space into affine spaces gives
\[
 [\A^a_k]=\LL^a,\qquad [\mathbb G_m]=\LL-1\quad\text{and}\quad
 [\Pp^a_k]=1+\LL+\cdots+\LL^a.
\]
If $k=\F_q$, the rational point count defines a ring homomorphism $K_{\mathrm{var},\F_q}\rightarrow\Q$
defined by $[X]\mapsto\#X(\F_q)$.

Fix a prime $\ell$ and set $G_\Q=\Gal(\overline\Q/\Q)$.
A continuous $\ell$-adic representation of $G_\Q$ is a
finite-dimensional $\Q_\ell$-vector space $V$ with a continuous
homomorphism $G_\Q\to\operatorname{GL}(V)$. We use the rational
Grothendieck ring
\[
 K_\ell=
 K_0(\operatorname{Rep}^{\mathrm{cont}}_{\Q_\ell}(G_\Q))
       \otimes_{\Z}\Q.
\]
Its defining relations are
\[
 [V]=[V']+[V'']\] for every short exact sequence \[0\longrightarrow V'\longrightarrow V
                   \longrightarrow V''\longrightarrow0,
\]
and its multiplication is induced by tensor product. A simple constituent of a representation means a simple quotient in a
composition series. Its multiplicity is independent of the series,
by the Jordan--H\"older theorem. The class of a representation records
these multiplicities, and a virtual class records their signed
multiplicities.

For a variety $X/\Q$, each compactly supported cohomology group
$H_c^i(X_{\overline\Q},\Q_\ell)$ is such a representation.
We define
\[
 \chi_c^\ell(X)=
 \sum_i(-1)^i[H_c^i(X_{\overline\Q},\Q_\ell)]\in K_\ell.
\] This induces a ring homomorphism
\[
 \chi_c^\ell:K_{\mathrm{var},\Q}\longrightarrow K_\ell.
\]
Indeed, for $Z\subseteq X$ closed, the compact-support
localization long exact sequence
\cite[Chapter~III, (1.30)]{MilneEtale} gives
\[
 \chi_c^\ell(X)=\chi_c^\ell(Z)+\chi_c^\ell(X\setminus Z).
\]
The compact-support K\"unneth formula
\cite[Chapter~VI, Section~8]{MilneEtale} gives
\[
 \chi_c^\ell(X\times Y)=\chi_c^\ell(X)\chi_c^\ell(Y).
\]
The localization sequence for
$\A^1_\Q=\Pp^1_\Q\setminus\{\infty\}$ gives
\[
 H_c^i(\A^1_{\overline\Q},\Q_\ell)\simeq
 \begin{cases}
  \Q_\ell(-1),&i=2,\\
  0,&i\ne2,
 \end{cases}
\]
as $G_\Q$-representations; see
\cite[Chapter~III, (1.30)]{MilneEtale} and
\cite[Theorem~23.2]{MilneLEC}. Since degree two contributes with positive sign,
\[
 \chi_c^\ell(\LL)=[\Q_\ell(-1)].
\]For ease of notation, we also set $\LL:=[\Q_\ell(-1)]$. The one-dimensional
objects $\Q_\ell(-r)$ and $\Q(-r)$, for $r\in\Z$, are called
Tate objects. A variety is said to be Tate if every simple
constituent of every $H_c^i$ is a Tate object. A \emph{virtual
Tate class} $P(\LL)$ is a finite rational linear combination of Tate
classes:
\[P(\LL)=\sum_{i=0}^N a_i \LL^i.\] Here, $P(X)$ denotes the polynomial $\sum_{i=0}^N a_i X^i\in \Q[X]$.

The Grothendieck--Lefschetz trace formula relates compactly
supported cohomology to point counts. Let $X$ be a variety over
$\F_q$, where $q$ is a power of a prime different from $\ell$,
and write $\overline X=X\times_{\F_q}\overline{\F}_q$. Then
\[
 \#X(\F_q)=\sum_i(-1)^i
 \Tr\bigl(\Frob_q\mid H_c^i(\overline X,\Q_\ell)\bigr);
\]
see \cite[Theorem~29.8]{MilneLEC}. Here $\Frob_q$ denotes
geometric Frobenius, the inverse of the automorphism
$x\mapsto x^q$ of $\overline{\F}_q$. Arithmetic Frobenius acts
on $\Q_\ell(1)$ by $q$, so geometric Frobenius acts on
$\Q_\ell(-r)$ by $q^r$. Consequently, the trace of geometric
Frobenius on a virtual Tate class $P(\LL)$ is $P(q)$. A virtual Euler class is an alternating sum of cohomology groups. Consequently, an equality $\chi_c^\ell(X)=P(\LL)$ does not by itself say that each $H_c^i(X_{\overline\Q},\Q_\ell)$ has only Tate constituents, since constituents in adjacent degrees may cancel. We distinguish this assertion from the stronger statement that $X$ is Tate.

For a variety $X/\Q$, choose a model $\mathscr X$ over
$\Z[1/N]$. After increasing $N$, base change for compactly
supported cohomology gives
\[
 \#\mathscr X(\F_p)
 =\Tr\bigl(\Frob_p\mid\chi_c^\ell(X)\bigr)
\]
where $p\nmid N\ell$; see \cite{SGA4half}. The trace on a virtual representation
is defined by extending the usual trace linearly.
\par
The Hodge Euler class on the other hand is defined as
\[\chi_c(X)=\sum_i(-1)^i[H_c^i(X(\mathbb C),\Q)]\] in the
Grothendieck ring of rational mixed Hodge structures. Additivity and
the K\"unneth formula make this a ring homomorphism, just as above;
see \cite{DeligneHodgeII,DeligneHodgeIII}. We refer to this homomorphism
and to $\chi_c^\ell$ as the two \emph{realizations}. The terminology ``in both
realizations'' means one assertion about mixed Hodge structures and a
second assertion about $G_\Q$-representations. In these rings, $\LL$
denotes $[\Q(-1)]$ and $[\Q_\ell(-1)]$, respectively.

\section{Hermite normal forms}\label{sec:hnf}

We abbreviate the Hermite Normal form of a lattice by HNF. We always use the column convention, i.e., the columns form a basis of the lattice, and the entries in row $i$ above the diagonal are reduced modulo the $i$th diagonal entry.

\begin{lemma}
\label{lem:DVR-HNF}
Let $\cO$ be a discrete valuation ring with uniformizer $\varpi$.
For each $a\ge0$, fix a set $\mathcal R_a\subseteq\cO$ of
representatives for $\cO/\varpi^a\cO$, with
$\mathcal R_0=\{0\}$. Every full lattice $L\subseteq\cO^m$
has a unique basis matrix of the form
\[
 A=
 \begin{pmatrix}
  \varpi^{e_1}&a_{12}&\cdots&a_{1m}\\
  0&\varpi^{e_2}&\cdots&a_{2m}\\
  \vdots&\ddots&\ddots&\vdots\\
  0&\cdots&0&\varpi^{e_m}
 \end{pmatrix},
\]
where $e_i\ge0$ and $a_{ij}\in\mathcal R_{e_i}$ for $i<j$. Here the columns of $A$ form an $\cO$-basis of $L$, so
$L=A\cO^m$. Moreover,
\[
 \operatorname{length}_{\cO}(\cO^m/L)=e_1+\cdots+e_m.
\]
\end{lemma}

\begin{proof}
The normal-form assertion follows from the Hermite normal form
theorem over a principal ideal domain; see
\cite[Chapter~5, Theorems~2.9 and~2.13]{AdkinsWeintraub}.
The colength formula follows from
\[
 \operatorname{length}_{\cO}(\cO^m/A\cO^m)
 =\operatorname{ord}_{\varpi}(\det A)
 =\sum_{i=1}^m e_i.
\]
\end{proof}

The exponents $e_i$ need not be increasing and are not, in general, the Smith exponents of $L$. The HNF basis is unique after fixing the representative sets $\mathcal R_a$; it is this uniqueness that prevents different bases from being counted as different lattices. Over $\Z$, every full lattice $L\subseteq\Z^m$ is represented uniquely by an HNF matrix
\[
 A=
 \begin{pmatrix}
  a_1&b_{12}&\cdots&b_{1m}\\
  0&a_2&\cdots&b_{2m}\\
  \vdots&\ddots&\ddots&\vdots\\
  0&\cdots&0&a_m
 \end{pmatrix},
\]
 where $a_i>0$, $0\le b_{ij}<a_i$ for $i<j$.
Its columns generate $L$, and
\[
 [\Z^m:L]=\det A=a_1\cdots a_m.
\]
If this index is $p^e$, each diagonal entry is a power of $p$.
We may therefore write $a_i=p^{\alpha_i}$, where
$\alpha_i\ge0$ and $\alpha_1+\cdots+\alpha_m=e$.

Let $R\subseteq\Z^n$ be an irreducible subring of $p$-power index. In this integral setting, irreducibility means that the image of $R$ in $\F_p^n$ is $\F_p\bfone$.

Since the identity belongs to $R$, its projection to the last coordinate
is all of $\Z$. Thus $a_n=1$. Every preceding basis vector has last coordinate
zero. By irreducibility, all coordinates of each such vector are divisible by
$p$.  Hence $a_i=p^{\alpha_i}$ with $\alpha_i\ge1$ for $i<n$.
The last column is $\bfone$ and  consequently the
HNF matrix has the form
\begin{equation}\label{eq:general-HNF}
 A=
 \begin{pmatrix}
 p^{\alpha_1}&pa_{12}&\cdots&pa_{1,n-1}&1\\
 0&p^{\alpha_2}&\cdots&pa_{2,n-1}&1\\
 &&\ddots&\vdots&\vdots\\
 0&\cdots&0&p^{\alpha_{n-1}}&1\\
 0&\cdots&0&0&1
 \end{pmatrix},
\end{equation}
where $0\le a_{ij}<p^{\alpha_i-1}$. It is a subring
precisely when the product of every pair of basis columns belongs to
the lattice. 
\begin{definition}
Let $p$ be a prime and let
$\alpha=(\alpha_1,\ldots,\alpha_{n-1})$ be a composition of
$e$ into $n-1$ positive parts. Define $g_\alpha(p)$ to be
the number of matrices
\[
 A=
 \begin{pmatrix}
 p^{\alpha_1}&pa_{12}&\cdots&pa_{1,n-1}&1\\
 0&p^{\alpha_2}&\cdots&pa_{2,n-1}&1\\
 \vdots&\ddots&\ddots&\vdots&\vdots\\
 0&\cdots&0&p^{\alpha_{n-1}}&1\\
 0&\cdots&0&0&1
 \end{pmatrix},
\]
with $a_{ij}\in\Z$ and $0\le a_{ij}<p^{\alpha_i-1}$, whose columns $v_1,\ldots,v_n$ satisfy $v_i\circled v_j\in A\Z^n$
for $1\le i\le j\le n-1$. Since $v_n=\bfone$, products involving the last column
already belong to $A\Z^n$.
\end{definition}
Extension of scalars $L\mapsto L\otimes_\Z\Z_p$ gives a
bijection between lattices of $p$-power index in $\Z^n$
and full lattices in $\Z_p^n$.

We now fix $\alpha_0=(3,3,2,2,2,2,1,1,1)$ and note that $\sum_i\alpha_{0,i}=17$. The corresponding matrix is
\begin{equation}\label{eq:alpha0-matrix}
 A=
 \begin{pmatrix}
 p^3&pa_{12}&pa_{13}&pa_{14}&pa_{15}&pa_{16}&pa_{17}&pa_{18}&pa_{19}&1\\
 0&p^3&pa_{23}&pa_{24}&pa_{25}&pa_{26}&pa_{27}&pa_{28}&pa_{29}&1\\
 0&0&p^2&pa_{34}&pa_{35}&pa_{36}&pa_{37}&pa_{38}&pa_{39}&1\\
 0&0&0&p^2&pa_{45}&pa_{46}&pa_{47}&pa_{48}&pa_{49}&1\\
 0&0&0&0&p^2&pa_{56}&pa_{57}&pa_{58}&pa_{59}&1\\
 0&0&0&0&0&p^2&pa_{67}&pa_{68}&pa_{69}&1\\
 0&0&0&0&0&0&p&0&0&1\\
 0&0&0&0&0&0&0&p&0&1\\
 0&0&0&0&0&0&0&0&p&1\\
 0&0&0&0&0&0&0&0&0&1
 \end{pmatrix}.
\end{equation}
Dividing the first nine columns of $A$ by $p$ and deleting
the last row gives
\begin{equation}\label{eq:d-vector}
 B=
 \begin{pmatrix}
 p^2&a_{12}&a_{13}&a_{14}&a_{15}&a_{16}&a_{17}&a_{18}&a_{19}\\
 0&p^2&a_{23}&a_{24}&a_{25}&a_{26}&a_{27}&a_{28}&a_{29}\\
 0&0&p&a_{34}&a_{35}&a_{36}&a_{37}&a_{38}&a_{39}\\
 0&0&0&p&a_{45}&a_{46}&a_{47}&a_{48}&a_{49}\\
 0&0&0&0&p&a_{56}&a_{57}&a_{58}&a_{59}\\
 0&0&0&0&0&p&a_{67}&a_{68}&a_{69}\\
 0&0&0&0&0&0&1&0&0\\
 0&0&0&0&0&0&0&1&0\\
 0&0&0&0&0&0&0&0&1
 \end{pmatrix}.
\end{equation}
We write $b_1,\ldots,b_9$ for the columns of $B$.

\begin{lemma}\label{lem:closure-B}
The matrix \eqref{eq:alpha0-matrix} defines a subring if and only if
\begin{equation}\label{eq:closure-B}
 p(b_j\circled b_k)\in\Col(B)
\end{equation}
for $1\le j\le k\le9$, where $\Col(B)$ denotes the integral column lattice of $B$.
\end{lemma}

\begin{proof}
The first nine columns of $A$ are the vectors $p b_j$, with a zero tenth coordinate, and its last column is $\bfone$. A linear combination of these columns has zero tenth coordinate only when the coefficient of $\bfone$ is zero. Thus the product of columns $j$ and $k$ belongs to the lattice precisely when $p^2(b_j\circled b_k)$ belongs to $pB\Z^9$, which is equivalent to \eqref{eq:closure-B}. Products with the last column preserve every column.
\end{proof}
Each entry above the diagonal in the first two rows of $B$
is an integer between $0$ and $p^2-1$. It therefore has a
unique base-$p$ expansion
\[
 a_{ij}=x_{ij}+p y_{ij},
\] where $x_{ij},y_{ij}\in\{0,\ldots,p-1\}$. Here $x_{ij}$ is the remainder on division by $p$, and
$y_{ij}$ is the quotient. We regard both digits as elements
of $\F_p$. The entries above the diagonal in rows
$3,\ldots,6$ already lie between $0$ and $p-1$, so each
requires only one digit, which we denote by $x_{ij}$.
All entries above the diagonal in the last three rows are zero.

The first two rows have $8$ and $7$ variable entries,
respectively, each requiring two digits. The next four rows
have $6,5,4,3$ variable entries, each requiring one digit.
Thus the $33$ variable entries of $B$ are specified by
\begin{equation}\label{eq:48}
 2\cdot8+2\cdot7+6+5+4+3=48
\end{equation}
elements of $\F_p$.

Let $K$ be a non-archimedean local field with residue field of
cardinality $q$, valuation ring $\cO_K$, and uniformizer $\varpi$.
Fix nonnegative integers $d=(d_1,\ldots,d_m)$. For $d=(d_1,\ldots,d_m)\in\Z_{\ge0}^m$, set
\[
 \mathscr B_d(K)=
 \left\{
 \begin{pmatrix}
  \varpi^{d_1}&b_{12}&\cdots&b_{1m}\\
  0&\varpi^{d_2}&\cdots&b_{2m}\\
  \vdots&\ddots&\ddots&\vdots\\
  0&\cdots&0&\varpi^{d_m}
 \end{pmatrix}
 : b_{ij}\in\cO_K\text{ for }i<j
 \right\}.
\]
The upper-unitriangular group is
\[
 N_m(\cO_K)=
 \left\{
 \begin{pmatrix}
  1&u_{12}&\cdots&u_{1m}\\
  0&1&\cdots&u_{2m}\\
  \vdots&\ddots&\ddots&\vdots\\
  0&\cdots&0&1
 \end{pmatrix}
 : u_{ij}\in\cO_K\text{ for }i<j
 \right\}.
\]
It acts on $\mathscr B_d(K)$ by right multiplication. The product $BU$ is upper triangular
and has the same diagonal as $B$, so it again belongs
to $\mathscr B_d(K)$.

\begin{lemma}\label{lem:basis-orbits}
Two matrices $B,B'\in\mathscr B_d(K)$ have the same column lattice
if and only if $B'=BU$ for a unique $U\in N_m(\cO_K)$.
Consequently the $N_m(\cO_K)$-orbits are exactly the lattices
admitting a basis with the prescribed upper-triangular diagonal.

Give the $m(m-1)/2$ entries above the diagonal their product additive
Haar measure, normalized so that $\cO_K$ has measure one.  Every
orbit in $\mathscr B_d(K)$ has measure
\begin{equation}\label{eq:orbit-measure-general}
 q^{-\sum_{i=1}^m(m-i)d_i}.
\end{equation}
There are $q^{\sum_i(m-i)d_i}$ such orbits.
\end{lemma}

\begin{proof}
We refer to
\cite[Definition~5 and equation~(6), p.~29]{KMT}. The same calculation applies
over $\cO_K$, with $|\varpi|_K=q^{-1}$. The assertion about the number of orbits
then follows because $\mathscr B_d(K)$ has measure one.
\end{proof}
For our matrix $B$,
\[
 d=(2,2,1,1,1,1,0,0,0),
\]
and the exponent in \eqref{eq:orbit-measure-general} is
\begin{equation}\label{eq:orbit-48}
 \sum_{i=1}^9(9-i)d_i
       =8\cdot2+7\cdot2+6+5+4+3=48.
\end{equation}

\section{Comparison between characteristic zero and characteristic p counts}\label{sec:comparison}
In this section, we show that irreducible subrings with a fixed HNF diagonal
have the same count over $\Z_p$ and $\F_p[[t]]$ for all
sufficiently large primes $p$. We express these counts as
local integrals defined by the same polynomials with integer
coefficients.

Let $K$ be a non-archimedean local field with valuation ring
$\cO_K$, maximal ideal $\mathfrak m_K$, and residue field $k_K$.
Set $q=\#k_K$ and write
$\ord_K:K^\times\to\Z$ for its normalized valuation. Choose a uniformizer $\varpi$ and normalize the
valuation and additive Haar measure by $\mu_K(\cO_K)=1$. Thus $\mu_K(\varpi^a\cO_K)=q^{-a}$ for $a\ge0$. On a
Cartesian power of $\cO_K$ we use product measure.

Fix a positive composition $\alpha=(\alpha_1,\ldots,\alpha_m)$. We set
\[
 d_i=\alpha_i-1,\quad
 r=\sum_{i=1}^m d_i,\quad
 E=\sum_{i=1}^m(m-i)d_i\quad\text{and}\quad
 b=\frac{m(m-1)}2.
\]
For $\mathbf b=(b_{ij})_{i<j}\in\cO_K^b$, write
\[
 B(\mathbf b)=
 \begin{pmatrix}
  \varpi^{d_1}&b_{12}&\cdots&b_{1m}\\
  0&\varpi^{d_2}&\cdots&b_{2m}\\
  \vdots&\ddots&\ddots&\vdots\\
  0&\cdots&0&\varpi^{d_m}
 \end{pmatrix}.
\]
Its determinant is $\varpi^r$. Denote its columns by
$b_1,\ldots,b_m$.

Define $\cD_\alpha(K)$ to be the set of tuples $\mathbf b$
such that, for every $1\le j\le k\le m$, the system
\begin{equation}\label{eq:D-def}
 B(\mathbf b)
 \begin{pmatrix}
  c_{1,jk}\\
  c_{2,jk}\\
  \vdots\\
  c_{m,jk}
 \end{pmatrix}
 =
 \varpi(b_j\circled b_k)
\end{equation}
has a solution with all $c_{i,jk}\in\cO_K$. Thus this condition
requires each such product to be an $\cO_K$-linear
combination of the columns of $B$.

Let
\[
 g_\alpha^K(q)=
 \#\bigl\{B(\mathbf b)\cO_K^m:
                  \mathbf b\in\cD_\alpha(K)\bigr\}.
\]
Each lattice is counted only once, regardless of how many
matrices represent it. This number is finite by
Lemma~\ref{lem:basis-orbits}. For $K=\Q_p$, the correspondence
between integral and $p$-adic HNF lattices, together with
Lemma~\ref{lem:direct-lattice-reduction}, gives
$g_\alpha^{\Q_p}(p)=g_\alpha(p)$.
\begin{proposition}\label{prop:volume}
One has
\begin{equation}\label{eq:volume}
 g_\alpha^K(q)=q^E\mu_K(\cD_\alpha(K)).
\end{equation}
\end{proposition}

\begin{proof}
For $M=\Col_{\cO_K}(B)$, bilinearity makes
\eqref{eq:D-def} equivalent to $\varpi(M\circled M)\subseteq M$.
It therefore depends only on the lattice. The locus
$\cD_\alpha(K)$ is a union of orbits, each of
measure $q^{-E}$ by Lemma~\ref{lem:basis-orbits}. Adding their
measures gives the formula.
\end{proof}
Let $a\ge1$ and $s\ge0$, and let
$f_0,\ldots,f_s\in\Z[X_1,\ldots,X_a]$ be nonzero polynomials.
Fix nonnegative integers $u,v$, integer matrices
\[
 \mathsf A\in\operatorname{Mat}_{u,s+1}(\Z)
 \quad\text{and}\quad
 \mathsf B\in\operatorname{Mat}_{v,s+1}(\Z),
\]
and vectors $\boldsymbol\beta\in\Z^u$ and
$\boldsymbol\gamma\in\Z^v$. We set
\[
 \Lambda=
 \left\{
 \mathbf w\in\Z_{\ge0}^{s+1}:
 \mathsf A\mathbf w=\boldsymbol\beta,\quad
 \mathsf B\mathbf w\ge\boldsymbol\gamma
 \right\},
\]
where the inequality is interpreted coordinatewise.
Thus $\Lambda$ specifies a fixed finite system of integer
linear equalities and inequalities. Let $\mu_K$ be additive Haar
measure on $K$, normalized by $\mu_K(\cO_K)=1$, and use
the product measure $\mu_K^{\otimes a}$ on $K^a$.

For $x\in\cO_K^a$ such that $f_c(x)\ne0$ for every $c$, set
\[
 \mathbf v_K(x)=
 \bigl(\ord_K f_0(x),\ldots,\ord_K f_s(x)\bigr).
\]
Define
\[
 S_K=
 \left\{
 x\in\cO_K^a:
 f_c(x)\ne0\ \text{for all }c\quad\text{and}\quad
 \mathbf v_K(x)\in\Lambda
 \right\}.
\]

\begin{lemma}\label{lem:polynomial-volume-comparison}
With respect to notation above, there is a positive integer $N$ such that
\[
 \mu_K^{\otimes a}(S_K)
 =
 \mu_{K'}^{\otimes a}(S_{K'})
\]
whenever $k_K\simeq k_{K'}$ and their common characteristic
does not divide $N$.
\end{lemma}

\begin{proof}
We want to compare volumes of sets defined by polynomial
divisibility conditions. We use a resolution of the divisor
$D=V(f_0\cdots f_s)$. The ambient affine space is already
smooth, but the components of $D$ may be singular or
meet nontransversally. The resolution arranges that
the components of its inverse image are smooth and
meet like coordinate hyperplanes. In suitable local
coordinates, each $f_c\circ h$ is then a monomial
times an invertible function. For a suitable positive integer $N$, the resolution and its
monomial identities extend over $\Z[1/N]$ with the same
smoothness and normal-crossing properties. We then
exclude residue characteristics dividing $N$ and check the conditions
one variable at a time and calculate the volume explicitly.
The volume is shown to depend only on the global data $f_1, \dots, f_c$ and the conditions defining $\Lambda$; cf. \eqref{eq:common-resolution-formula}. This explains why local fields with the same residue field
give the same volume, once finitely many residue
characteristics are excluded.

Set $f=\prod_{c=0}^s f_c$ and
$\omega=dX_1\wedge\cdots\wedge dX_a$. By the embedded form of Hironaka's theorem
\cite{Hironaka1964,Hironaka1964II}, we may choose a log resolution
$h:Y\to\A^a_{\Q}$ of $D$. Here, $Y$ is a $a$-dimensional variety $Y/\Q$ and $h$ is a proper morphism which is an isomorphism over $\A^a_{\Q}\setminus V(f)$.
Near each point of $Y$, there are local \'etale coordinates
$y_1,\ldots,y_a$ in which
\[
 f\circ h=u\,y_1^{N_1}\cdots y_t^{N_t},
\]
with $0\le t\le a$, $N_i\ge1$,
where $u$ is an invertible regular function. Thus the
reduced inverse image of $V(f)$ is locally defined by
$y_1\cdots y_t=0$. Write $E_i$, for $i$ in a finite set
$I$, for its irreducible components. Write
\begin{equation}\label{eq:resolution-numerical-data}
 \operatorname{div}(f_c\circ h)=\sum_iN_{ci}E_i,
 \quad\text{and}\quad
 \operatorname{div}(h^*\omega)=\sum_i(\nu_i-1)E_i.
\end{equation}
Here $N_{ci}\ge0$ and $\nu_i\ge1$.

The resolution
extends to a proper morphism
\[
 \tilde{h}:\mathscr Y\longrightarrow\A^a_R,
\]
over $R=\Z[1/N]$ with $\mathscr Y/R$ smooth and divisors $\mathscr E_i$
having relative strict normal crossings.

We enlarge $N$ so that $\tilde h$ is also an isomorphism over the complement of $V(f)$ and all the divisor identities in \eqref{eq:resolution-numerical-data} extend to this model. Thus the functions denoted by units in the local expressions, including the Jacobian expression, remain units over $R$. There are only finitely many equations and local descriptions to retain, so this requires inverting only finitely many further integers.

Fix such a local field $K$, and write $\cO=\cO_K$,
$k=k_K$ and $q=\#k$. For $J\subseteq I$, set
\[
 \begin{split}
 &\mathscr E_J^\circ=
 \left(\bigcap_{i\in J}\mathscr E_i\right)
 \setminus\bigcup_{i\notin J}\mathscr E_i,\\
 &N_J=(N_{ci})_{\substack{0\le c\le s\\i\in J}},\\
 &C_J=\{\mathbf n\in\Z_{\ge1}^J:N_J\mathbf n\in\Lambda\},
 \end{split}
\]
where the empty intersection is $\mathscr Y$.

We now comsete the volume of the points of $S_K$ whose
lifts reduce to a fixed point of the special fiber.
Write $\cO=\cO_K$, $\mathfrak m=\mathfrak m_K$, and
$q=\#k$. We normalize Haar measure by $\mu_K(\cO)=1$
and use the absolute value $|x|_K=q^{-\ord_K(x)}$. Fix $z\in\mathscr E_{J,k}^\circ(k)$ and set $t=|J|$.
Choose an open neighborhood $U$ of $z$ that meets no
divisor $\mathscr E_i$ with $i\notin J$. On $U$, choose
regular functions $(y_i)_{i\in J}, w_1,\ldots,w_{a-t}$ giving an \'etale map
\[
 \phi:U\longrightarrow\A_{\cO}^a,
\]
such that $y_i=0$ defines $\mathscr E_i\cap U$ for
$i\in J$. In particular, $y_i(z)=0$ in $k$.
For each $\ell$, choose a lift
$\widetilde w_\ell\in\cO$ of $w_\ell(z)\in k$.

Let
\[
 T_z=\{P\in\mathscr Y(\cO):\overline P=z\}.
\]
Given $P\in T_z$, we find that $y_i(P)\in\mathfrak m$ and $w_\ell(P)\in\widetilde w_\ell+\mathfrak m$. Conversely, Hensel's lemma gives a unique point of
$T_z$ for every tuple of coordinate values satisfying
these congruences. Thus $\phi$ restricts to
a bijection
\[
 T_z\xrightarrow{\;\sim\;}
 \Omega_z:=
 \mathfrak m^J\times
 \prod_{\ell=1}^{a-t}
       (\widetilde w_\ell+\mathfrak m).
\]
Write $\psi_z:\Omega_z\to T_z$ for its inverse and set
\[
 H_z=\tilde{h}\circ\psi_z:\Omega_z\longrightarrow\cO^a.
\]
We shall calculate the volume of the image of $H_z$ and then sum over all choices of $z$. We shall then get an expression which only depends on the residue field and the data $f_1, \dots, f_s$ and the sets $C_J$ (which are defined in terms of $\Lambda$).

Fix $\mathbf n=(n_i)_{i\in J}\in C_J$. Prescribing
$\ord_K(y_i)=n_i$ amounts to restricting the coordinate
tuple to
\[
 \Omega_{z,\mathbf n}
 =
 \prod_{i\in J}
       (\mathfrak m^{n_i}\setminus\mathfrak m^{n_i+1})
 \times
 \prod_{\ell=1}^{a-t}
       (\widetilde w_\ell+\mathfrak m).
\]
Let $T_{z,\mathbf n}=\psi_z(\Omega_{z,\mathbf n})$.
We first check that
\[
 H_z(\Omega_{z,\mathbf n})
 =\tilde{h}(T_{z,\mathbf n})\subseteq S_K.
\]
On $U$, the resolution gives
\[
 f_c\circ\tilde{h}
 =u_c\prod_{i\in J}y_i^{N_{ci}},
 \qquad 0\le c\le s,
\]
where each $u_c$ is an invertible regular function.
Consequently, $u_c(P)\in\cO^\times$ for every
$P\in T_{z,\mathbf n}$, and
\[
 \ord_K f_c(\tilde{h}(P))
 =\sum_{i\in J}N_{ci}n_i.
\]
These valuations are finite, so none of the
$f_c(\tilde{h}(P))$ vanishes. Moreover,
$\mathbf n\in C_J$ means precisely that this valuation
vector satisfies the equalities and inequalities
defining $S_K$. This proves the inclusion.

We next calculate the Haar measure of
$\Omega_{z,\mathbf n}$ in the coordinate space $K^a$.
The ideal $\mathfrak m^r$ has index $q^r$ in $\cO$.
Its $q^r$ cosets have equal measure and partition
$\cO$, so
\[
 \mu_K(\mathfrak m^r)=q^{-r}.
\]
It follows that
\[
 \mu_K(\mathfrak m^{n_i}\setminus\mathfrak m^{n_i+1})
 =q^{-n_i}-q^{-n_i-1}
 =(1-q^{-1})q^{-n_i}.
\]
Each of the other coordinate sets
$\widetilde w_\ell+\mathfrak m$ has measure $q^{-1}$.
Since $\Omega_{z,\mathbf n}$ is a product of these
sets, its measure is
\[
 \mu_K^{\otimes a}(\Omega_{z,\mathbf n})
 =
 q^{-(a-t)}
 \prod_{i\in J}(1-q^{-1})q^{-n_i}.
\]

To obtain the volume of its image under $H_z$, we
must also calculate the Jacobian of this map.
Put $\omega=dX_1\wedge\cdots\wedge dX_a$ on
$\A_{\cO}^a$. In our chosen coordinates,
\[
 \tilde{h}^*\omega
 =
 u\prod_{i\in J}y_i^{\nu_i-1}
 \left(\bigwedge_{i\in J}dy_i\right)
 \wedge dw_1\wedge\cdots\wedge dw_{a-t},
\]
where $u$ is invertible. The coefficient of the
coordinate differential form is the determinant of
the Jacobian matrix of $H_z$. Since $|u(P)|_K=1$
and $|y_i(P)|_K=q^{-n_i}$, we obtain
\[
 |\det DH_z|_K
 =
 q^{-\sum_{i\in J}(\nu_i-1)n_i}
 \qquad\text{on }\Omega_{z,\mathbf n}.
\]
In particular, this absolute value is constant on
the set under consideration.

The map $H_z$ is injective on $\Omega_{z,\mathbf n}$.
Indeed, its image avoids $V(f)$, and $\tilde{h}$ is
an isomorphism over the complement of $V(f)$.
The change-of-variables formula therefore gives
\[
 \begin{aligned}
 \mu_K^{\otimes a}\bigl(\tilde{h}(T_{z,\mathbf n})\bigr)
 &=
 \int_{\Omega_{z,\mathbf n}}
       |\det DH_z(v)|_K\,d\mu_K^{\otimes a}(v)\\
 &=
 q^{-\sum_{i\in J}(\nu_i-1)n_i}
 q^{-(a-t)}
 \prod_{i\in J}(1-q^{-1})q^{-n_i}\\
 &=
 q^{-a}(q-1)^t
 q^{-\sum_{i\in J}\nu_i n_i}.
 \end{aligned}
\]
Thus the last expression is the volume, in the
original space $\cO^a$, of precisely those points
whose lifts reduce to $z$ and satisfy
$\ord_K(y_i)=n_i$ for every $i\in J$.
When $J=\varnothing$, all products indexed by $J$
are interpreted as $1$.

It remains to check that these images account for every point of $S_K$. Let $x\in S_K$. Since $f(x)\ne0$, the isomorphism away from $V(f)$ gives a unique lift of the generic point of $\Spec\cO$ to $\mathscr Y$. The valuative criterion of properness for $\tilde h$ extends this lift uniquely to a point $P\in\mathscr Y(\cO)$. Its reduction is a unique point $z$ on a unique stratum $\mathscr E_{J,k}^{\circ}$. At $P$, the coordinates $y_i$ are nonzero, and their positive valuations give a unique tuple $\mathbf n\in C_J$. Hence $x$ belongs to exactly one of the images just measured. This proves that their measures may be summed. 

Summation over the residue classes gives
\begin{equation}\label{eq:common-resolution-formula}
 \mu_K^{\otimes a}(S_K)
 =
 q^{-a}\sum_{J\subseteq I}
 \#\mathscr E_{J,k}^\circ(k)(q-1)^{|J|}
 \sum_{\mathbf n\in C_J}
 q^{-\sum_{i\in J}\nu_i n_i}.
\end{equation}
The inner sums converge because $\nu_i\ge1$.
For $J=\varnothing$, the inner sum is $1$ if
$\mathbf0\in\Lambda$, and $0$ otherwise.

The right-hand side depends only on the residue field
and the fixed integral data. It is therefore
unchanged when $K$ is replaced by a local field with an
isomorphic residue field.
\end{proof}

To apply Lemma~\ref{lem:polynomial-volume-comparison},
we express the lattice closure conditions using polynomials
with fixed integer coefficients. Introduce variables $T$
and $\mathbf b=(b_{ij})_{1\le i<j\le m}$, and set
\[
 B(T,\mathbf b)=
 \begin{pmatrix}
 T^{d_1} & b_{12} & b_{13} & \cdots & b_{1m}\\
 0 & T^{d_2} & b_{23} & \cdots & b_{2m}\\
 0 & 0 & T^{d_3} & \cdots & b_{3m}\\
 \vdots & \vdots & \vdots & \ddots & \vdots\\
 0 & 0 & 0 & \cdots & T^{d_m}
 \end{pmatrix}.
\]
There are $b=m(m-1)/2$ variables in $\mathbf b$, and
\[
 \det B(T,\mathbf b)=T^{d_1+\cdots+d_m}=T^r.
\]
Write $b_j(T,\mathbf b)$ for the $j$th column.

Suppose that $T\in\cO_K$ is nonzero and
$\mathbf b\in\cO_K^b$. The columns of $B(T,\mathbf b)$
form a basis of $K^m$. Thus there are unique coefficients
$c_{jk,1},\ldots,c_{jk,m}\in K$ such that
\[
 T(b_j\circled b_k)
 =c_{jk,1}b_1+\cdots+c_{jk,m}b_m.
\]
The vector on the left belongs to the column lattice
$B(T,\mathbf b)\cO_K^m$ precisely when all these
coefficients belong to $\cO_K$.

We calculate the coefficients by solving
\[
 B(T,\mathbf b)
 \begin{pmatrix}
 c_{jk,1}\\ \vdots\\ c_{jk,m}
 \end{pmatrix}
 =T(b_j\circled b_k).
\]
The adjoint matrix satisfies
\[
 B\operatorname{adj}(B)=(\det B)I_m.
\]
Its entries are polynomials with integer coefficients
in the entries of $B$. Consequently,
\begin{equation}\label{eq:adjugate-closure-polynomials}
 F_{jk,l}(T,\mathbf b)=
 \left[
 \operatorname{adj}(B(T,\mathbf b))\,
 T\bigl(b_j(T,\mathbf b)\circled b_k(T,\mathbf b)\bigr)
 \right]_l
 \in\Z[T,\mathbf b]
\end{equation}
for $1\le j\le k\le m$ and $1\le l\le m$, and
\[
 \begin{pmatrix}
 c_{jk,1}\\ \vdots\\ c_{jk,m}
 \end{pmatrix}
 =
 T^{-r}
 \begin{pmatrix}
 F_{jk,1}(T,\mathbf b)\\
 \vdots\\
 F_{jk,m}(T,\mathbf b)
 \end{pmatrix}.
\]
Here $[\cdot]_l$ denotes the $l$th coordinate of a
column vector.

We now require $\ord_K(T)=1$, so that $T$ is a
uniformizer. Since $\ord_K(T^r)=r$, the coefficient
$T^{-r}F_{jk,l}(T,\mathbf b)$ belongs to $\cO_K$
if and only if its numerator has valuation at least
$r$. Therefore
\begin{equation}\label{eq:adjugate-valuation-conditions}
 T(b_j\circled b_k)\in B(T,\mathbf b)\cO_K^m
 \quad\text{if and only if}\quad
 \ord_K F_{jk,l}(T,\mathbf b)\ge r
 \quad\text{for every }l,
\end{equation}
where we have the convention $\ord_K(0)=+\infty$. In particular, an
identically zero polynomial imposes no condition.

List the polynomials in
\eqref{eq:adjugate-closure-polynomials} that are not
identically zero as $F_1,\ldots,F_s$. The choices
in Lemma~\ref{lem:polynomial-volume-comparison} are $a=b+1$, $(X_1,\ldots,X_a)=(T,(b_{ij})_{i<j})$, $f_0=T$, $f_h=F_h$ for $1\le h\le s$. The allowed valuation vectors form the set
\[
 \Lambda=
 \left\{
 (w_0,\ldots,w_s)\in\Z_{\ge0}^{s+1}:
 w_0=1,\quad w_h\ge r\ \text{for }1\le h\le s
 \right\}.
\]
Thus the equality $w_0=1$ requires $T$ to be a
uniformizer, and the inequalities $w_h\ge r$
express the lattice closure conditions.

With these choices, the set $S_K$ in that lemma is
\[
 \left\{
 (T,\mathbf b)\in\cO_K^{b+1}:
 TF_1(T,\mathbf b)\cdots F_s(T,\mathbf b)\ne0,\quad
 \ord_K(T)=1,\quad
 \ord_K F_h(T,\mathbf b)\ge r\ \text{for all }h
 \right\}.
\]
Consider the integral
\begin{equation}\label{eq:uniformizer-average}
 J_K=
 \int_{\cO_K^{b+1}}
 \mathbf1_{\{\ord_K(T)=1\}}
 \prod_{h=1}^s
 \mathbf1_{\{\ord_K F_h(T,\mathbf b)\ge r\}}
 \,dT\,d\mathbf b,
\end{equation}
where $\mathbf1_A$ is $1$ on $A$ and $0$ elsewhere.
This integral is the volume of the set satisfying
the stated valuation conditions. It also includes
points where some $F_h$ vanishes, whereas $S_K$
excludes them. After excluding the finitely many
residue characteristics in which a
polynomial becomes identically zero, these zero
sets have measure zero.

 Hence
\[
 J_K=\mu_K^{\otimes(b+1)}(S_K).
\]
Lemma~\ref{lem:polynomial-volume-comparison} therefore
applies to $J_K$.

The role of the variable $T$ is to let the uniformizer
vary inside the integral. All the polynomials $f_h$
then have integer coefficients, as required
by the lemma.
\begin{lemma}\label{lem:uniformizer-average}
One has
\begin{equation}\label{eq:uniformizer-average-count}
 J_K=(1-q^{-1})q^{-E-1}g_\alpha^K(q).
\end{equation}
\end{lemma}

\begin{proof}
Write $\cO=\cO_K$ and $\mathfrak m=\mathfrak m_K$.
For each uniformizer $\tau\in\cO$, define
\[
 D_\tau=
 \left\{
 \mathbf b\in\cO^b:
 \ord_K F_{jk,l}(\tau,\mathbf b)\ge r
 \text{ for all }j,k,l
 \right\}.
\]
These are precisely the inequalities in
\eqref{eq:adjugate-valuation-conditions}, with $T=\tau$.

Put
\[
 M_{\tau,\mathbf b}=B(\tau,\mathbf b)\cO^m.
\]
By \eqref{eq:adjugate-valuation-conditions}, membership
in $D_\tau$ means that every vector
$\tau(b_j\circled b_k)$ belongs to $M_{\tau,\mathbf b}$.
Since the columns $b_j$ generate this lattice and
multiplication is bilinear, this is equivalent to
\[
 \mathbf b\in D_\tau
 \quad\text{if and only if}\quad
 \tau(M_{\tau,\mathbf b}\circled M_{\tau,\mathbf b})
 \subseteq M_{\tau,\mathbf b}.
\]
In particular, when $\tau=\varpi$, this is the
condition defining $\cD_\alpha(K)$ in
\eqref{eq:D-def}. Hence $D_\varpi=\cD_\alpha(K)$,\[\mu_K^{\otimes b}(D_\varpi)
 =q^{-E}g_\alpha^K(q)
\]
by \eqref{eq:volume}.

We next show that $D_\tau$ has the same volume
for every uniformizer $\tau$. Write $\tau=u\varpi$,
where $u\in\cO^\times$. For each entry in column $j$,
make the substitution
\[
 b'_{ij}=u^{-d_j}b_{ij},
\]for $i<j$. Then
\[
 B(\tau,\mathbf b)
 =
 B(\varpi,\mathbf b')
 \operatorname{diag}(u^{d_1},\ldots,u^{d_m}).
\]
Indeed, multiplication on the right multiplies
column $j$ by $u^{d_j}$: its diagonal entry becomes
$\tau^{d_j}$, and its entries above the diagonal
become $u^{d_j}b'_{ij}=b_{ij}$.

The diagonal matrix on the right is invertible
over $\cO$. The two matrices therefore generate
the same lattice, say $M$. Multiplication by a
unit maps $M$ bijectively to itself, so
\[
 \tau(M\circled M)\subseteq M
 \quad\text{if and only if}\quad
 \varpi(M\circled M)\subseteq M.
\]
Thus $\mathbf b\mapsto\mathbf b'$ gives a bijection
$D_\tau\to D_\varpi$. Each coordinate is multiplied
by a unit, which preserves additive Haar measure.
Consequently,
\[
 \mu_K^{\otimes b}(D_\tau)
 =
 \mu_K^{\otimes b}(D_\varpi)
 =
 q^{-E}g_\alpha^K(q).
\]

Finally, fix $T=\tau$ in the integral
\eqref{eq:uniformizer-average}. If $\tau$ is a
uniformizer, the integral over $\mathbf b$ is
exactly the volume of $D_\tau$; otherwise the
integrand is zero. Fubini's theorem therefore gives
\[
 J_K=
 \int_{\mathfrak m\setminus\mathfrak m^2}
       \mu_K^{\otimes b}(D_\tau)\,d\mu_K(\tau).
\]
The integrand is constant by the preceding calculation.
Moreover, the set of uniformizers has measure
\[
 \mu_K(\mathfrak m\setminus\mathfrak m^2)
 =q^{-1}-q^{-2}.
\]
It follows that
\[
 J_K
 =(q^{-1}-q^{-2})q^{-E}g_\alpha^K(q)
 =(1-q^{-1})q^{-E-1}g_\alpha^K(q),
\]
as claimed.
\end{proof}
\begin{proposition}\label{prop:general-classical-comparison}
Fix a positive composition $\alpha$. Outside a finite set of
residue characteristics depending on $\alpha$, the count
$g_\alpha^K(q)$ depends only on the residue field of $K$.
\end{proposition}

\begin{proof}
Applying Lemma~\ref{lem:polynomial-volume-comparison}
with the polynomials $f_0=T,f_1=F_1,\ldots,f_s=F_s$
and the set $\Lambda$ specified above shows that $J_K$
depends only on the residue field outside finitely
many residue characteristics depending on $\alpha$.
Lemma~\ref{lem:uniformizer-average} gives
\[
 g_\alpha^K(q)=\frac{q^{E+1}}{1-q^{-1}}J_K.
\]
Since $E$ depends only on $\alpha$ and $q$ is the
cardinality of the residue field, the assertion follows.
\end{proof}

\begin{corollary}\label{cor:classical-comparison}
For all sufficiently large primes $p$,
\begin{equation}\label{eq:classical-comparison}
 g_{\alpha_0}^{\Q_p}(p)
       =g_{\alpha_0}^{\F_p((t))}(p).
\end{equation}
\end{corollary}

\begin{proof}
The fields $\Q_p$ and $\F_p((t))$ have residue field
$\F_p$. Apply Proposition~\ref{prop:general-classical-comparison}.
\end{proof}

\begin{remark}\label{rem:general-classical-comparison}
Proposition~\ref{prop:general-classical-comparison} applies to every
positive HNF composition. For a fixed rank and colength there are
only finitely many such compositions. A single finite set of
excluded primes therefore suffices for all of them.
\end{remark}

\section{The equal-characteristic HNF scheme and loop rotation}\label{sec:eqchar}

The comparison in Section~\ref{sec:comparison} allows us
to work over $k[[t]]$. We write the HNF entries as
polynomials in $t$ and express closure under multiplication
as polynomial equations in their coefficients. The substitution
$t\mapsto\lambda t$, called \emph{loop rotation}, induces
a $\mathbb G_m$-action on this scheme. We use this action
to show that, in $K_0(\operatorname{Var}_{\Q})$, the class
of the resulting variety differs from that of its fixed
locus by a multiple of $\LL-1$.

Recall from Section~\ref{sec:hnf} that
\[
 \alpha_0=(3,3,2,2,2,2,1,1,1),
 \qquad
 d_i=\alpha_{0,i}-1.
\]
Over $k[[t]]$, the full HNF matrix corresponding to
\eqref{eq:alpha0-matrix} is
\[
 \mathcal A(t)=
 \begin{pmatrix}
 t^3 & tb_{12} & tb_{13} & tb_{14} & tb_{15} & tb_{16} & tb_{17} & tb_{18} & tb_{19} & 1\\
 0 & t^3 & tb_{23} & tb_{24} & tb_{25} & tb_{26} & tb_{27} & tb_{28} & tb_{29} & 1\\
 0 & 0 & t^2 & tb_{34} & tb_{35} & tb_{36} & tb_{37} & tb_{38} & tb_{39} & 1\\
 0 & 0 & 0 & t^2 & tb_{45} & tb_{46} & tb_{47} & tb_{48} & tb_{49} & 1\\
 0 & 0 & 0 & 0 & t^2 & tb_{56} & tb_{57} & tb_{58} & tb_{59} & 1\\
 0 & 0 & 0 & 0 & 0 & t^2 & tb_{67} & tb_{68} & tb_{69} & 1\\
 0 & 0 & 0 & 0 & 0 & 0 & t & 0 & 0 & 1\\
 0 & 0 & 0 & 0 & 0 & 0 & 0 & t & 0 & 1\\
 0 & 0 & 0 & 0 & 0 & 0 & 0 & 0 & t & 1\\
 0 & 0 & 0 & 0 & 0 & 0 & 0 & 0 & 0 & 1
 \end{pmatrix},
\]
where $b_{ij}=b_{ij}(t)$. Dividing the first nine
columns by $t$ and deleting their last coordinate
gives the matrix $\mathcal B(t)$.

By Lemma~\ref{lem:DVR-HNF}, each entry in row $i$
above the diagonal is represented by a polynomial
of degree less than $d_i$. Thus
\[
 b_{ij}(t)=
 \begin{cases}
 x_{ij}+ty_{ij}, & i=1,2,\\
 x_{ij}, & 3\le i\le6,\\
 0, & 7\le i\le8,
 \end{cases}
 \qquad i<j\le9,
\]
and explicitly
\[
 \mathcal B(t)=
 \begin{pmatrix}
 t^2 & x_{12}+ty_{12} & x_{13}+ty_{13} & x_{14}+ty_{14}
     & x_{15}+ty_{15} & x_{16}+ty_{16} & x_{17}+ty_{17}
     & x_{18}+ty_{18} & x_{19}+ty_{19}\\
 0 & t^2 & x_{23}+ty_{23} & x_{24}+ty_{24}
   & x_{25}+ty_{25} & x_{26}+ty_{26} & x_{27}+ty_{27}
   & x_{28}+ty_{28} & x_{29}+ty_{29}\\
 0 & 0 & t & x_{34} & x_{35} & x_{36} & x_{37} & x_{38} & x_{39}\\
 0 & 0 & 0 & t & x_{45} & x_{46} & x_{47} & x_{48} & x_{49}\\
 0 & 0 & 0 & 0 & t & x_{56} & x_{57} & x_{58} & x_{59}\\
 0 & 0 & 0 & 0 & 0 & t & x_{67} & x_{68} & x_{69}\\
 0 & 0 & 0 & 0 & 0 & 0 & 1 & 0 & 0\\
 0 & 0 & 0 & 0 & 0 & 0 & 0 & 1 & 0\\
 0 & 0 & 0 & 0 & 0 & 0 & 0 & 0 & 1
 \end{pmatrix}.
\]

\begin{lemma}\label{lem:eqchar-normal-form}
Every $N_9(k[[t]])$-orbit in $\mathscr B_d(k((t)))$ contains a unique
matrix whose $(i,j)$ entry, for $i<j$, is a polynomial of degree less than
$d_i$.
\end{lemma}

\begin{proof}
Apply Lemma~\ref{lem:DVR-HNF} over $k[[t]]$, using the
polynomials of degree less than $d_i$ as representatives modulo
$t^{d_i}$ in row $i$.
\end{proof}
There are $33$ variables $x_{ij}$ and $15$ variables
$y_{ij}$. Write $\mathbf z$ for their collection and
set $A=\Z[\mathbf z]$. Let $t$ be a separate indeterminate.
The matrix $\mathcal B(t)$ defined above belongs to
$\operatorname{Mat}_9(A[t])$.

The phrase \emph{the $\alpha_0$ HNF chart} will refer to this
affine parameter space of $48$ coefficients, with the diagonal
entries fixed as above. Its points specify the unique HNF
representatives of the corresponding column lattices. Imposing
multiplicative closure cuts out the closed subscheme
$X_{\alpha_0}$ defined below.

Write $b_j$ for its $j$th column. For each pair
$1\le j\le k\le9$, define
\[
 w_{jk}(t)=t(b_j\circled b_k)\in A[t]^9,
\]
and write $w_{jk,r}(t)$ for its $r$th coordinate.

To express $w_{jk}$ as a linear combination of
$b_1,\ldots,b_9$, we start with the last row and work
upwards. At each row, we subtract the terms involving
columns whose coefficients have already been comseted,
then divide by the diagonal entry.

For each fixed pair $(j,k)$, define the following
polynomials successively for $r=9,8,\ldots,1$.
First set
\begin{equation}\label{eq:R-rec}
 R_{jk,r}(t)
 =w_{jk,r}(t)
  -\sum_{s=r+1}^9\mathcal B_{rs}(t)C_{jk,s}(t).
\end{equation}
Then define the quotient and remainder coefficients
by polynomial division:
\[
 R_{jk,r}(t)
 =t^{d_r}C_{jk,r}(t)
  +\sum_{q=0}^{d_r-1}E_{jk;r,q}t^q,
 \quad \text{where}\quad
 C_{jk,r}(t)\in A[t]\quad \text{and} \quad E_{jk;r,q}\in A.
\]
This identity determines $C_{jk,r}$ and the
$E_{jk;r,q}$ uniquely.

 At $r=9$, the first sum is
empty and $d_9=0$, so
\[
 R_{jk,9}(t)=C_{jk,9}(t)=w_{jk,9}(t).
\]
For a polynomial $P(t)$, write $[t^\nu]P$ for its
coefficient of $t^\nu$. We have the following relations
\begin{equation}\label{eq:C-rec}
 C_{jk,r}(t):=
 \sum_{\nu\ge d_r}
       \bigl([t^\nu]R_{jk,r}(t)\bigr)t^{\nu-d_r}
\end{equation}
and
\begin{equation}\label{eq:E-rec}
 E_{jk;r,q}:=[t^q]R_{jk,r}(t).
\end{equation}
If every remainder vanishes, then
$R_{jk,r}=t^{d_r}C_{jk,r}$ for every $r$. Hence
\[
 w_{jk,r}
 =t^{d_r}C_{jk,r}
  +\sum_{s=r+1}^9\mathcal B_{rs}C_{jk,s}
 =\sum_{s=1}^9\mathcal B_{rs}C_{jk,s},
\]
since $\mathcal B_{rr}=t^{d_r}$ and
$\mathcal B_{rs}=0$ for $s<r$. As $\mathcal B_{rs}$
is the $r$th coordinate of $b_s$, these coordinate
identities give
\[
 w_{jk}=\sum_{s=1}^9 C_{jk,s}(t)b_s.
\]
Conversely, suppose that
$w_{jk}=\sum_{s=1}^9v_s(t)b_s$ with
$v_s(t)\in k[[t]]$. The last row gives
$v_9=C_{jk,9}$. If $v_s=C_{jk,s}$ for every $s>r$,
the row-$r$ equation gives
\[
 R_{jk,r}(t)=t^{d_r}v_r(t).
\]
The coefficients of degrees less than $d_r$ on the right
are zero, so all the remainder coefficients at row $r$
vanish. Dividing by $t^{d_r}$ then gives
$v_r=C_{jk,r}$, since the quotient of the polynomial
$R_{jk,r}$ is the polynomial already defined above.
This completes the descending induction.

In summary, we find that $w_{jk}\in\mathcal Bk[[t]]^9$ if and only if $E_{jk;r,q}=0$ for every $r,q$.

Let $I\subseteq A$ be the ideal generated by the
polynomials $E_{jk;r,q}$ for
$1\le j\le k\le9$, $1\le r\le9$, and $0\le q<d_r$.
Define
\[
 X_{\alpha_0}=\operatorname{Spec}(A/I)
 \subseteq\A^{48}_{\Z}.
\]
Its $k$-points are precisely the coefficient choices
satisfying the lattice closure conditions.
\begin{proposition}\label{prop:X-count}
For every finite field $k$,
\[
 \#X_{\alpha_0}(k)=g_{\alpha_0}^{k((t))}(\#k).
\]
\end{proposition}

\begin{proof}
The proof of the result follows from the above discussion. Indeed, a coefficient choice gives one HNF matrix,
and the normal-form uniqueness shows that different choices
give different lattices. The obstruction equations hold
exactly when every product of two basis columns lies in
the lattice. Products involving the last column already
belong to it because that column is $\bfone$. This gives
the required bijection with the lattices counted by
$g_{\alpha_0}^{k((t))}(\#k)$.
\end{proof}

Setting $\mathscr X=(X_{\alpha_0})_{\mathrm{red}}$, we note that
\begin{equation}\label{eq:Xred-count}
 \#\mathscr X(k)=\#X_{\alpha_0}(k)
\end{equation}
for every finite field $k$.

\begin{corollary}
\label{cor:comparison-alpha}
For every sufficiently large prime $p$,
\begin{equation}\label{eq:comparison-alpha}
 g_{\alpha_0}(p)=\#X_{\alpha_0}(\F_p)=\#\mathscr X(\F_p).
\end{equation}
\end{corollary}

\begin{proof}
Corollary~\ref{cor:classical-comparison} identifies the fixed-diagonal
lattice counts over $\Q_p$ and $\F_p((t))$ outside a finite set of
primes.  Proposition~\ref{prop:X-count} identifies the latter count
with $\#X_{\alpha_0}(\F_p)$, and \eqref{eq:Xred-count} gives the second
equality.
\end{proof}

For $\lambda\in\mathbb G_m$, replace $t$ by $\lambda t$ and multiply
column $j$ by $\lambda^{-d_j}$.  This restores its pivot to $t^{d_j}$.

For $i<j$, write
\[
 \mathcal B_{ij}(t)
 =\sum_{\nu=0}^{d_i-1}z_{ij}^{(\nu)}t^\nu.
\]
Thus $z_{ij}^{(\nu)}$ denotes the coefficient of $t^\nu$
in the $(i,j)$ entry of $\mathcal B(t)$. In the notation
introduced above, $z_{ij}^{(0)}=x_{ij}$ and $z_{ij}^{(1)}=y_{ij}$. Replacing $t$ by $\lambda t$ and multiplying column $j$
by $\lambda^{-d_j}$ therefore gives
\begin{equation}\label{eq:weights-general}
 \lambda\cdot z_{ij}^{(\nu)}
 =\lambda^{\nu-d_j}z_{ij}^{(\nu)}.
\end{equation}
The integer $\nu-d_j$ is the weight of this coordinate.

\begin{lemma}\label{lem:homogeneous-obstructions}
Every obstruction polynomial satisfies
\begin{equation}\label{eq:E-semi-invariant}
 E_{jk;r,q}(\lambda\cdot\mathbf z)
 =\lambda^{q-d_j-d_k-1}E_{jk;r,q}(\mathbf z).
\end{equation}
Thus \eqref{eq:weights-general} defines a $\mathbb G_m$-action on
$X_{\alpha_0}$ and on $\mathscr X$ over $\Z$.
\end{lemma}

\begin{proof}
Use a superscript $\lambda$ for the transformed expressions.  The
matrix entries and the product vector satisfy
\[\begin{split}
 & \mathcal B^\lambda_{rs}(t)=
       \lambda^{-d_s}\mathcal B_{rs}(\lambda t),\\
 & w^\lambda_{jk,r}(t)=
       \lambda^{-d_j-d_k-1}w_{jk,r}(\lambda t).
       \end{split}
\]
The extra factor $\lambda^{-1}$ in the second formula comes from the
factor $t$ in $w_{jk}=t(b_j\circled b_k)$.

Suppose that the recursion has already given for $s>r$:
\[
 C^\lambda_{jk,s}(t)=
    \lambda^{d_s-d_j-d_k-1}C_{jk,s}(\lambda t).
\]
Each product $\mathcal B^\lambda_{rs}C^\lambda_{jk,s}$ then has the
common factor $\lambda^{-d_j-d_k-1}$.  Equation~\eqref{eq:R-rec}
gives
\[
 R^\lambda_{jk,r}(t)=
       \lambda^{-d_j-d_k-1}R_{jk,r}(\lambda t).
\]
Taking the coefficient of $t^q$ proves \eqref{eq:E-semi-invariant}.
Removing the low-degree terms and dividing by $t^{d_r}$ gives
\[
 C^\lambda_{jk,r}(t)=
       \lambda^{d_r-d_j-d_k-1}C_{jk,r}(\lambda t),
\]
which is the required formula for this row and completes the
descending induction.

The defining ideal is homogeneous for the grading by these weights, so
the action restricts to $X_{\alpha_0}$.  Its radical is homogeneous as
well, and the action restricts to the reduced scheme $\mathscr X$.
\end{proof}

For $i=1,2$, write $b_{ij}=x_{ij}+ty_{ij}$.  For $3\le i\le6$,
write $b_{ij}=x_{ij}$.  The list of weights is
\begin{center}
\begin{tabular}{c|c|c}
coordinates & weight & number\\ \hline
$x_{12}$ & $-2$ & $1$\\
$x_{ij}$ with $3\le j\le6$, and $y_{12}$ & $-1$ & $15$\\
$x_{ij}$ with $7\le j\le9$, and $y_{ij}$ with $3\le j\le6$
 & $0$ & $26$\\
$y_{ij}$ with $7\le j\le9$ & $1$ & $6$
\end{tabular}
\end{center}
Only existing digit variables are included in this table: $i<j$,
$x_{ij}$ occurs for $i\le6$, and $y_{ij}$ occurs for $i\le2$.

\begin{lemma}\label{total:lem:torus-localization}
Let $X$ be a reduced closed subvariety of $\A^M_\Q$ or
$\Pp^M_\Q$ preserved by a diagonal $\mathbb G_m$-action
with integer weights. There is a variety $Y/\Q$ such that
\begin{equation}\label{total:eq:torus-localization}
 [X]=[(X^{\mathbb G_m})_{\mathrm{red}}]+(\LL-1)[Y]
 \quad\text{in }K_0(\operatorname{Var}_\Q).
\end{equation}
\end{lemma}

\begin{proof}
First suppose that $X\subseteq\A^M_\Q$, with action
\[
 \lambda\cdot(z_1,\ldots,z_M)
 =(\lambda^{a_1}z_1,\ldots,\lambda^{a_M}z_M).
\]
For each subset $J\subseteq\{1,\ldots,M\}$, set
\[\begin{split}
& T_J=\{z_i=0\text{ for }i\notin J,\quad
             z_j\ne0\text{ for }j\in J\},\\
 & X_J=(X\cap T_J)_{\mathrm{red}}.
 \end{split}
\]
The $X_J$ form a finite decomposition of $X$ into
invariant locally closed subvarieties. Each $T_J$
is a torus with coordinates $z_j$, $j\in J$.

If $a_j=0$ for every $j\in J$, the action on $T_J$
is trivial. The corresponding $X_J$ together give
precisely $(X^{\mathbb G_m})_{\mathrm{red}}$.

Suppose now that some $a_j$, $j\in J$, is nonzero. Set $m=|J|$ and 
\[d=\gcd(a_j:j\in J)>0.
\]
Choose $c=(c_j)_{j\in J}\in\Z^J$ such that
$\sum_{j\in J}a_jc_j=d$, and let
\[
 L=\left\{u\in\Z^J:\sum_{j\in J}a_ju_j=0\right\}.
\]
Then $\Z^J=\Z c\oplus L$: for every $n\in\Z^J$,
\[
 n=\frac{\sum_{j\in J}a_jn_j}{d}\,c
   +\left(n-\frac{\sum_{j\in J}a_jn_j}{d}\,c\right),
\]
where the second term belongs to $L$, and the
decomposition is unique.

Choose a basis $u^{(1)},\ldots,u^{(m-1)}$ of $L$.
Define Laurent monomials
\[\begin{split}
 & s=\prod_{j\in J}z_j^{c_j},\\
 & v_\ell=\prod_{j\in J}z_j^{u_j^{(\ell)}}
 \end{split}
\]for $1\le\ell\le m-1$.
Since $c,u^{(1)},\ldots,u^{(m-1)}$ form an integral
basis, every $z_j$ is a Laurent monomial in these
new coordinates. They therefore identify
\[
 T_J\simeq\mathbb G_m\times(\mathbb G_m)^{m-1},
\]
with action
\[
 \lambda\cdot(s,v_1,\ldots,v_{m-1})
 =(\lambda^d s,v_1,\ldots,v_{m-1}).
\]

Let $Y_J\subseteq(\mathbb G_m)^{m-1}$ be the reduced
closed subvariety obtained by setting $s=1$ in $X_J$.
For any $s\in\overline\Q^\times$, choose
$\lambda\in\overline\Q^\times$ with $\lambda^d=s^{-1}$.
We find that $(s,v)\in X_J(\overline\Q)$ if and only if $(1,v)\in X_J(\overline\Q)$ if and only if $v\in Y_J(\overline\Q)$. Thus $X_J$ and $\mathbb G_m\times Y_J$ have the
same $\overline\Q$-points. Since both are reduced
closed subvarieties of $T_J$, they are equal over $\Q$.
It follows that
\[
 [X_J]=(\LL-1)[Y_J].
\]
Taking $Y$ to be the finite disjoint union of these
$Y_J$ and adding the classes of all the strata proves
the affine case.

For the projective case, write the coordinates as
$z_0,\ldots,z_M$, with weights $a_0,\ldots,a_M$.
Decompose $\Pp^M_\Q$ into the invariant affine strata
\[
 U_i=\{z_0=\cdots=z_{i-1}=0,\ z_i\ne0\},
\]
for $0\le i\le M$. The coordinates $z_j/z_i$, $j>i$, identify $U_i$
with $\A^{M-i}_\Q$, and have weights $a_j-a_i$.
Apply the affine case to each reduced closed subvariety
$(X\cap U_i)_{\mathrm{red}}\subseteq U_i$.
Adding the resulting identities gives
\eqref{total:eq:torus-localization}, since these strata
also decompose the reduced fixed locus. The required
$Y$ is the disjoint union of the varieties obtained
from the affine case.
\end{proof}
In what follows, we let $X=\mathscr X_{\Q}$ and set $F=(X^{\mathbb G_m})_{\mathrm{red}}$. 
\begin{proposition}\label{prop:fixed-factor} There is a variety $Y/\Q$
such that
\begin{equation}\label{eq:K0-factor}
 [X]=[F]+(\LL-1)[Y]
\end{equation}
in $K_0(\operatorname{Var}_{\Q})$.
\end{proposition}

\begin{proof}
The affine variety $X\subseteq\A^{48}_{\Q}$ is reduced and is
preserved by the diagonal action in \eqref{eq:weights-general}.
Lemma~\ref{total:lem:torus-localization} therefore gives
\eqref{eq:K0-factor}.
\end{proof}
In the
$\alpha_0$ HNF chart, the loop-rotation weights in
\eqref{eq:weights-general} give the fixed-point equations
\begin{equation}\label{eq:fixed-coords}
 x_{ij}=0\quad\text{for}\quad 1\le i<j\le6,\qquad y_{12}=0,
\end{equation}
and
\begin{equation}\label{eq:six-zero}
 y_{17}=y_{18}=y_{19}=y_{27}=y_{28}=y_{29}=0.
\end{equation}
The remaining $26$ coordinates have weight zero. The fixed
matrix therefore has the block form
\[
 B_F=
 \begin{pmatrix}
 t^2I_2&tY&P\\
 0&tI_4&Q\\
 0&0&I_3
 \end{pmatrix},
\]
where
\[
 Y=(y_{ij})_{\substack{1\le i\le2\\3\le j\le6}},\qquad
 P=(x_{ij})_{\substack{1\le i\le2\\7\le j\le9}},\quad\text{and}\quad
 Q=(x_{ij})_{\substack{3\le i\le6\\7\le j\le9}}.
\]
There are eight entries in $Y$, six in $P$, and twelve in $Q$.

For a finite-dimensional vector space $W$, the projective space
$\Pp(W)$ parametrizes its lines and $\Gr(r,W)$ parametrizes its
$r$-dimensional subspaces. We have that
\[\dim\Gr(r,W)=r(\dim W-r).\] A flag variety parametrizes nested
subspaces of prescribed dimensions. An affine paving of a variety means a finite filtration by closed
subvarieties whose successive differences are affine spaces.
For a Grassmannian or flag variety, one obtains such a
filtration by ordering the Schubert cells compatibly with
their closure relations. In particular, the cohomology of
these projective varieties is Tate.

Let $k$ be a field, set $\cO=k[[t]]$, and write
$W=k^{10}$. Let $\bfone=(1,\ldots,1)\in W$.
For $u,u'\in W$, define their coordinatewise product by
\[
 u\circled u'=(u_1u'_1,\ldots,u_{10}u'_{10}).
\]
For a linear subspace $U\subseteq W$, set
\[
 U^{\circled2}
 =\Span_k\{u\circled u':u,u'\in U\}.
\]
Consider coordinate projections $\pi_4:W\longrightarrow k^4$ defined by $(a_1,\ldots,a_{10})\mapsto(a_7,a_8,a_9,a_{10})$, and $\pi_8:W\longrightarrow k^8$, given by $(a_1,\ldots,a_{10})\mapsto(a_3,\ldots,a_{10})$. Let $\operatorname{Fl}(4,8;W)$ denote the flag variety
parametrizing pairs of subspaces $U\subset V\subset W$
with $\dim U=4$ and $\dim V=8$. Let $\mathcal C_k$ be
its reduced closed subvariety defined by
\begin{equation}\label{eq:flag-incidence}
 \bfone\in U\quad\text{and}\quad U^{\circled2}\subseteq V.
\end{equation}
Write $\mathcal C_k^\circ$ for the open subvariety
on which the restrictions
\begin{equation}\label{eq:bigcells-linear}
 \pi_4|_U:U\longrightarrow k^4\quad\text{and}\quad
 \pi_8|_V:V\longrightarrow k^8
\end{equation}
are linear isomorphisms. Thus, on $\mathcal C_k^\circ$,
a vector of $U$ is uniquely determined by its last four
coordinates, and a vector of $V$ is uniquely determined
by its last eight coordinates. Each condition is the nonvanishing of the determinant of the indicated
coordinate projection. These are the two \emph{big-cell conditions}
used below. Equivalently, $U$ is the graph of a linear map
$k^{\{7,8,9,10\}}\to k^{\{1,\ldots,6\}}$, and $V$ is the graph of a
linear map $k^{\{3,\ldots,10\}}\to k^{\{1,2\}}$, with the additional
incidence and multiplication conditions in
\eqref{eq:flag-incidence}.
\begin{proposition}\label{prop:flag-incidence}
Let $F_k$ be the reduced fixed locus of loop rotation
on the $\alpha_0$ HNF scheme over $k$. There is an
isomorphism of $k$-varieties
\[
 F_k\simeq\mathcal C_k^\circ.
\]
Under this isomorphism, a pair $(U,V)\in\mathcal C_k^\circ$
corresponds to the lattice
\[
 R_{U,V}
 =k\bfone\oplus tU\oplus t^2V\oplus t^3\cO^{10}
 \subseteq\cO^{10}.
\]
\end{proposition}

\begin{proof}
Let $e_1,\ldots,e_{10}$ be the standard basis of $k^{10}$.
For a matrix $B_F$, define
\[
\begin{split}
& u_j=e_j+\sum_{i=1}^6x_{ij}e_i\quad \text{for}\quad 7\le j\le9,\\
& v_j=e_j+y_{1j}e_1+y_{2j}e_2\quad \text{for}\quad3\le j\le6.
 \end{split}
\]
The coordinate matrix of the ordered list $e_1,e_2,v_3,v_4,v_5,v_6,u_7,u_8,u_9,\bfone$ is
\[
 H=
 \begin{pmatrix}
 I_2&Y&P&\bfone_2\\
 0&I_4&Q&\bfone_4\\
 0&0&I_3&\bfone_3\\
 0&0&0&1
 \end{pmatrix},
\]
where $\bfone_a$ denotes the column of $a$ ones.
This matrix is upper triangular with diagonal entries
equal to $1$, so the listed vectors form a basis of $k^{10}$.

Set
\[
 U=\Span_k(u_7,u_8,u_9,\bfone)\quad \text{and}\quad V=\Span_k(v_3,v_4,v_5,v_6,u_7,u_8,u_9,\bfone).
\]
Then $\bfone\in U\subset V$, with $\dim U=4$ and
$\dim V=8$. In these bases, the matrices of
$\pi_4|_U$ and $\pi_8|_V$ are the lower-right
$4\times4$ and $8\times8$ blocks of $H$, respectively.
Both are upper triangular with diagonal entries equal
to $1$. Thus the projection conditions
\eqref{eq:bigcells-linear} hold.

Let $R\subseteq\cO^{10}$ be the full HNF lattice.
Its generators are $t^3e_1,t^3e_2,t^2v_3,t^2v_4,t^2v_5,t^2v_6,
tu_7,tu_8,tu_9,\bfone$. The constant vectors in this list form the basis given
by $H$. Since each generator is multiplied by a power
of $t$ at most three, $R$ contains $t^3\cO^{10}$.
More explicitly, the coefficient of $t^0$ in an element
of $R$ belongs to $k\bfone$, the coefficient of $t$
belongs to $U$, and the coefficient of $t^2$ belongs
to $V$. Every choice of these three coefficients is
obtained from the displayed generators, and all higher
coefficients are unrestricted. Hence
\[
 R=R_{U,V}
 =k\bfone\oplus tU\oplus t^2V\oplus t^3\cO^{10}.
\]
In particular, its colength is
\[
 \dim_k(\cO^{10}/R)
 =(10-1)+(10-4)+(10-8)=17.
\]

We now check multiplication. The vector $\bfone$ is
the identity for coordinatewise multiplication, so
multiplication by an element of $k\bfone$ preserves $R$.
A product of terms whose degrees add to at least three
belongs to $t^3\cO^{10}\subseteq R$. The only remaining
products are
\[
 (tu)\circled(tu')=t^2(u\circled u'),
\]for $u,u'\in U$. By the displayed decomposition of $R$, such a product
belongs to $R$ if and only if $u\circled u'\in V$.
Thus $R$ is closed under multiplication if and only if $U^{\circled2}\subseteq V$. A point of $F_k$ therefore determines a point of
$\mathcal C_k^\circ$.

Conversely, let $(U,V)\in\mathcal C_k^\circ$. Using the
two projection isomorphisms, define
\[
 u_j=(\pi_4|_U)^{-1}\bigl(\pi_4(e_j)\bigr)\quad \text{for}\quad 7\le j\le9,
\]
and
\[
 v_j=(\pi_8|_V)^{-1}\bigl(\pi_8(e_j)\bigr)
\quad \text{for}\quad 3\le j\le6.
\]
The prescribed projections force these vectors to have
the forms
\[\begin{split}& u_j=e_j+\sum_{i=1}^6x_{ij}e_i,\\
& v_j=e_j+y_{1j}e_1+y_{2j}e_2.
 \end{split}
\]
They uniquely determine the eighteen coefficients
$x_{ij}$ and the eight coefficients $y_{ij}$.
Together with $\bfone$, they give the bases of $U$
and $V$ used above: their projected coordinate matrices
are the same invertible triangular blocks of $H$.

These coefficients reconstruct a unique matrix $B_F$.
Its full lattice is $R_{U,V}$, which is closed under
multiplication because $U^{\circled2}\subseteq V$.
It therefore defines a point of $F_k$. The two
constructions are inverse.

Finally, these constructions are morphisms. In the
forward direction, the basis matrices for $U$ and $V$
have polynomial entries in the coefficients of $B_F$,
and their indicated maximal minors are equal to $1$.
They therefore define regular maps to the two
Grassmannians. In the reverse direction, the projection
conditions express $U$ and $V$ as graphs of linear maps
to the omitted coordinates. The recovered $x_{ij}$
and $y_{ij}$ are entries of these graph maps, hence
regular functions on the stated charts.
 Thus the
constructions give inverse morphisms between the
reduced varieties $F_k$ and $\mathcal C_k^\circ$.
\end{proof}

\begin{remark}
The Smith exponents of a full lattice $L\subseteq\cO^m$
are the integers $a_1\le\cdots\le a_m$ defined by
\[
 \cO^m/L\simeq\bigoplus_{i=1}^m\cO/(t^{a_i}).
\]
A basis adapted to $k\bfone\subset U\subset V\subset k^{10}$
shows that $R_{U,V}$ has Smith exponents
\[
 (0,1,1,1,2,2,2,2,3,3).
\]

Let $S_k$ be the reduced locus in the $\alpha_0$ HNF
scheme defined by \eqref{eq:fixed-coords}, without imposing
\eqref{eq:six-zero}. Then $S_k\simeq F_k\times\A_k^6$. Indeed, after splitting off the scalar direction as in
Lemma~\ref{lem:direct-lattice-reduction}, the residue
flag has dimensions $3$ and $7$ in $k^9$.
Lemma~\ref{lem:two-layer-lattices} parametrizes its
lattice lifts by $\operatorname{Hom}_k(U_0,k^9/V_0)$ with $\dim U_0=3$ and $\dim V_0=7$. In the HNF bases, the six entries of this homomorphism
are precisely $y_{ij}$ with $i=1,2$ and $j=7,8,9$.
Multiplicative closure depends only on the residue flag,
so these six coordinates are unrestricted. Setting them
equal to zero recovers $F_k$.
\end{remark}
\section{Elliptic curves with marked points}\label{sec:elliptic}

In this section, we consider flags $\bfone\in U\subset V\subset k^{10}$ with
$\dim U=4$, $\dim V=8$, and $U^{\circled2}\subseteq V$. For the sake of discussion, first omit the projection conditions
\eqref{eq:bigcells-linear}. Choose a basis $\bfone,x,y,z$
of $U$. The ten coordinate functionals on $k^{10}$ give
ten ordered points
\[
 P_i=[1:x_i:y_i:z_i]\in\Pp^3
\]
for $1\le i\le10$.
A quadratic relation among the vectors $\bfone,x,y,z$,
with multiplication taken coordinatewise, is precisely
a quadratic form vanishing at all the $P_i$.
Since $\Sym^2U$ has dimension ten and its multiplicative image $U^{\circ 2}$ lies in the eight-dimensional space $V$, there
are at least two independent quadratic forms vanishing on these points. We study the locus where the ten points are distinct,
the space of quadratic relations has dimension exactly
two, and the common zero scheme of these quadrics is
smooth. Their intersection is then a genus-one curve
$E\subset\Pp^3$ of degree four, and the first marked
point supplies an origin. This embedding is called an
elliptic normal quartic. On this locus,
$\dim U^{\circled2}=8$, so $V=U^{\circled2}$. We show that this is described by elliptic curves
with ten ordered distinct markings, a degree-four
line bundle $L$, and a projective section $[s]$ avoiding those
markings.

Over finite fields, inclusion--exclusion counts the
choices of $(L,[s])$. Summing over the marked elliptic
curves then expresses the point count through moments
of their Frobenius traces up to degree ten. Birch's
tenth-moment formula introduces the coefficient
$\tau(p)$ of the weight-twelve cusp form $\Delta$.
We subsequently impose the two HNF projection
conditions \eqref{eq:bigcells-linear} and show that the excluded loci contribute
no Tate twist of the object attached to $\Delta$.

The multiplication map
\begin{equation}\label{eq:prelim-mult-map}
 \mu_U:\Sym^2U\longrightarrow k^{10}
\end{equation}
has image $U^{\circled2}$. Its $i$th coordinate evaluates the
corresponding quadratic form at $P_i$. Hence
\begin{equation}\label{eq:quadrics-kernel}
 \begin{split}
     &\ker\mu_U=H^0\bigl(\Pp^3,I_{\{P_1,\ldots,P_{10}\}}(2)\bigr),\\
     &\dim U^{\circled2}=10-\dim\ker\mu_U.
 \end{split}
\end{equation}
Here $I$ is the ideal sheaf of the reduced finite set, so repeated
points impose no additional condition. A two-dimensional space
of quadratic forms is called a pencil. The identification in \eqref{eq:quadrics-kernel} uses the
chosen basis of $U$. Intrinsically, the quadrics belong to
$\Sym^2U=H^0(\Pp(U^\vee),\cO(2))$, and $P_i$ is the
line in $U^\vee$ generated by the restriction of the $i$th
coordinate functional. This functional is nonzero because
it takes the value $1$ on $\bfone$. Changing the basis only
changes the projective coordinates; the kernel and its zero
scheme are intrinsic to $U$.

Let $\cE_4$ be the locus of these flags for which the $P_i$ are
distinct, $\dim\ker\mu_U=2$, and the common zero scheme of
this pencil is a smooth curve. On $\cE_4$ we have
$\dim U^{\circled2}=8$, so $V=U^{\circled2}$ and there is no
further choice of $V$. We use the characteristic-zero parameter
space for cohomology and its models over finite fields for point
counts.

A smooth proper geometrically connected genus-one curve $E$
with a point $q_0\in E(k)$ is an elliptic curve. The map
$q\mapsto\cO_E(q-q_0)$ identifies $E$ with $\Pic^0(E)$ (cf. \cite[Chapter~IV, Theorem~4.11]{Hartshorne};
see also \cite[Chapter~III, Proposition~3.4(c)--(d)]{SilvermanAEC}).
The space $\Pic^d(E)$ parametrizes degree-$d$ line bundles;
$L\mapsto L(-dq_0)$ identifies it with $\Pic^0(E)$.
Riemann--Roch gives $h^0(E,L)=d$, $h^1(E,L)=0$, where $d=\deg L>0$, and \[h^0(E,M)=
 \begin{cases}
 1,&M\simeq\cO_E,\\
 0,&M\not\simeq\cO_E
 \end{cases}
\]
when $\deg M=0$ (see
\cite[Chapter~IV, Theorem~1.3 and Example~1.3.6]{Hartshorne}).

\begin{lemma}\label{lem:elliptic-quartic}\label{lem:prelim-elliptic-quartic}
A smooth complete intersection of two quadrics in $\Pp^3$ is a
geometrically connected genus-one curve of degree four.
Conversely, a degree-four line bundle $L$ on a smooth proper
geometrically connected genus-one curve $E/k$ embeds $E$ in
$\Pp^3$. The multiplication map
\[
 \Sym^2H^0(E,L)\longrightarrow H^0(E,L^2)
\]
is surjective, with two-dimensional kernel, and the two quadrics
in this kernel cut out $E$ scheme-theoretically.
\end{lemma}

\begin{proof}
These assertions may be checked after extending $k$ to
an algebraic closure. The first assertion follows from
\cite[Lemma~5.16(ii) and Proposition~5.10(i)]{FisherInvariants},
with $n=4$.

Conversely, Riemann--Roch and
\cite[Chapter~IV, Corollary~3.2(b)]{Hartshorne}
show that $L$ embeds $E$ in $\Pp^3$.
The multiplication map is surjective by
\cite[Lemma~5.5]{FisherInvariants}. Since
$h^0(E,L)=4$ and $h^0(E,L^2)=8$, its kernel has
dimension two. By
\cite[Proposition~5.3]{FisherInvariants}, these two
quadrics generate the homogeneous ideal of the image.

The assertions over $k$ follow by faithfully flat
descent and cohomology base change. More explicitly, for an extension $K/k$, the natural maps
$H^0(E,L)\otimes_kK\to H^0(E_K,L_K)$ and
$H^0(E,L^2)\otimes_kK\to H^0(E_K,L_K^2)$ are
isomorphisms. The multiplication map and its kernel therefore
commute with extension of scalars. If its cokernel becomes
zero over $\bar k$, it was already zero over $k$, since
$\bar k/k$ is faithfully flat. The morphism defined by $L$
is a closed immersion for the same reason. Indeed, being a closed
immersion can be checked after faithfully flat base change.
Finally, let $Z$ be the common zero scheme of the kernel
quadrics. The inclusion $E\subseteq Z$ becomes an equality
over $\bar k$, so its ideal quotient becomes zero after
extension of scalars and is already zero over $k$. This gives
the asserted scheme-theoretic equality over $k$.

\end{proof}
For $n\ge1$, let $\cM_{1,n}$ denote the moduli stack of
smooth proper geometrically connected genus-one curves
with $n$ ordered distinct marked points. Choosing the
first marking as the origin identifies its objects with
elliptic curves carrying $n-1$ further ordered distinct
nonzero points. For $n=10,11$, every automorphism is
trivial, since a nonidentity elliptic-curve automorphism
fixes at most four points.

To obtain these spaces as varieties over $k$, choose
$N\ge3$ invertible in $k$. The full-level moduli scheme
$Y(N)$ and its universal elliptic curve
$\mathcal E_N\to Y(N)$ exist by
\cite[Corollary~4.7.2]{KatzMazur}. 

Let $T_n(N)$ be the open subset of the $(n-1)$-fold
fiber product of $\mathcal E_N$ over $Y(N)$ where the
chosen points are pairwise distinct and nonzero.
Since $\mathcal E_N$ is projective over the affine
scheme $Y(N)$, this open subset is quasi-projective.
For $n=10,11$, changing the level structure gives a
free action of $\operatorname{GL}_2(\Z/N\Z)$, and
\[
 \cM_{1,n}\simeq
 T_n(N)/\operatorname{GL}_2(\Z/N\Z).
\]
The quotient is a scheme by
\cite[Tag~07S7]{StacksProject}. Thus $\cM_{1,10}$ and
$\cM_{1,11}$ are fine moduli varieties.

Let $B$ be a variety and let $E$ be a locally free
$\cO_B$-module of rank $m$. We use the convention
\[
 \Pp(E)=\operatorname{Proj}_B\operatorname{Sym}(E^\vee).
\]
For a morphism $g:T\to B$, its $T$-points correspond
to line subbundles $\mathcal L\subseteq g^*E$.
Here a subbundle means a locally free subsheaf whose
quotient is locally free. Thus the fiber over
$b\in B$ is the projective space of lines in $E_b$.

For integers $0<r_1<\cdots<r_s<m$, the partial flag
bundle $\operatorname{Fl}_{r_1,\ldots,r_s}(E)$ represents
the functor assigning to $g:T\to B$ the chains of
subbundles
\[
 \mathcal U_1\subset\cdots\subset\mathcal U_s
 \subset g^*E\quad\text{with}\quad \operatorname{rank}\mathcal U_i=r_i.
\]
The Grassmannian bundle $\operatorname{Gr}_r(E)$ is
the case $s=1$ and $r_1=r$.

A torsor under a vector bundle $E\to B$ is a
$B$-scheme which is Zariski locally isomorphic to
$E$, with $E$ acting by translations. If $E$ has
rank $a$, such a torsor is therefore a Zariski
locally trivial bundle with fiber $\A^a$.

The following lemma gives $[X]=[F][B]$ and describes
the relative compactly supported cohomology as sums
of constant Tate sheaves.
\begin{lemma}\label{revprelim:tate-bundles}
Let $B$ be a variety over $\Q$. Suppose that $f:X\to B$
is a Zariski locally trivial affine-space bundle,
a projective bundle, or a Grassmannian or partial flag
bundle associated to a vector bundle.
Let $F$ be its standard fiber, and write
$P_F(T)=\sum_\lambda T^{d_\lambda}$ for the polynomial
given by its usual affine-cell decomposition. Then
\[
 [X]=P_F(\LL)[B].
\]
In both realizations, every simple constituent of
$H_c^i(X)$ is a Tate twist of a simple constituent of
$H_c^j(B)$ for some $j$.
\end{lemma}

\begin{proof}
Choose a finite locally closed decomposition
$B=\coprod_\alpha B_\alpha$ over which the bundle
is trivial. The scissor relation gives
\[
 [X]=\sum_\alpha[B_\alpha][F]
     =P_F(\LL)[B].
\]

Let $f:X\to B$ be an affine-space bundle of fiber
dimension $a$. For every geometric point $\bar b\to B$,
compact-support base change identifies
\[
 \bigl(R^qf_!\Q_\ell\bigr)_{\bar b}
 \simeq H_c^q(X_{\bar b},\Q_\ell)
 \simeq H_c^q(\A^a_{\bar b},\Q_\ell).
\]
The compactly supported cohomology of affine space is
\[
 H_c^q(\A^a_{\bar k},\Q_\ell)=
 \begin{cases}
 \Q_\ell(-a),&q=2a,\\
 0,&q\ne2a,
 \end{cases}
\]
where $\ell\ne\operatorname{char}(k)$; see
\cite[\S4, Example~(iv)]{BjornerEkedahl}.
Thus every geometric stalk of
$R^qf_!\Q_\ell$ vanishes when $q\ne2a$, and consequently
$R^qf_!\Q_\ell=0$ in these degrees.

Consider the
relative trace map
\[
 \operatorname{Tr}_f:
 R^{2a}f_!\Q_\ell(a)\longrightarrow\Q_{\ell,B}
\]
of \cite[Expos\'e~XVIII, Th\'eor\`eme~2.9]{SGA4III}.
Its compatibility with base change identifies its
map on the stalk at $\bar b$ with
\[
 H_c^{2a}(\A^a_{\bar b},\Q_\ell(a))
 \xrightarrow{\sim}\Q_\ell,
\]
the affine-space trace isomorphism constructed in
\cite[Expos\'e~XVIII, (2.8.1)]{SGA4III}.
A morphism of \'etale sheaves is an isomorphism if
it is an isomorphism on every geometric stalk.
Hence the relative trace is an isomorphism, giving
$R^{2a}f_!\Q_\ell\simeq\Q_{\ell,B}(-a)$.

Now apply the compact-support Leray spectral sequence
\[
 E_2^{p,q}
 =H_c^p(B,R^qf_!\Q_\ell)
 \Longrightarrow H_c^{p+q}(X,\Q_\ell).
\]
All rows except $q=2a$ vanish. In total degree $i$,
the only surviving term is therefore
\[
 E_2^{i-2a,2a}
 =H_c^{i-2a}(B,\Q_{\ell,B}(-a))
 =H_c^{i-2a}(B,\Q_\ell)(-a).
\]
There are no nonzero differentials, and the resulting
filtration has only one nonzero graded piece. This
proves
\[
 H_c^i(X,\Q_\ell)
 \simeq H_c^{i-2a}(B,\Q_\ell)(-a).
\]
Since the trace and base-change maps are defined over
$\Q$, this isomorphism respects the $G_\Q$-action.

For projective and Grassmannian bundles, the cohomology
of each fiber has a basis obtained by restricting
algebraic classes on $X$. These are powers of the
hyperplane class for projective bundles and Schubert
classes for Grassmannian bundles; see
\cite[Proposition~14.6.5]{FultonIntersection}.
Pullback from $B$, followed by cup product with these
classes, gives
\[
 H_c^i(X)\simeq
 \bigoplus_r H_c^{i-2r}(B)(-r)^{\oplus c_r},
\]where $ P_F(T)=\sum_r c_rT^r$. Over an open set where the bundle is trivial, this
is the K\"unneth formula. The compact-support
Mayer--Vietoris sequence then gives the isomorphism
over $B$; compare \cite[Theorem~23.2]{MilneLEC}.
Because the classes are algebraic and defined over
$\Q$, the resulting maps respect mixed Hodge
structures in Betti cohomology and the Galois
action in $\ell$-adic cohomology.

A partial flag bundle is a tower of Grassmannian
bundles, so its formula follows by applying the
Grassmannian formula at each stage.
\end{proof}

\begin{proposition}\label{prop:moduli}
The unrestricted locus $\cE_4$ parametrizes isomorphism classes of data
\[
 (E;q_1,\ldots,q_{10};L,[s]),
\]
where $(E;q_1,\ldots,q_{10})\in\cM_{1,10}$,
$L\in\Pic^4(E)$, and $[s]\in\Pp H^0(E,L)$ satisfies
$s(q_i)\ne0$ for every $i$.
\end{proposition}

\begin{proof}
Let $(U,V)\in\cE_4$ and choose a basis
$\bfone,x,y,z$ of $U$. Write $X_0,X_1,X_2,X_3$
for the corresponding homogeneous coordinates on
$\Pp(U^\vee)$. By definition, the two quadrics in
$\ker\mu_U$ cut out a smooth curve $E$. By
Lemma~\ref{lem:elliptic-quartic}, this is a
geometrically connected genus-one curve of degree
four. Set $L=\cO_E(1)$, $q_i=P_i$ and $s=X_0|_E$. The points $q_i$ are distinct by the definition of
$\cE_4$. Since $P_i=[1:x_i:y_i:z_i]$, the section
$s$ does not vanish at any $q_i$. Changing the
chosen basis of $U$, with $\bfone$ still first,
changes the projective coordinates and carries
$E$, its markings, and the section $s$ to the
corresponding objects in the new coordinates.
Thus the isomorphism class of
$(E;q_1,\ldots,q_{10};L,[s])$ is independent of
the chosen basis.

Conversely, suppose that such data are given.
By the Riemann--Roch theorem, 
\[\dim H^0(E,L)=4.\] Consider the map
\[
 \operatorname{ev}_s:H^0(E,L)\longrightarrow k^{10},
\]
defined by 
\[\operatorname{ev}_s(\sigma):=
 \left(
 \frac{\sigma(q_1)}{s(q_1)},\ldots,
 \frac{\sigma(q_{10})}{s(q_{10})}
 \right).\]
If $\operatorname{ev}_s(\sigma)=0$, then $\sigma$
vanishes at all ten marked points. A nonzero
section of a degree-four line bundle has a zero
divisor of degree four, so this is impossible
unless $\sigma=0$. Hence $\operatorname{ev}_s$
is injective. Its image $U$ has dimension four
and contains $\bfone=\operatorname{ev}_s(s)$.

To determine $U^{\circled2}$, also consider
\[
\operatorname{ev}_{s^2}:H^0(E,L^2)\longrightarrow k^{10}.
\]
This map is injective for the same reason. Indeed, since
$\deg L^2=8$, we find that a nonzero section cannot vanish
at ten distinct points. Moreover,
\[
 \operatorname{ev}_s(\sigma)\circled
 \operatorname{ev}_s(\tau)
 =
 \operatorname{ev}_{s^2}
(\sigma\tau)
\]for all $\sigma,\tau\in H^0(E,L)$.
By Lemma~\ref{lem:elliptic-quartic}, the
multiplication map
\[
 \mu_L:\Sym^2H^0(E,L)\longrightarrow H^0(E,L^2)
\]
is surjective. Thus every section of $L^2$ is a
linear combination of products of sections of
$L$, and the preceding identity gives
\[
 U^{\circled2}
 =\operatorname{ev}_{s^2}\bigl(H^0(E,L^2)\bigr).
\]
The Riemann--Roch theorem then gives $\dim H^0(E,L^2)=8$.
Since $\operatorname{ev}_{s^2}$ is injective,
we obtain $\dim U^{\circled2}=8$.

We next study the quadratic relations.
The isomorphism
$\operatorname{ev}_s:H^0(E,L)\xrightarrow{\sim}U$
implies that
\[
 \mu_U\circ\Sym^2(\operatorname{ev}_s)
 =
 \operatorname{ev}_{s^2}\circ\mu_L.
\]
For $Q\in\Sym^2H^0(E,L)$, injectivity of
$\operatorname{ev}_{s^2}$ therefore implies that $\mu_U\bigl(\Sym^2(\operatorname{ev}_s)(Q)\bigr)=0$ if and only if $\mu_L(Q)=0$. Consequently, $\ker\mu_U$ corresponds exactly
to $\ker\mu_L$. The latter is the two-dimensional
space of quadrics vanishing on the embedding
\[
 \iota_L:E\hookrightarrow
 \Pp\bigl(H^0(E,L)^\vee\bigr)
\]
defined by the complete linear system of $L$.
By Lemma~\ref{lem:elliptic-quartic}, these two
quadrics cut out $\iota_L(E)$.

The coordinate points are recovered as well.
Choose a basis $s,\sigma_1,\sigma_2,\sigma_3$
of $H^0(E,L)$. The corresponding basis of $U$
is $\bfone,x,y,z$, where
\[
 x_i=\frac{\sigma_1(q_i)}{s(q_i)},\qquad
 y_i=\frac{\sigma_2(q_i)}{s(q_i)}\quad\text{and}\quad
 z_i=\frac{\sigma_3(q_i)}{s(q_i)}.
\]
Hence
\[
 P_i=[1:x_i:y_i:z_i]
 =
 [s(q_i):\sigma_1(q_i):\sigma_2(q_i):\sigma_3(q_i)]
 =\iota_L(q_i).
\]
In particular, the $P_i$ are distinct. The first
coordinate section restricts to $s$, and the
hyperplane bundle restricts to $L$, so this
construction recovers the markings, $L$, and
$[s]$. Since $\bfone\in U$, every $u\in U$
equals $\bfone\circled u$ and therefore belongs
to $U^{\circled2}$. Taking $V=U^{\circled2}$
gives a flag in $\cE_4$.

Finally, start with a flag $(U,V)\in\cE_4$.
The restrictions of $X_0,X_1,X_2,X_3$ to its
curve $E$ form a basis of $H^0(E,L)$.
Indeed, a linear relation among these restrictions
would vanish at every $P_i$, and hence give a
linear relation among $\bfone,x,y,z$ in $k^{10}$.
They are therefore independent, and
$\dim H^0(E,L)=4$. We then find that
\[
 \operatorname{ev}_s(X_0|_E)=\bfone,\qquad
 \operatorname{ev}_s(X_1|_E)=x,\qquad
 \operatorname{ev}_s(X_2|_E)=y\quad \text{and}\quad
 \operatorname{ev}_s(X_3|_E)=z.
\]
Thus the reconstructed subspace is exactly $U$.
On $\cE_4$ we have $V=U^{\circled2}$, so $V$
is recovered too. The two constructions are
therefore inverse.
\end{proof}

Set $B=\cM_{1,10}$. Thus $B$ parametrizes smooth
genus-one curves with ten ordered distinct marked
points $(E;q_1,\ldots,q_{10})$. The universal curve
$\mathcal C\to B$ has fiber $E$ over this marked curve,
and each marking gives a section $q_i:B\to\mathcal C$.
We use $q_1$ as the origin on each fiber. The relative degree-four Picard scheme
$\mathcal P^4\to B$ parametrizes the additional choice
of an isomorphism class of degree-four line bundle $L$
on $E$. Its fiber over a marked curve is $\Pic^4(E)$.
The superscript records the degree of the line bundle.

The relative
Grothendieck ring $K_0(\operatorname{Var}/B)$ is generated by classes $[Y\to B]$ of varieties
equipped with a morphism to $B$, and its defining
relation is
\[
 [Y\to B]=[Z\to B]+[Y\setminus Z\to B]
\]
for a closed subvariety $Z\subseteq Y$.
Multiplication is given by fiber product over $B$.
We suppress the structure maps and write $[Y]$.
The class $[B]$ is the multiplicative identity, and
$\LL=[B\times\A^1\to B]$. In particular,
$\LL^r[Y]$ is the class of $\A^r\times Y$ over $B$.
The projective-bundle formula gives
$[Y]=(1+\LL+\cdots+\LL^a)[S]$ for a projective bundle
$Y\to S$ with fiber $\Pp^a$. Set
\[B_4(T)=T^3-9T^2+36T-84.\]

\begin{lemma}\label{lem:fiber-class}
In $K_0(\operatorname{Var}/B)$, we have
\begin{equation}\label{eq:fiber-relative}
 [\cE_4]=B_4(\LL)[\mathcal P^4]+210[B].
\end{equation}
For the compactly supported Euler classes of the
total spaces, this gives
\begin{equation}\label{eq:E4-class}
 \chi_c(\cE_4)
 =B_4(\LL)\chi_c(\cM_{1,11})
  +(10B_4(\LL)+210)\chi_c(\cM_{1,10}).
\end{equation}
Moreover, let $E/\F_p$ have ten ordered distinct
rational markings, and set $N_E=\#E(\F_p)$.
The number of pairs $(L,[s])$ over this fixed
marked curve, with $\deg L=4$ and $s(q_i)\ne0$
for every $i$, is
\begin{equation}\label{eq:elliptic-section-count}
 N_EB_4(p)+210.
\end{equation}
\end{lemma}

\begin{proof}
Put $B=\cM_{1,10}$. By Proposition~\ref{prop:moduli},
$\cE_4$ is obtained from the projective bundle of
pairs $(L,[s])$ over $\mathcal P^4$ by removing
the ten loci $s(q_i)=0$.

For $J\subseteq\{1,\ldots,10\}$, set
$D_J=\sum_{j\in J}q_j$. If $|J|\le3$,
Riemann--Roch and cohomology and base change show
that sections vanishing along $D_J$ form a
projective bundle with fiber $\Pp^{3-|J|}$
over $\mathcal P^4$.

If $|J|=4$, such a section exists precisely when
$L\simeq\cO_E(D_J)$ and is then unique up to scalar.
The corresponding locus is a copy of $B$, given
by $\cO(D_J)$ and its canonical section.
If $|J|\ge5$, the locus is empty.

Inclusion--exclusion therefore gives
\[
 [\cE_4]=[\mathcal P^4]
 \bigl([\Pp^3]-10[\Pp^2]+45[\Pp^1]-120\bigr)
 +210[B].
\]
The expression in parentheses is $B_4(\LL)$,
proving \eqref{eq:fiber-relative}.

The map $q\mapsto\cO_E(q+3q_1)$ identifies
$\mathcal P^4$ with the universal curve over $B$.
Its ten marked sections are disjoint copies of
$B$, and their complement is $\cM_{1,11}$. Hence
\[
 [\mathcal P^4]=[\cM_{1,11}]+10[B].
\]
Substituting this identity, forgetting the maps
to $B$, and applying either compactly supported
realization proves \eqref{eq:E4-class}.

Finally, the same inclusion--exclusion calculation
over $\F_p$ replaces each projective-space class
by its rational point count. Since
$\#\Pic^4(E)(\F_p)=N_E$, it gives
$N_EB_4(p)+210$, proving
\eqref{eq:elliptic-section-count}.
\end{proof}

Write
\[
 \Delta(q)=q\prod_{r\ge1}(1-q^r)^{24}
          =\sum_{r\ge1}\tau(r)q^r
\]
for the normalized cusp form of weight $12$ and level one.

For an integer $a\ge0$, write
$(X)_a=X(X-1)\cdots(X-a+1)$, with $(X)_0=1$.
For $E/\F_p$, set $t_E=p+1-\#E(\F_p)$ and
\[
 M_j(p)=\sum_{[E]/\F_p}
       \frac{t_E^j}{|\operatorname{Aut}_{\F_p}(E,0)|}.
\]
The sum runs over isomorphism classes of elliptic curves with
their origins. The denominator is the group of automorphisms
defined over $\F_p$ which fix the origin. Let $\delta_{i,j}$ denote the delta function, equal to $1$ if $i=j$ and $0$ otherwise.

\begin{lemma}\label{lem:Birch-moments}
There are polynomials $m_0,\ldots,m_{10}\in\Z[T]$ such that,
for every prime $p\ge5$,
\[
 M_j(p)=m_j(p)-\delta_{j,10}\tau(p)
\]for $0\le j\le10$. For odd $j$, both $M_j$ and $m_j$ are zero.
Thus the only moment containing a cusp-form coefficient is the
tenth. In our normalization,
$M_{10}(p)=42p^6-90p^4-75p^3-35p^2-9p-1-\tau(p)$.
\end{lemma}

\begin{proof}
These are the consequences of Birch's moment formulas in
\cite[Theorem~1]{KaplanPetrow2017}. Their probability measure
assigns mass $1/(p|\operatorname{Aut}_{\F_p}(E,0)|)$ to $E$,
so their expectation satisfies $p\mathbb E_p(t_E^j)=M_j(p)$.
In this normalization the moments below degree ten are
polynomials, and the tenth is a polynomial minus $\tau(p)$.
Quadratic twisting changes $t_E$ to $-t_E$ and preserves the
automorphism-group order, so the odd moments vanish.
\end{proof}

\begin{proposition}\label{prop:elliptic-point-count}
There is a polynomial $P_4\in\Z[T]$ such that
\begin{equation}\label{eq:elliptic-point-count}
 \#\cE_4(\F_p)=P_4(p)-B_4(p)\tau(p)
\end{equation}
for every sufficiently large prime $p$.
\end{proposition}

\begin{proof}
Use $q_1$ as the origin and set $N_E=\#E(\F_p)$.
The remaining markings have $(N_E-1)_9$ choices, and
Lemma~\ref{lem:fiber-class} counts $(L,[s])$ over each choice.
For $p\ge5$, an origin-preserving automorphism has the form
$(x,y)\mapsto(u^2x,u^3y)$ on a short Weierstrass model.
If it is nonidentity, it fixes at most four points: when
$u^2=1$ its affine fixed points have $y=0$, and otherwise
they have $x=0$. Its action on ten distinct markings is
therefore free. Proposition~\ref{prop:moduli} gives
\begin{equation}\label{eq:elliptic-mass-count}
 \#\cE_4(\F_p)=
 \sum_{[E]/\F_p}
 \frac{(N_E-1)_9\bigl(N_EB_4(p)+210\bigr)}
      {|\operatorname{Aut}_{\F_p}(E,0)|}.
\end{equation}
The correspondence in that proposition holds over
$\Z[1/N_0]$ for a suitable $N_0$, so this formula comsetes
the point count of our parameter space for all sufficiently
large primes. The use of projective sections and the moduli
correspondence already removes section scalars and basis choices.

Set
\[
\begin{split}& F(T,X)=B_4(T)(X)_{10}+210(X-1)_9,\\
& F(T,T+1-Y)=\sum_{j=0}^{10}c_j(T)Y^j.
 \end{split}
\]
Here $c_j\in\Z[T]$. Since $(X)_{10}$ is monic of degree ten
and $(X-1)_9$ has degree nine, $c_{10}(T)=B_4(T)$.
Substituting $N_E=p+1-t_E$ into
\eqref{eq:elliptic-mass-count} gives
\[
 \#\cE_4(\F_p)=\sum_{j=0}^{10}c_j(p)M_j(p).
\]
By Lemma~\ref{lem:Birch-moments}, this is
$P_4(p)-B_4(p)\tau(p)$, where
$P_4(T)=\sum_{j=0}^{10}c_j(T)m_j(T)\in\Z[T]$.
\end{proof}

We use the trace formula as recalled in Section~\ref{sec:prelim}:
\begin{equation}\label{eq:prelim-trace}
 \#X(\F_q)=\sum_i(-1)^i
 \Tr\bigl(\Frob_q\mid
          H_c^i(X_{\overline{\F}_q},\Q_\ell)\bigr),
\end{equation}for $\ell\nmid q$. Here $\Frob_q$ is geometric Frobenius. Its action on
$\Q_\ell(-r)$ is $q^r$, so $P(q)$ is the trace of $P(\LL)$.

\begin{lemma}\label{total:lem-trace-criterion}
Let $V\in K_\ell$ be unramified outside finitely many primes. If
$\Tr(\Frob_p\mid V)=0$ for every sufficiently large prime $p$,
then $V=0$. In particular, let $\mathscr X$ be a separated finite-type model
over $\Z[1/N]$ of a variety $X/\Q$. If
$\#\mathscr X(\F_p)=P(p)$ for all sufficiently large primes and
some $P\in\Q[T]$, then $\chi_c^\ell(X)=P(\LL)$ in $K_\ell$.
\end{lemma}

\begin{proof}
We clear denominators and write \[DV=[V^+]-[V^-]\] with $V^+,V^-$
semisimple representations. The Chebotarev density theorem implies that the
Frobenius conjugacy classes outside any finite set are dense.
Continuity extends their trace equality to every element of $G_\Q$.
The Brauer--Nesbitt theorem then gives $V^+\simeq V^-$, hence $V=0$;
see \cite[Chapter~I, Section~2.2, Corollary~2(a), and Section~2.3]
{SerreAbelianLadic}.

For the second assertion, enlarge $N$ so that the compactly supported
cohomology sheaves of $\mathscr X\to\Spec\Z[1/N\ell]$ are lisse.
Then \eqref{eq:prelim-trace} gives
\[
 \#\mathscr X(\F_p)=
 \Tr\bigl(\Frob_p\mid\chi_c^\ell(X)\bigr)
\]for $p\nmid N\ell$. Subtract the trace of $P(\LL)$ and apply the first assertion.
\end{proof}

A rational mixed Hodge structure consists of a
finite-dimensional $\Q$-vector space $H$, a finite
increasing weight filtration $W_\bullet$ on $H$,
and a finite decreasing Hodge filtration $F^\bullet$
on $H_{\mathbb C}=H\otimes_\Q\mathbb C$. Each graded piece
$\operatorname{Gr}_m^W H=W_mH/W_{m-1}H$, with its
induced Hodge filtration, is a pure Hodge structure
of weight $m$. Explicitly, it has a decomposition
\[
 (\operatorname{Gr}_m^W H)_{\mathbb C}
 =\bigoplus_{p+q=m}H_m^{p,q},
\]
$\overline{H_m^{p,q}}=H_m^{q,p}$
with \[F^a(\operatorname{Gr}_m^W H)_{\mathbb C}
=\bigoplus_{p\ge a}H_m^{p,m-p}.\]
Thus the weight filtration separates the different
weights, while the Hodge filtration describes the
Hodge types within each weight;
see \cite[\S2.3]{DeligneHodgeII}.

Deligne's theory equips both $H^i(X,\Q)$ and
$H_c^i(X,\Q)$ with canonical mixed Hodge structures
for every complex algebraic variety $X$. For
smooth projective $X$, these structures are pure
of weight $i$; see \cite{DeligneHodgeII,DeligneHodgeIII}.
The one-dimensional Tate structure $\Q(-r)$ has
Hodge type $(r,r)$ and weight $2r$. Tensoring with
$\Q(-r)$ shifts every Hodge type $(p,q)$ to
$(p+r,q+r)$, and therefore preserves the
differences $p-q$.

The Hodge level of a mixed Hodge structure $H$ is
the largest $|p-q|$ among the Hodge types occurring
in its weight-graded pieces; we set $\lev(0)=0$.
For a Hodge--Tate representation, its Hodge--Tate
spread is the difference between its largest and
smallest Hodge--Tate weights. We use the convention
that $\Q_\ell(-1)$ has Hodge--Tate weight $1$.
Both Hodge level and Hodge--Tate spread are
unchanged by Tate twists.

 Let $S_{12}$ be the rank-two object attached to $\Delta$.
The form $\Delta$ spans the level-one cusp forms of weight $12$;
there are none of smaller weight. Its Hodge types are $(11,0),(0,11)$,
and its $\ell$-adic realization, denoted by $S_{12,\ell}$, has
Hodge--Tate weights $0,11$ and geometric-Frobenius polynomial
\[
 X^2-\tau(p)X+p^{11}
\]for $p\ne\ell$.

For a virtual realization $W$, let $m_r(W)$ denote
the signed multiplicity of the simple object
$S_{12}(r)$ in $W$. Put
\[
 [W]_{S_{12}}
 :=\sum_{r\in\Z}m_r(W)\,S_{12}(r).
\]
Thus we retain the contributions of $S_{12}$ and
its Tate twists, with their multiplicities and signs.
In the $\ell$-adic realization, we use $S_{12,\ell}$
in place of $S_{12}$. In particular, $[\chi_c(Z)]_{S_{12}}=0$ is a statement about the
alternating sum of the cohomology groups. For each twist, it says
that the sum of its multiplicities in even degrees equals the sum
in odd degrees. The stronger assertion that no such twist occurs
in any cohomology group will be stated explicitly when it is used.

\begin{proposition}\label{prop:M1-S12}
In the Grothendieck group of rational mixed Hodge
structures, we have
\begin{equation}\label{eq:M1-S12}
 [\chi_c(\cM_{1,10})]_{S_{12}}=0\quad\text{and}\quad
 [\chi_c(\cM_{1,11})]_{S_{12}}=-S_{12}.
\end{equation}
\end{proposition}

\begin{proof}
These identities follow from Getzler's calculation
of the compactly supported Serre characteristic;
see \cite[Corollary~5.4 and equation~(5.6)]{Getzler99}.
His formula expresses $\chi_c(\cM_{1,10})$ as a
polynomial in $\LL$, and $\chi_c(\cM_{1,11})$
as a polynomial in $\LL$ minus $S_{12}$.
Taking the $S_{12}$-parts gives the result.
\end{proof}

\begin{corollary}\label{cor:unrestricted-S12}
In the rational Grothendieck group $K_\ell$,
\begin{equation}\label{eq:elliptic-elladic-class}
 \chi_c^\ell(\cE_4)=P_4(\LL)-B_4(\LL)S_{12,\ell}.
\end{equation}
In either realization, the unrestricted smooth elliptic-quartic
locus satisfies
\begin{equation}\label{eq:unrestricted-S12}
 [\chi_c(\cE_4)]_{S_{12}}=-B_4(\LL)S_{12}.
\end{equation}
\end{corollary}

\begin{proof}
The trace formula, \eqref{eq:elliptic-point-count}, and the
Frobenius trace $\tau(p)$ on $S_{12,\ell}$ show that
$\chi_c^\ell(\cE_4)$ and
$P_4(\LL)-B_4(\LL)S_{12,\ell}$ have equal traces at every
sufficiently large prime. Lemma~\ref{total:lem-trace-criterion}
proves \eqref{eq:elliptic-elladic-class}, hence its
$S_{12}$-part. In the Hodge realization, apply
\eqref{eq:E4-class} and \eqref{eq:M1-S12}: the
$\cM_{1,10}$ term contributes zero and the
$\cM_{1,11}$ term contributes $-B_4(\LL)S_{12}$.
\end{proof}

For a variety $B/\Q$ of dimension at most $d$, the
Hodge indices of $H_c^i(B)$ lie in $[0,d]^2$, and
every simple $\ell$-adic constituent has Hodge--Tate
weights in $\{0,\ldots,d\}$. To see this, stratify
$B$ into smooth affine varieties and choose smooth
projective compactifications with simple normal
crossings boundary, using
\cite{Hironaka1964,Hironaka1964II}.
Localization and the Mayer--Vietoris complex of the
boundary reduce the assertion to smooth projective
varieties of dimension at most $d$. The bounds then
follow from Hodge theory and the Hodge--Tate
comparison theorem; see
\cite{DeligneHodgeII,DeligneHodgeIII,PetersSteenbrink}
and \cite[Corollary~1.8]{Scholze13}.
In particular, $\lev H_c^i(B)\le d$.

\begin{lemma}\label{revprelim:finite-etale-trace}
Let $\pi:B'\to B$ be finite \'etale of constant
degree $h>0$. For coefficients $\mathcal A$ in
either realization, pullback gives a split injection
\[
 H_c^i(B,\mathcal A)\longrightarrow
 H_c^i(B',\pi^*\mathcal A).
\]
\end{lemma}

\begin{proof}
Pullback followed by trace is multiplication by
$h$, so $h^{-1}\operatorname{Tr}_\pi$ is a
retraction. These maps respect the Hodge structures
and, in the $\ell$-adic realization, the
$G_\Q$-action.
\end{proof}

For $f:X\to B$, the stalk of $R^vf_!$ at a
geometric point $b$ is $H_c^v(X_b)$.
A constant Tate object on $B$ is pulled back from
$\Q(-r)$ or $\Q_\ell(-r)$ on the ground field.
In the $\ell$-adic case, this includes the
arithmetic Galois action.

\begin{lemma}\label{revprelim:relative-hodgelevel}
Fix either realization, and let $f:X\to B$ be
defined over $\Q$, with $\dim B\le d$.
Suppose $B$ admits a finite stratification such
that, on each stratum, the objects $R^vf_!$ have
finite filtrations whose quotients become sums
of constant Tate objects after finite \'etale
covers defined over $\Q$.

Then every simple constituent of $H_c^i(X)$
is a subquotient of a Tate twist of $H_c^j(B')$
for some variety $B'/\Q$ of dimension at most $d$.
Consequently, in the Hodge realization,
$\lev H_c^i(X)\le d$. In the $\ell$-adic
realization, each simple constituent has
Hodge--Tate spread at most $d$.

The same conclusions hold if $X$ has a finite
stratification by varieties satisfying these
hypotheses.
\end{lemma}

\begin{proof}
Work first over one stratum. Let $\mathcal A$
be a filtration quotient, and choose a finite
\'etale cover $\pi:B'\to B$ on which it becomes
a sum of constant Tate objects.
Lemma~\ref{revprelim:finite-etale-trace} makes
$H_c^u(B,\mathcal A)$ a direct summand of
$H_c^u(B',\pi^*\mathcal A)$. The latter is a sum
of Tate twists of $H_c^u(B')$, and
$\dim B'=\dim B\le d$.

The filtrations and the compact-support Leray
spectral sequence
\[
 H_c^u(B,R^vf_!)\Longrightarrow H_c^{u+v}(X)
\]
give the asserted constituent bound.
Tate twists preserve Hodge level and
Hodge--Tate spread, so the dimension bounds
above apply. Localization combines the
finitely many strata.
\end{proof}

\begin{lemma}\label{lem:low-dimensional-class}
Suppose a variety $Z/\Q$ satisfies
\[
 [Z]=\sum_i P_i(\LL)[B_i]
\]in $K_0(\operatorname{Var}_{\Q})$, where $P_i\in\Z[T]$, $\dim B_i\le10$.
Then $[\chi_c(Z)]_{S_{12}}=0$ in either realization.
Thus for each integer $r$, the total
multiplicity of $S_{12}(r)$ in even-degree compactly
supported cohomology equals its total multiplicity
in odd-degree cohomology. In the $\ell$-adic
realization, we use $S_{12,\ell}(r)$ instead.
\end{lemma}

\begin{proof}
The dimension bounds exclude every Tate twist
of $S_{12}$ from the cohomology of each $B_i$:
these twists have Hodge level and Hodge--Tate
spread eleven. Apply the realization map.
Multiplication by $P_i(\LL)$ introduces only
Tate twists, so every summand has zero
$S_{12}$-part.
\end{proof}

Under the identifications
$U\simeq H^0(E,L)$ and $V\simeq H^0(E,L^2)$,
the kernels of the two coordinate projections
in \eqref{eq:bigcells-linear} are $H^0(E,L(-q_7-\cdots-q_{10}))$ and $H^0(E,L^2(-q_3-\cdots-q_{10}))$,
respectively. Dividing evaluations by the
nonzero values of $s$ or $s^2$ does not change
these kernels.

The projection conditions in \eqref{eq:bigcells-linear}
require the last four coordinates to determine a vector
of $U$ uniquely, and the last eight coordinates to
determine a vector of $V$ uniquely.

To express the first condition in coordinates, choose
a basis $u_1,\ldots,u_4$ of $U$. Form the $4\times4$
matrix whose $j$th column consists of coordinates
$7,8,9,10$ of $u_j$. This is the matrix of the
projection $U\to k^{\{7,8,9,10\}}$, so the projection
is an isomorphism precisely when its determinant is
nonzero. Similarly, choosing a basis of $V$ and
retaining coordinates $3,\ldots,10$ gives an
$8\times8$ matrix whose determinant must be nonzero.
For the spaces constructed from $(E,L,[s])$, these
matrix entries are the normalized evaluations of
sections described above.

Changing either basis multiplies the corresponding
determinant by a nonzero scalar, so these conditions
depend only on $U$ and $V$. They define open subsets
of the two Grassmannians, usually called their
standard big cells. 

 Both line bundles have degree
zero, and each projection has source and target
of the same dimension. Since a degree-zero line
bundle has a nonzero section precisely when it
is trivial, the first projection fails to be
an isomorphism exactly when
\begin{equation}\label{eq:U-fail}
 L\simeq\cO_E(q_7+q_8+q_9+q_{10}),
\end{equation}
and the second fails exactly when
\begin{equation}\label{eq:V-fail}
 L^2\simeq\cO_E(q_3+\cdots+q_{10}).
\end{equation}

\begin{proposition}\label{prop:bigcell-does-not-change}
Let $\cE_4^{\mathrm{big}}\subset F$ be the smooth
elliptic-quartic locus satisfying both HNF
big-cell conditions. In either realization,
\begin{equation}\label{eq:E4big-S12}
 [\chi_c(\cE_4^{\mathrm{big}})]_{S_{12}}
 =
 [\chi_c(\cE_4)]_{S_{12}}
 =
 -B_4(\LL)S_{12}.
\end{equation}
\end{proposition}

\begin{proof}
Let $B_U,B_V\subseteq\mathcal P^4$ be the loci
defined by \eqref{eq:U-fail} and
\eqref{eq:V-fail}, and set $B_{UV}=B_U\cap B_V$.
On $B_U$, the markings determine $L$, so
$B_U\simeq\cM_{1,10}$.
The map $\Pic^4(E)\to\Pic^8(E)$ given by
$L\mapsto L^2$ is, after identifying both Picard
schemes with $E$ using the origin, multiplication
by two. In characteristic zero it is finite
\'etale of degree four. Hence $B_V$ is finite
\'etale of degree four over $\cM_{1,10}$.
Thus $B_U,B_V$, and $B_{UV}$ all have dimension
at most ten.

The elliptic curve
varies in a one-dimensional moduli space, and the nine
further marked points each add one parameter. Removing
the diagonals and the origin does not change this
dimension and we find that $\dim\cM_{1,10}=10$. A finite \'etale cover has the same dimension
as its base, and a closed subvariety cannot have larger
dimension. This explains why both projection
conditions fall within Lemma~\ref{lem:low-dimensional-class},
even though $\mathcal P^4$ itself has dimension $11$.

For any of these bases $B$, let $Z_B$ parametrize
the projective sections $[s]$ nonzero at all ten
markings. For each four-element subset $J$, set
\[
 B_J=
 \left\{b\in B:
 L_b\simeq
 \cO_{E_b}\Bigl(\sum_{j\in J}q_j(b)\Bigr)\right\}.
\]
The inclusion--exclusion calculation of
Lemma~\ref{lem:fiber-class}, applied to the
family over $B$, gives
\[
 [Z_B]=B_4(\LL)[B]+\sum_{|J|=4}[B_J].
\]
Here the four-point intersections occur precisely
over $B_J$. Each $B_J$ is closed in $B$ and has
dimension at most ten. Therefore
Lemma~\ref{lem:low-dimensional-class} gives
$[\chi_c(Z_B)]_{S_{12}}=0$.

The excluded locus is
$Z_{B_U}\cup Z_{B_V}$, with intersection
$Z_{B_{UV}}$. Additivity shows that its
$S_{12}$-part is zero. The result follows
from \eqref{eq:unrestricted-S12}.
\end{proof}

\section{The complete boundary of the fixed locus}
\label{sec:boundary}

The preceding section computes the $S_{12}$-part of
the smooth elliptic-quartic locus $\cE_4^{\mathrm{big}}$.
To obtain the contribution of the complete fixed locus
$F$, we must account for its complement. We show that
this complement has zero $S_{12}$-part in its compactly
supported Euler class. In what follows, the \emph{boundary} means the reduced closed complement
$F\setminus\cE_4^{\mathrm{big}}$.

The description by flags turns this into a question
about ten points in projective three-space and the
quadratic equations they satisfy. The smooth locus
considered above has exactly two independent quadratic
relations, cutting out a smooth elliptic quartic, and
the ten points are distinct. The remaining configurations
have more quadratic relations, a singular intersection,
a common plane, or coincident points. We treat these
possibilities separately. In each case, the class
formulas reduce the calculation to parameter spaces
of dimension at most ten. This dimension bound excludes
the contribution of $S_{12}$, whose Hodge level and
Hodge--Tate spread are eleven. Dimension estimates and classifications
of geometric components may be checked after
extending the ground field to an algebraic closure.

\begin{lemma}\label{lem:dimension-no-S12}
Let $X/\Q$ admit a finite stratification whose
strata are affine-space or projective-space bundles
over varieties of dimension at most $d$.
Then $\lev H_c^i(X)\le d$, and every simple
$\ell$-adic constituent has Hodge--Tate spread
at most $d$. If $d\le10$, these cohomology groups
contain no Tate twist of $S_{12}$ in either
realization.
\end{lemma}

\begin{proof}
Apply Lemmas~\ref{revprelim:tate-bundles}
and~\ref{revprelim:relative-hodgelevel}. Tate twists
preserve Hodge level and Hodge--Tate spread,
whereas every Tate twist of $S_{12}$ has both
invariants equal to eleven.
\end{proof}

Let $e_i^*:k^{10}\to k$ be the $i$th coordinate
functional. For a four-plane $U$ containing
$\bfone$, set $q_i=[e_i^*|_U]\in\Pp(U^\vee)$.
These points are well defined because
$e_i^*(\bfone)=1$.

\begin{lemma}\label{lem:canonical-frame}
Fix an ordered quadruple
$I=(i_0,i_1,i_2,i_3)$ of labels.
The four-planes $U\subseteq k^{10}$ containing
$\bfone$ for which these four coordinate
evaluations are independent are parametrized
by six points in the affine hyperplane
\[
 \{(X_0,X_1,X_2,X_3)\in k^4:
             X_0+X_1+X_2+X_3=1\}.
\]
The points with labels in $I$ are the coordinate
vertices; the remaining six points may coincide.

Equivalently, these four-planes parametrize
labelled projective configurations with the
four specified points independent, together
with a hyperplane avoiding all ten points,
up to projective transformations.

In these coordinates, set
\[
 H=\Span_k\{X_\alpha X_\beta:
                    0\le\alpha<\beta\le3\}.
\]
Set $\mathcal K_U=\ker(\Sym^2U\to k^{10})\subseteq H$. Then,
\begin{equation}\label{eq:K-dimension}
 \dim\mathcal K_U=10-\dim U^{\circled2}.
\end{equation}
These identifications are regular and hold
in families.
\end{lemma}

The word \emph{exact} means that $\mathcal K_U$ contains
all the quadratic relations among the ten evaluation
points. We are not choosing a subspace of their
relations. In particular, specifying $A=\mathcal K_U$
requires both that every member of $A$ vanish at
the points and that there be no further independent
quadratic relation.

\begin{proof}
Choose the basis $f_0,\ldots,f_3$ of $U$ dual
to the four specified evaluations. The evaluation
matrix has identity rows at the labels in $I$.
Since $\bfone=f_0+\cdots+f_3$, every row has
coordinate sum one.

Conversely, a matrix whose rows indexed by $I$ form
the identity matrix has rank four. If every row sums
to one, the sum of its columns is $\bfone$. Its column
space therefore contains $\bfone$, and the projection
$\pi_I:U\to k^I$ is an isomorphism.

These constructions identify the matrices above with
the open subset of $\Gr(3,k^{10}/k\bfone)$ on which
$\pi_I$ is invertible. Both maps are regular. Taking
the column space gives the forward map, while the
inverse is obtained by choosing the unique basis of
$U$ whose projections are the standard basis of $k^I$.
After fixing the four identity rows, each of the six
remaining rows has three free entries, with the fourth
determined by its row sum. Thus this open subset is
isomorphic to $\A^{18}_k$.

The hyperplane associated to $U$ is
$\{\ell:\ell(\bfone)=0\}$, which avoids every
$q_i$. Conversely, send the four independent
points to the coordinate vertices. The avoided
hyperplane then has four nonzero coefficients.
A unique diagonal change of coordinates,
modulo scalar, makes its equation
$X_0+\cdots+X_3=0$. Each remaining point has
a unique representative with coordinate sum
one. This recovers the preceding matrix.
The normalizations divide only by quantities
assumed nonzero, so they are regular in families.

The quadratic evaluation map has image
$U^{\circled2}$. A quadric vanishing at the
four vertices has no square terms, so its
kernel lies in $H$. Rank--nullity gives
\eqref{eq:K-dimension}.
\end{proof}

For the HNF chart, take $I=(7,8,9,10)$.
The remaining six points give its eighteen
affine coordinates. Define
\[
 \begin{aligned}
 \mathcal K_{3\ldots10}
 &=\{Q\in H:Q(q_3)=\cdots=Q(q_6)=0\},\\
 \mathcal K_{1\ldots10}
 &=\{Q\in\mathcal K_{3\ldots10}:
                  Q(q_1)=Q(q_2)=0\}
 =\mathcal K_U.
 \end{aligned}
\]
The conditions at $q_7,\ldots,q_{10}$ already
hold for every $Q\in H$.

\begin{lemma}\label{lem:second-bigcell-kernel}
Put $a=\dim\mathcal K_{1\ldots10}
=10-\dim U^{\circled2}$.
There exists an eight-dimensional space
$V\supseteq U^{\circled2}$ whose projection
onto coordinates $3,\ldots,10$ is an isomorphism
if and only if
\begin{equation}\label{eq:kernel-equality-bigcell}
 \mathcal K_{3\ldots10}
 =\mathcal K_{1\ldots10}.
\end{equation}
When this holds, the choices of $V$ form an
affine space of dimension
\begin{equation}\label{eq:V-affine-dim}
 2(a-2).
\end{equation}
On a locus where the kernel equality holds and
$a$ is constant, these spaces form a Zariski
locally trivial affine-space bundle.
\end{lemma}

\begin{proof}
Put $R=U^{\circled2}$, and let
$p:k^{10}=k^2\oplus k^8\to k^8$ be the projection
onto coordinates $3,\ldots,10$.
The full evaluation map
$\mu:\Sym^2U\to k^{10}$ has image $R$ and kernel
$\mathcal K_{1\ldots10}$.
The kernel of $p\mu$ is
$\mathcal K_{3\ldots10}$: vanishing at the four
vertices first forces a quadric to lie in $H$,
and the remaining conditions are vanishing at
$q_3,\ldots,q_6$. Hence
\[
 \ker(p|_R)\simeq
 \mathcal K_{3\ldots10}/
 \mathcal K_{1\ldots10}.
\]
Thus \eqref{eq:kernel-equality-bigcell} is
equivalent to injectivity of $p|_R$.

Every eight-plane with the required projection
is the graph of a map $\phi:k^8\to k^2$.
If $p|_R$ is injective, $R$ is the graph of
a map $\phi_0:p(R)\to k^2$, and the required
choices are exactly its extensions to $k^8$.
They form an affine space under
\[
 \Hom\!\left(k^8/p(R),k^2\right),
\]
of dimension $2(a-2)$, since
$\dim p(R)=10-a$.

On a constant-rank locus, $p(R)$ is a vector
subbundle. Locally choose a complement and
extend $\phi_0$ by zero on it. This identifies
the family of extensions locally with the
displayed Hom bundle.
\end{proof}

For $a\ge3$, let $B_a$ be the locus of six
affine points for which
\[
 A:=\mathcal K_{1\ldots10}
   =\mathcal K_{3\ldots10},
\]and $\dim A=a$.
These are locally closed matrix conditions. Indeed, use the six monomials spanning $H$ as a basis.
Evaluation at $q_3,\ldots,q_6$ gives a matrix with
four rows and six columns, and evaluation at
$q_1,\ldots,q_6$ gives a matrix with six rows and
six columns. The two kernels already have the required
inclusion. Thus the conditions defining $B_a$ say that
both matrices have rank $6-a$. A specified rank is
expressed by the vanishing of all larger minors and
the nonvanishing of at least one minor of that rank.

By Lemma~\ref{lem:second-bigcell-kernel}, the
choices of $V$ form an affine-space bundle
of rank $2(a-2)$ over $B_a$.
For a space $A$ of quadrics, its \emph{curve part}
is the union of the one-dimensional components
of the reduced common zero locus $Z(A)$. Thus $C$ is a reduced curve and does not include any
isolated base points or any multiplicity carried by
the equations. Its degree is the sum of the degrees
of its irreducible components. The isolated base
points will be counted separately.

\begin{lemma}\label{lem:quadratic-base-curves}
Suppose $\dim A\ge3$ and the quadrics in $A$
have no common plane. Let $C$ be their curve
part. Then $\deg C\le3$.

If $\deg C=3$, then, over an algebraic closure,
$C$ is a twisted cubic, a conic together with
an incident line outside its plane, a nonplanar
chain of three lines, or three noncoplanar
concurrent lines. In each case, $\dim H^0(I_C(2))=3$, $A=H^0(I_C(2))$ and $Z(A)=C$.
\end{lemma}

\begin{proof}
We work over an algebraic closure.
There is no common quadratic factor, since
that would make $A$ one-dimensional, and no
common linear factor by hypothesis.
We may therefore choose $Q_1,Q_2\in A$
with no common factor: after fixing $Q_1$,
avoid the finitely many proper subspaces of
elements divisible by one of its irreducible
factors.

Their intersection $D$ is a complete intersection
of degree four, so $\deg C\le4$.
If $\deg C=4$, every component of $D$ occurs
with multiplicity one and there are no other
components. Thus $D$ is generically reduced.
A complete intersection is Cohen--Macaulay,
and a generically reduced Cohen--Macaulay
scheme is reduced; see
\cite[Tags~02JN and~031R]{StacksProject}.
Hence $D=C$. The Koszul resolution gives
$h^0(I_D(2))=2$, contradicting $\dim A\ge3$.
Therefore $\deg C\le3$.

Suppose $\deg C=3$. If $C$ were planar,
every containing quadric would contain its
plane, contrary to the hypothesis.
An irreducible nonplanar cubic is a twisted
cubic, whose ideal is generated by three
quadrics; see
\cite[Theorem~1 and \S1, p.~6]
{EisenbudHarris1987}.

For reducible $C$, first exclude three
pairwise skew lines. Using the first two
as complementary two-dimensional subspaces,
their quadrics are the bilinear forms
$x^{\mathsf t}My$. The third line is the graph
$y=\phi x$ of an invertible map. Vanishing
on it requires $M\phi$ to be alternating,
leaving only one independent quadric.

Every other reduced nonplanar cubic has the
form $C=C_0\cup l$, where $C_0$ is a plane
conic, possibly a pair of intersecting lines,
and $l$ lies outside its plane. To see that these are all the remaining reducible
possibilities, note that a reduced reducible cubic
has either components of degrees two and one or
three line components. In the latter case, unless
the three lines are pairwise skew, two of them meet
and form a planar conic. The third lies outside
that plane because $C$ is nonplanar.

Write the plane as $X_3=0$ and the conic
equation as $Q=0$. Its containing quadrics
are $X_3L+cQ$.

If $l$ meets the plane outside $C_0$, vanishing
at that intersection forces $c=0$.
Vanishing along $l$ then forces $L|_l=0$,
leaving only two independent quadrics.
This case is also excluded.

If $l$ meets $C_0$, choose coordinates with
$l=\{X_1=X_2=0\}$. Then $Q\in(X_1,X_2)$ and
\[
 I_C=(X_3,Q)\cap(X_1,X_2)
     =(Q,X_3X_1,X_3X_2).
\]
Indeed, modulo $(X_1,X_2)$, multiplication
by $X_3$ is injective. The three displayed
quadrics are independent and generate the
union ideal. When $C_0$ is reducible, this
gives either a nonplanar chain or three
noncoplanar concurrent lines.

In every admissible case, $H^0(I_C(2))$ has
dimension three and generates $I_C$.
Since it contains $A$, whose dimension is
at least three, the two spaces are equal.
Thus $Z(A)=C$, with no residual points.
\end{proof}

\begin{proposition}\label{prop:higher-kernel-boundary}
Fix an ordered quadruple $I$ of labels.
Let $X_{a,I}$ parametrize four-planes
$U\subset\Q^{10}$ containing $\bfone$ for which
these four coordinate evaluations are independent,
the exact quadratic kernel $A=\mathcal K_U$
has dimension $a\ge3$, and the quadrics in $A$
have no common plane. Then $\dim X_{a,I}\le10$.

Over every locally closed sublocus
$B\subseteq X_{a,I}$, the choices of an
eight-plane $V\supset U^{\circled2}$ form
a Grassmannian bundle with fiber $\Gr(a-2,a)$.
Its compactly supported Euler class has zero
$S_{12}$-part in both realizations.
The same holds for the HNF affine bundle
over the no-common-plane part of $B_a$.
\end{proposition}

\begin{proof}
We make the dimension estimates over $\overline{\Q}$.
Choose four coordinate labels
$I=\{i_1,i_2,i_3,i_4\}$ such that the coordinate
projection $\pi_I:U\to\Q^I$ is an isomorphism.
The spaces $U$ satisfying this condition form
an open Grassmannian chart.
On this chart, choose the unique basis whose
coordinates at these four labels form the
identity matrix. The corresponding four
projective evaluation points are then the
coordinate vertices of $\Pp^3$.
Let $H$ be the six-dimensional space of quadrics
through the four vertices.

For each configuration, $A\subseteq H$ is the
full space of quadrics vanishing at all ten points.
Thus a quadric belongs to $A$ precisely when
it vanishes at every evaluation point.
We shall use this exactness to restrict the
possible configurations.

If the common zero set $Z(A)$ is finite, first
choose $A\in\Gr(a,H)$.
Each of the six remaining points then has only
finitely many choices.
The resulting incidence has dimension at most
$a(6-a)\le9$, and the same bound holds for its
image in $X_{a,I}$.

Suppose now that $Z(A)$ has a curve part.
Let $C$ be the union of its reduced
one-dimensional components.
By Lemma~\ref{lem:quadratic-base-curves},
we need only consider a line, a reduced planar
conic, two skew lines, or a curve of degree three.

We first treat a line or planar conic.
Fix which of the four coordinate vertices
lie on $C$, and let their number be $k$.
Put
\[
 W_C=H^0(I_C(2))\cap H,\qquad m=\dim W_C.
\]
Thus $W_C$ consists of the quadrics vanishing
on $C$ and at all four fixed vertices.
Let $D_k$ be an upper bound for the dimension
of the family of possible curves $C$.

Let $\mathcal Z_{k,a}$ denote the incidence
locus of choices of $C$, of an $a$-plane
$A\subseteq W_C$, and of the six remaining
evaluation points, with $A$ the exact
quadratic kernel and $C$ its entire reduced
curve part.
Choosing $C$ and then $A$ contributes at most
$D_k+a(m-a)$ parameters.

To count the remaining point choices, fix
which of the six labels lie outside $C$,
and let their number be $b$.
Once $C$ and $A$ have been chosen, these
outside points lie in the finite residual
base locus $Z(A)\setminus C$.
The other $6-b$ points lie on $C$, so each
contributes at most one parameter.

There is also a lower bound on $b$.
Every quadric in $W_C$ already vanishes at
the four vertices and at the variable points
on $C$. Thus the evaluation map
$W_C\to\overline{\Q}^{\,b}$ at the outside
points has kernel exactly $A$.
Its rank is $m-a$, and therefore $b\ge m-a$.
Consequently,
\begin{equation}\label{eq:curve-dimension-bound}
 \dim\mathcal Z_{k,a}
 \le D_k+a(m-a)+6-(m-a)
 =D_k+6+(a-1)(m-a).
\end{equation}
There are finitely many choices of the
outside labels. Forgetting the curve and
the kernel maps these incidences onto the
corresponding configuration loci, so the
same dimension bound applies to those loci.

We now compute $D_k$ and $m$.
A line contains at most two coordinate
vertices. The family of all lines has
dimension four, the lines through one
fixed point form $\Pp^2$, and two points
determine a line.
Thus $D_k=4-2k$ for $0\le k\le2$.

Quadrics through a line form a
seven-dimensional space.
The $4-k$ vertices outside the line impose
independent conditions on this space.
Indeed, for each such vertex $e_i$, choose
a linear form $\ell_i$ vanishing on the
line but not at $e_i$.
The quadric $X_i\ell_i$ vanishes on the
line and at every other coordinate vertex,
but not at $e_i$.
It follows that
$m=7-(4-k)=3+k$.

For a reduced planar conic, let $\ell=0$
be its plane and let $Q$ be a quadratic
equation restricting to its equation in
that plane.
Every quadric through the conic has a
unique expression $\ell L+cQ$, where
$L$ is linear and $c$ is a scalar.
This space has dimension five.

A fixed vertex in the plane but outside
the conic would force $c=0$ for every
quadric in $A$.
All members of $A$ would then be divisible
by $\ell$, giving the common plane excluded
in the statement.
Hence every fixed vertex in the conic
plane lies on the conic.
At each of the other $4-k$ vertices,
$\ell$ is nonzero, and the vanishing
condition independently determines the
corresponding coordinate value of $L$.
Thus $m=5-(4-k)=1+k$.
Since $a\le m$ and $a\ge3$, we have $k\ge2$.
The four vertices are noncoplanar, so $k\le3$.

The planes through the $k$ specified
vertices form a family of dimension $3-k$.
Within such a plane, conics through those
vertices form a family of dimension $5-k$:
the conditions are independent because
the specified vertices are noncollinear.
Therefore $D_k\le8-2k$.

Substituting these values into
\eqref{eq:curve-dimension-bound} gives
\[
 \begin{array}{c|c|c|c|c|c}
 C&k&D_k&m&a&\text{dimension bound}\\ \hline
 \text{line}&0&4&3&3&10\\
 \text{line}&1&2&4&3,4&10,8\\
 \text{line}&2&0&5&3,4,5&10,9,6\\
 \text{planar conic}&2&4&3&3&10\\
 \text{planar conic}&3&2&4&3,4&10,8
 \end{array}
\]
In particular, all these loci have dimension
at most ten.

Next suppose that the curve part consists
of two skew lines $L_1,L_2$.
Choose coordinates $[x:y]$, with $x$ and
$y$ each having two coordinates, such that
$L_1=\{y=0\}$ and $L_2=\{x=0\}$.
The quadrics vanishing on both lines are
exactly the bilinear forms in $x,y$,
and form a four-dimensional space.

There can be no base point outside these
two lines. Indeed, at such a point $[x:y]$
both $x$ and $y$ are nonzero.
For every quadric $Q\in A$, bilinearity gives
$Q(sx,ty)=stQ(x,y)=0$.
Thus the entire joining line
$\{[sx:ty]:[s:t]\in\Pp^1\}$ would lie in
$Z(A)$.
It is distinct from $L_1$ and $L_2$,
contradicting the assumption that they
form the entire curve part.

All ten evaluation points therefore lie
on $L_1\cup L_2$.
Every quadric through these lines vanishes
at all ten points, so exactness forces
$A$ to be their full four-dimensional
quadratic ideal. Hence $a=4$.
Each line contains at most two of the
four fixed vertices, so each must contain
exactly two and is determined by them.
There are finitely many such pairs.
The six remaining points contribute at
most six parameters.

Finally, suppose $\deg C=3$.
Lemma~\ref{lem:quadratic-base-curves} gives
$A=H^0(I_C(2))$ and $Z(A)=C$.
In particular, all ten evaluation points
lie on $C$.

We first bound the families of possible
curves before fixing the four vertices.
Twisted cubics form a family of dimension
$15-3=12$: $\operatorname{PGL}_4$ acts
transitively, with stabilizer
$\operatorname{PGL}_2$.
A conic and an incident line outside its
plane form a family of dimension at most
eleven. Indeed, the conic contributes
eight parameters, its intersection point
with the line contributes one, and the
line through that point contributes two.
The remaining cubic types in the lemma
are unions of three lines, whose families
have dimension at most
$3\dim\Gr(2,4)=12$.

Let $\mathcal F$ be any one of these
$\operatorname{PGL}_4$-invariant families,
of dimension $d\le12$.
Consider the incidence of a curve in
$\mathcal F$ together with four ordered
independent points on it.
Its dimension is at most $d+4$.
The space of independent ordered
quadruples in $\Pp^3$ is an open subset
of $(\Pp^3)^4$, of dimension twelve.

The projection from the incidence to
this space is equivariant for
$\operatorname{PGL}_4$.
If the incidence is nonempty, transitivity
on independent quadruples makes this
projection surjective, with isomorphic
fibers.
Its fiber over our four fixed vertices,
which parametrizes the curves through
them, therefore has dimension at most
$d+4-12\le4$.
Choosing the six remaining points on
the curve adds at most six parameters.
Thus the cubic case also has dimension
at most ten.

These estimates cover $X_{a,I}$.
There are only finitely many curve types
and label assignments, so
$\dim X_{a,I}\le10$.

It remains to include the choices of $V$.
Let $B$ be a locally closed stratum of
$X_{a,I}$.
Quadratic evaluation has constant rank
$10-a$, so its image $\mathcal R$ is a
vector subbundle of the trivial rank-ten
bundle on $B$.
The condition $\mathcal R\subseteq V$,
with $\dim V=8$, is equivalent to choosing
an $(a-2)$-plane in the rank-$a$ quotient.
The Grassmannian bundle formula gives
\[
 [\text{flags over }B]=[\Gr(a-2,a)][B].
\]

For the HNF calculation, restrict $B$ to
the locus satisfying the kernel-equality
condition of
Lemma~\ref{lem:second-bigcell-kernel}.
That lemma gives an affine bundle of
rank $2(a-2)$, and hence the class
$\LL^{2(a-2)}[B]$.
Every such base still has dimension at
most ten.
Both fiber factors are polynomials in
$\LL$, so
Lemma~\ref{lem:low-dimensional-class}
gives the asserted vanishing in both
realizations.
\end{proof}

\begin{proposition}\label{prop:common-plane-boundary}
The compactly supported Euler class of the
common-plane part of $B_a$, together with its
choices of $V$, has zero $S_{12}$-part in both
realizations.
\end{proposition}

\begin{proof}
Write $A=\ell W$, where $\ell=0$ defines
a plane $\Pi$ and $W$ is an $a$-dimensional
space of linear forms. Its reduced base is
$\Pi\cup Z(W)$, and $a=3$ or $4$. Multiplication by the nonzero linear form $\ell$
identifies $W$ with $A$. Since the space of linear
forms on $\Pp^3$ has dimension four, the assumption
$a\ge3$ leaves only these two possibilities.
When $a=3$, if the point $Z(W)$ lay on $\Pi$, the
whole reduced base would lie in $\Pi$. This is
excluded by the four independent evaluation points.

If $a=4$, the base is $\Pi$, which cannot
contain the four independent vertices.
If $a=3$, then $Z(W)$ is a point $r$ outside
$\Pi$. Exactly one vertex equals $r$; the
other three determine $\Pi$. Thus there are
four possibilities, each with
$A=\ell H^0(I_r(1))$.
In the fixed affine chart, its base is
$\A^2\sqcup\{r\}$.

Let $T_A$ parametrize $q_3,\ldots,q_6$ in
this base for which the quadratic kernel,
together with the four vertices, is exactly
$A$. This is locally closed in
$(\A^2\sqcup\{r\})^4$, so $\dim T_A\le8$.
The remaining points $q_1,q_2$ may be chosen
arbitrarily in the same base: they impose
no further condition on the already exact
kernel. The choices of $V$ form an affine
bundle of rank two. Hence the resulting
locus $Z_A$ has class
\[
 [Z_A]=\LL^2(\LL^2+1)^2[T_A].
\]
Apply Lemma~\ref{lem:low-dimensional-class}
and sum over the four possibilities.
\end{proof}

Let $Q_0,Q_1$ be linearly independent quadratic forms
on $\Pp^3$. Their span is called a \emph{pencil of
quadrics}: its members, up to scalar, are the forms
$aQ_0+bQ_1$ indexed by $[a:b]\in\Pp^1$.
The \emph{base} of the pencil is the closed subscheme
defined by $Q_0=Q_1=0$. Its points lie on every
quadric in the pencil, and its definition is
independent of the chosen generators.

We call the pencil \emph{proper} if $Q_0$ and $Q_1$
have no common surface component, or equivalently,
no nonconstant common factor. Their intersection
is then a complete intersection curve of degree
four. This curve need not be smooth or reduced.

The configurations considered below consist of a
pencil together with ten ordered points in its base.
Two configurations are projectively equivalent if
a projective transformation carries one pencil to
the other and carries each marked point to the
point with the same label. We want parameter spaces
in which equivalent configurations are counted once.

To construct these spaces, first send four specified
independent points to the coordinate vertices of
$\Pp^3$. The remaining coordinate changes are
diagonal transformations, with three independent
scaling parameters, since a common scaling acts
trivially on projective space. Under the hypotheses
of the following lemma, we can divide the configurations
into finitely many locally closed strata and use
three nonzero coordinate ratios to fix these
remaining scalings uniquely. The resulting normalized
locus is called an \emph{algebraic slice}. Each
projective equivalence class in the stratum has
exactly one representative on this slice. The
normalization is regular because all coordinate
ratios used in its construction are invertible
on the chosen stratum.
\begin{lemma}\label{lem:pencil-quotient-slices}
Let $Z$ be a $\operatorname{PGL}_4$-invariant
locally closed locus, defined over $\Q$, of
pencils in $\Pp^3$ with ten ordered points
in their bases. Require that the pencil be
the exact quadratic kernel and that a fixed
ordered quadruple of labels be independent.

If $\dim Z\le25$, the configurations modulo
projective transformations admit a finite
stratification by algebraic slices of
dimension at most ten. After adjoining a
hyperplane avoiding all ten points, their
compactly supported Euler classes have zero
$S_{12}$-part in both realizations.
By Lemma~\ref{lem:canonical-frame}, the same
holds for the corresponding $U$-loci.

These conclusions remain valid after imposing
further projectively invariant locally closed
conditions defined over $\Q$, including ranks
of evaluation maps on subsets of labels.
\end{lemma}

\begin{proof}
Send the four independent points to the
coordinate vertices, and let $Z_0$ be the
resulting locus. Independent ordered
quadruples form a twelve-dimensional
homogeneous space for $\operatorname{PGL}_4$,
so
\[
 \dim Z_0=\dim Z-12\le13.
\]
The residual coordinate changes form the
three-dimensional diagonal torus
$D=(\mathbb G_m)^4/\mathbb G_m$.

Stratify $Z_0$ by the nonzero coordinate
positions of the marked points.
On each stratum, form a graph on
$\{0,1,2,3\}$, joining two indices when some
marked point has both coordinates nonzero.
This graph is connected. Otherwise every
point would be supported in one connected
component, and all cross monomials between
different components would vanish at every
point. A nontrivial partition of four indices
gives at least three such independent
quadrics, contradicting the exact kernel
dimension two.

Choose a spanning tree of this graph and
a marked point witnessing each edge.
Orient the tree from a root, and let
$r_{ij}$ be the ratio of its $j$th to its
$i$th coordinate at the chosen point.
Under a diagonal transformation,
\[
 r_{ij}\longmapsto(t_j/t_i)r_{ij}.
\]
Set the root coordinate equal to one and
recursively choose $t_j=t_i/r_{ij}$.
This gives the unique element of $D$ making
the three chosen ratios equal to one.
It is regular on the stratum, since the
ratios are invertible regular functions.

If $Y$ is the locus with these ratios equal
to one, this normalization gives an
isomorphism from the support stratum to
$D\times Y$. Thus $\dim Y\le13-3=10$,
and each orbit meets $Y$ exactly once.
The finitely many support strata therefore
give the required slices, all defined over
$\Q$. Indeed, let $t(z)\in D$ be the unique
normalizing element just constructed for a point $z$
of a support stratum. The product decomposition sends
$z$ to $(t(z)^{-1},t(z)z)\in D\times Y$; its inverse
sends $(d,y)$ to $dy$. Both maps are regular because
the chosen coordinate ratios never vanish on this
stratum. This also explains why subtracting the
three-dimensional torus orbit is legitimate.

It remains to adjoin the avoided hyperplane.
On a slice $Y$, let $W=\Q^4$ and let
$\mathcal L_j\subset W\otimes\cO_Y$ be the
line represented by the $j$th point.
For each subset $J$, stratify by the rank
$r_J$ of
\[
 W^\vee\otimes\cO_Y
 \longrightarrow\bigoplus_{j\in J}\mathcal L_j^\vee.
\]
There are finitely many simultaneous rank
strata $B$. On each, hyperplanes containing
the points indexed by $J$ form a projective
bundle with fiber $\Pp^{3-r_J}$, interpreted
as empty when $r_J=4$.

Consequently, the locus $Z_B$ of hyperplanes
avoiding all ten points satisfies
\[
 [Z_B]=[B]\sum_{J\subseteq\{1,\ldots,10\}}
          (-1)^{|J|}[\Pp^{3-r_J}],
\]
with rank-four terms zero.
The sum is a polynomial in $\LL$ and
$\dim B\le10$. Apply
Lemma~\ref{lem:low-dimensional-class}.
Lemma~\ref{lem:canonical-frame} identifies
these data with the corresponding $U$-loci.
Further invariant locally closed conditions
restrict the same slices and rank strata.
\end{proof}

\begin{proposition}\label{prop:pencil-incidence-boundary}
Fix an ordered independent quadruple among ten
ordered points in $\Pp^3$, and require their
exact quadratic kernel to be a pencil $A$.
Each of the following incidence loci has
dimension at most $25$:
\begin{enumerate}
\item $A$ is proper and its base is singular;
\item $A$ is nonproper;
\item the base is smooth and proper, and two
      labels coincide.
\end{enumerate}

After imposing any further projectively
invariant locally closed conditions defined
over $\Q$, the configurations modulo projective
transformations admit finite algebraic slices
of dimension at most ten. Adjoining an avoided
hyperplane gives zero $S_{12}$-part in both
realizations, as do the corresponding
$U$-loci.

For configurations only required to span
$\Pp^3$, the same conclusions hold after
stratifying by the first independent quadruple
in a fixed ordering.
\end{proposition}

\begin{proof}
Pencils form $\Gr(2,10)$, of dimension sixteen.
The required bounds are
\[
 \begin{array}{c|c|c|c}
 \text{pencil locus}&
 \text{pencil parameters}&
 \text{point parameters}&
 \text{total}\\ \hline
 \text{proper singular}&15&10&25\\
 \text{nonproper}&7&18&25\\
 \text{proper smooth with a collision}&16&9&25
 \end{array}
\]

By Bertini's theorem, smooth complete
intersections of two quadrics form a nonempty
open locus; see \cite[Tag~0FD6]{StacksProject}. One can also check nonemptiness directly. Choose distinct
rational numbers $b_0,\ldots,b_3$ and take the pencil
spanned by $\sum_i X_i^2$ and $\sum_i b_iX_i^2$.
At a singular point of their intersection, dependence
of the two gradients would force all nonzero
coordinates to have the same $b_i$. There would then
be at most one nonzero coordinate, which is incompatible
with $\sum_iX_i^2=0$. Hence this pencil has smooth base
over $\overline{\Q}$. Since $\Gr(2,10)$ is irreducible,
the complement of the nonempty open locus of smooth
complete intersections has dimension at most fifteen.

Thus proper singular pencils have parameter
dimension at most fifteen. Their reduced
bases are curves, so ten labels add at most
ten parameters.

A nonproper pencil has the form $A=\ell M$,
where $\ell=0$ defines a plane $\Pi$ and the
two-dimensional space $M$ of linear forms
vanishes on a line $l$. Its reduced base is
$\Pi\cup l$. Choosing the plane and line
uses at most $3+4=7$ parameters.
Independence of four labels excludes
$l\subseteq\Pi$.

There must be two distinct marked points
outside $\Pi$. Otherwise the four-dimensional
space $\ell H^0(\Pp^3,\cO(1))$ would satisfy
at most one independent vanishing condition
outside $\Pi$, leaving at least three
quadrics in the exact kernel.
Choose two labels at distinct outside points.
They contribute at most two parameters on
$l$, and the other eight contribute at most
sixteen on $\Pi\cup l$. This gives the
bound eighteen for the point choices.

For a smooth proper pencil, a collision
between two specified labels leaves at most
nine point parameters on the curve.
Taking the finite union over pairs of labels
gives the third row.

The independence, exact-kernel, and additional
rank conditions only restrict these incidence
loci. Apply Lemma~\ref{lem:pencil-quotient-slices}.
If the points are only required to span,
stratify by the first independent quadruple.
\end{proof}
Let $Z$ denote the locus of spanning configurations
$(q_1,\ldots,q_{10})$. Order the four-element subsets
of $\{1,\ldots,10\}$ as $I_1,\ldots,I_{210}$.
Choose nonzero homogeneous representatives
$v_i\in k^4$ of the points $q_i$. For
$I=\{i_1<i_2<i_3<i_4\}$, set
$\Delta_I=\det(v_{i_1},v_{i_2},v_{i_3},v_{i_4})$.
Thus $\Delta_I\ne0$ precisely when the four points
indexed by $I$ are independent.

For $1\le a\le210$, define
\[
 Z_a=
 \{z\in Z:\Delta_{I_a}(z)\ne0,\ 
             \Delta_{I_b}(z)=0\text{ for every }b<a\}.
\]
Each $Z_a$ is locally closed. Rescaling the
representatives or applying a projective transformation
multiplies each determinant by a nonzero scalar,
so these conditions are well defined and projectively
invariant. Since the configurations span $\Pp^3$,
at least one determinant is nonzero. Each configuration
therefore belongs to exactly one $Z_a$, indexed by
its first nonzero determinant. Hence
$Z=\bigsqcup_{a=1}^{210}Z_a$.

\begin{proposition}\label{prop:pencil-boundary}
The compactly supported Euler class of the
part of $F\setminus\cE_4^{\mathrm{big}}$ with
$\dim\mathcal K_U=2$ has zero $S_{12}$-part
in both realizations.
\end{proposition}

\begin{proof}
Apply Proposition~\ref{prop:pencil-incidence-boundary}
with independent labels $7,8,9,10$.
Impose also that quadratic evaluation on
labels $3,\ldots,10$ have rank eight.
Since the full kernel is a pencil, this is
equivalent to
\eqref{eq:kernel-equality-bigcell}.
It is a projectively invariant locally
closed condition.

Lemma~\ref{lem:canonical-frame} recovers $U$,
and Lemma~\ref{lem:second-bigcell-kernel},
with $a=2$, gives a unique $V$.
Outside $\cE_4^{\mathrm{big}}$, the pencil
is proper singular, nonproper, or proper
smooth with coincident labels.
These are precisely the three cases covered
by the proposition.
\end{proof}

\begin{corollary}\label{cor:fixed-S12}
The complete fixed locus satisfies
\begin{equation}\label{eq:fixed-S12}
 [\chi_c(F)]_{S_{12}}=-B_4(\LL)S_{12}.
\end{equation}
\end{corollary}

\begin{proof}
Put $a=10-\dim U^{\circled2}$.
Since $U^{\circled2}\subseteq V$ and
$\dim V=8$, we have $a\ge2$.
For $a\ge3$, Propositions
\ref{prop:higher-kernel-boundary}
and~\ref{prop:common-plane-boundary}
give zero $S_{12}$-part, according to whether
the kernel has a common plane.
For $a=2$, Proposition~\ref{prop:pencil-boundary}
gives the same conclusion outside
$\cE_4^{\mathrm{big}}$.
Additivity for these finite stratifications,
together with \eqref{eq:E4big-S12}, proves
\eqref{eq:fixed-S12}.
\end{proof}
\section{From the fixed locus to irreducible counts}
\label{sec:final}
\label{total:sec:global}

The preceding section identifies a contribution from
the modular form $\Delta$ in the fixed locus.
In the remainder of this article, we use this contribution to rule out a polynomial
counting formula for $f_{10}(p^{17})$. Such a formula would make the compactly supported
Euler class a polynomial in $\LL$. We define a linear
functional which vanishes on these Tate classes but
detects the modular contribution. Its value is unchanged
by Tate twists, which allows us to pass from a parameter
space to its loop-rotation fixed locus.
\par
There are two counts to consider. The variety $X$ records the single
HNF composition $\alpha_0$, and its fixed locus $F$ gives the
non-polynomiality of that count. To treat $g_{10}(p^{17})$, we must
also include every other HNF composition. We therefore construct one
projective parameter space for all irreducible lattices of the given
rank and colength. Its fixed points are homogeneous lattices, described
by finite filtrations of $\Q^{10}$.

Here the \emph{profile} of such a lattice is the sequence of positive codimensions
$10-\dim F_i$, for $i\ge1$, with the final zero terms omitted, where
$F_0=\Q\bfone\subseteq F_1\subseteq\cdots$ are the spaces of the associated
filtration. Since the spaces are nested, the profile is a partition, and its parts
sum to $e-(n-1)$, which is $8$ in the case at hand. The profile $(6,2)$ gives the
incidence variety $\mathcal C$ considered below, without the two
projection conditions imposed on $F$; the later sections show
that the other profiles have zero $S_{12}$-augmentation.

Let $\varepsilon_{12}:K_\ell\to\Q$ be the linear
functional which assigns value $1$ to each simple
class $[\LL^rS_{12,\ell}]$, $r\in\Z$, and value
$0$ to every other simple class. The twists are
simple and pairwise nonisomorphic, since their
determinants differ. Every virtual class has
finite support, so the functional is well defined.

\par
We shall call this sum of signed multiplicities the
$S_{12}$-\emph{augmentation}. Thus an augmentation of $56$ is a value
of the linear functional $\varepsilon_{12}$; it is not the dimension
of a cohomology group. The product identity below concerns
multiplication by a Laurent polynomial in $\LL$. We do not use
multiplicativity of $\varepsilon_{12}$ on arbitrary classes.

Tensoring by $\LL$ permutes the simple classes
and preserves the chosen Tate-twist orbit. Hence,
for $V\in K_\ell$ and $P\in\Q[T,T^{-1}]$,
\begin{equation}\label{eq:epsilon-L-1}
 \varepsilon_{12}((\LL-1)V)=0\quad \text{and}\quad
 \varepsilon_{12}(P(\LL)V)
 =P(1)\varepsilon_{12}(V).
\end{equation}
In particular, $\varepsilon_{12}$ vanishes on
virtual Tate classes. By
Lemma~\ref{revprelim:relative-hodgelevel}, it
also vanishes on the cohomology covered by that
lemma when $d\le10$.
For a variety $Z$, we abbreviate
$\varepsilon_{12}([Z])
=\varepsilon_{12}(\chi_c^\ell(Z))$.

Apply \eqref{eq:epsilon-L-1}
to \eqref{eq:K0-factor}. Corollary~\ref{cor:fixed-S12}
then gives
\begin{equation}\label{eq:epsilon56}
 \varepsilon_{12}(\chi_c^\ell(X))
 =\varepsilon_{12}(\chi_c^\ell(F))
 =-B_4(1)=56.
\end{equation}

\begin{proof}[Proof of Theorem~\ref{thm:main}]
Suppose that $g_{\alpha_0}(p)=P(p)$ for every
sufficiently large prime, where $P\in\Q[T]$.
Corollary~\ref{cor:comparison-alpha} gives
$\#\mathscr X(\F_p)=P(p)$ for the same primes.
By Lemma~\ref{total:lem-trace-criterion},
$\chi_c^\ell(X)=P(\LL)$.
Applying $\varepsilon_{12}$ gives zero,
contrary to \eqref{eq:epsilon56}.
\end{proof}

For $n\ge2$, the uniqueness of the HNF implies that
\begin{equation}\label{total:eq:composition-sum}
 g_n(p^e)=
 \sum_{\substack{\alpha_1,\ldots,\alpha_{n-1}\ge1\\
                  \alpha_1+\cdots+\alpha_{n-1}=e}}
 g_\alpha(p).
\end{equation}
The sum is empty when $e<n-1$.
In rank one, $g_1(1)=1$ and $g_1(p^e)=0$
for $e>0$.

Fix $e\ge1$ and set
$A_{n,e}=(\Z[t]/(t^e))^n$ and $N=ne$.
The algebra $A_{n,e}$ is free over $\Z$ with
basis $t^re_i$, where $1\le i\le n$ and
$0\le r<e$. Its multiplication is coordinatewise.

Put $A_k=A_{n,e}\otimes_\Z k=(k[t]/(t^e))^n$.
A $k$-point of $G=\Gr(N-e,A_{n,e})$ is a subspace
$S\subseteq A_{n,e}\otimes_{\Z}k$ of dimension $N-e$.
We want to parametrize those subspaces satisfying
\begin{equation}\label{revglobal:eq-subalgebra-maps}
 \bfone\in S,\qquad
 tS\subseteq S,\qquad
 u\circled v\in S\quad\text{for every }u,v\in S.
\end{equation}
Thus $S$ must contain the unit, be preserved by
multiplication by $t$, and be closed under
coordinatewise multiplication.

These conditions define a closed subscheme
$\mathscr Q_{n,e}\subseteq G$, as follows.
The universal subbundle $\mathcal S$ and quotient
bundle $\mathcal T$ fit into the exact sequence
\[
 0\longrightarrow\mathcal S
 \longrightarrow A_{n,e}\otimes_{\Z}\cO_G
 \longrightarrow\mathcal T
 \longrightarrow0.
\]
At the point represented by $S$, their fibers are
$S$ and $(A_{n,e}\otimes_{\Z}k)/S$, respectively.
An element belongs to $S$ precisely when its image
in this quotient is zero.

On an open subset of $G$ where both bundles are
trivial, choose a basis $u_1,\ldots,u_{N-e}$ of
$\mathcal S$. Take the images in $\mathcal T$ of $\bfone$, $tu_i$ for $1\le i\le N-e$ and $u_i\circled u_j\quad(1\le i,j\le N-e
% REVIEW-ADD-BEGIN root-01
{\color{red})}
% REVIEW-ADD-END root-01
$. Their coordinates in a basis of $\mathcal T$ are
regular functions. Define $\mathscr Q_{n,e}$ by
setting all these functions equal to zero.
The equations require exactly
\eqref{revglobal:eq-subalgebra-maps}; since these
requirements are independent of the chosen bases,
the local equations define a closed subscheme of $G$.

To require that an element of $A_k$ belong to $S$,
we require its image in $A_k/S$ to be zero.
This allows us to express the algebra conditions
by maps to $\mathcal T$.
Define $\mathscr Q_{n,e}\subseteq G$ as the
common zero locus of
\begin{equation}
% REVIEW-ADD-BEGIN 001-label-before
\let\ReviewSavedLabel\label
\def\label#1{\ReviewSavedLabel{revglobal:eq-subalgebra-bundle-maps}}
% REVIEW-ADD-END 001-label-before
\label{revglobal:eq-subalgebra-maps}
 \begin{aligned}
 \cO_G&\longrightarrow\mathcal T\quad \text{given by}\quad 1\longmapsto\bfone\bmod\mathcal S,\\
 \mathcal S&\xrightarrow{\ t\ }
       A_{n,e}\otimes\cO_G
       \longrightarrow\mathcal T,\\
 \mathcal S\otimes\mathcal S
       &\xrightarrow{\ \circled\ }
       A_{n,e}\otimes\cO_G
       \longrightarrow\mathcal T.
 \end{aligned}
\end{equation}
We impose one further condition to define
$\mathscr I_{n,e}$. The ambient reduction map $A_k\longrightarrow k^n$ is defined by \[(f_1(t),\ldots,f_n(t))
 \mapsto(f_1(0),\ldots,f_n(0)).
\]
We require its image on $S$ to lie in the
diagonal line $k\bfone$. This means that the composite
\begin{equation}\label{revglobal:eq-scalar-reduction}
 \mathcal S\longrightarrow\Z^n\otimes\cO_G
 \longrightarrow
 (\Z^n/\Z\bfone)\otimes\cO_G
\end{equation}
is zero. We define $\mathscr I_{n,e}$ as its
zero locus inside $\mathscr Q_{n,e}$.

Each map defined is a morphism of vector
bundles. After choosing local bases, its
vanishing is given by setting all entries
of its matrix equal to zero.
Hence these conditions define closed
subschemes of $G$. Since the Grassmannian
is projective over $\Z$, both
$\mathscr Q_{n,e}$ and $\mathscr I_{n,e}$
are projective over $\Z$.

For $e=0$, set
$\mathscr Q_{n,0}=\Spec\Z$,
$\mathscr I_{n,0}=\varnothing$ for $n>1$,
and $\mathscr I_{1,0}=\Spec\Z$.

\begin{lemma}\label{total:lem:projective-count}
Let $k$ be a field and $e\ge1$.
The points of $\mathscr Q_{n,e}(k)$ correspond
to the unital $k[[t]]$-subalgebras of
$k[[t]]^n$ of colength $e$.
The subset $\mathscr I_{n,e}(k)$ corresponds
to those whose reduction image is $k\bfone$.
For fixed $n,e$ and every sufficiently large
prime $p$,
\begin{equation}\label{total:eq:irreducible-point-count}
 g_n(p^e)=\#\mathscr I_{n,e}(\F_p).
\end{equation}
\end{lemma}

\begin{proof}The result follows from the above construction. In greater detail, set $\cO=k[[t]]$ and let
$\pi:\cO^n\to(\cO/(t^e))^n=A_k$ be the quotient map.
If $R\subseteq\cO^n$ has colength $e$, the elementary-divisor
decomposition of $\cO^n/R$ has the form
$\bigoplus_i\cO/(t^{a_i})$, where $a_i\ge0$ and
$\sum_i a_i=e$. Since each $a_i\le e$, this quotient is annihilated
by $t^e$. Hence $t^e\cO^n\subseteq R$, and
$S=\pi(R)$ is a subspace of $A_k$ of codimension $e$.
The algebra conditions on $R$ descend to the three conditions on
$S$ above.

Conversely, let $S$ satisfy those conditions and set
$R=\pi^{-1}(S)$. Stability under $t$ makes $S$ a
$k[t]/(t^e)$-submodule, so its inverse image is an $\cO$-submodule.
It contains $t^e\cO^n$, and
$\cO^n/R\simeq A_k/S$ has $k$-dimension $e$.
Thus $R$ is a full lattice of colength $e$.
The unit and multiplication conditions on $S$ imply the same
conditions on $R$, because $\pi$ is an algebra homomorphism.
These two constructions are inverse. Since $e\ge1$, the kernel
$t^e\cO^n$ has zero reduction modulo $t$; the reduction images of
$R$ and $S$ therefore agree.

For fixed $n,e$, there are only finitely many positive compositions
in \eqref{total:eq:composition-sum}.
Proposition~\ref{prop:general-classical-comparison} identifies the
counts over $\Q_p$ and $\F_p((t))$ for all of these compositions
outside one finite set of primes. Summing over them proves
\eqref{total:eq:irreducible-point-count}.
This proof concerns lattices over fields and their rational points.
We do not require the same truncation assertion for lattice families
over arbitrary nonreduced bases.
\end{proof}

Loop rotation gives an action on $A_{n,e}$ by
\[
 \rho_\lambda\!\left(
       \sum_{r=0}^{e-1}t^rx_r\right)
 =\sum_{r=0}^{e-1}\lambda^rt^rx_r.
\]
It gives an action on both $\mathscr Q_{n,e}$
and $\mathscr I_{n,e}$.

Replacing $t$ by $\lambda t$ fixes $\bfone$,
respects multiplication, and preserves $t$-stable
subspaces. It also leaves constant terms unchanged,
so both $\mathscr Q_{n,e}$ and $\mathscr I_{n,e}$
are preserved.

To apply Lemma~\ref{total:lem:torus-localization},
use the Pl\"ucker embedding of $G$. Rotation
multiplies each basis vector $t^re_i$ by $\lambda^r$.
It therefore multiplies a wedge of these vectors
by $\lambda^{r_1+\cdots+r_{N-e}}$, where the $r_j$
are their exponents. Thus each Pl\"ucker coordinate
is scaled separately, giving the required diagonal
action on the ambient projective space.

Set $I_{n,e}=(\mathscr I_{n,e,\Q})_{\mathrm{red}}$.
Lemma~\ref{total:lem:torus-localization}
and \eqref{eq:epsilon-L-1} give
\begin{equation}\label{total:eq:epsilon-fixed}
 \varepsilon_{12}(\chi_c^\ell(I_{n,e}))
 =
 \varepsilon_{12}\!\left(
 \chi_c^\ell((I_{n,e}^{\mathbb G_m})_{\mathrm{red}})
 \right).
\end{equation}

\begin{proposition}\label{total:prop:fixed-filtrations}
For $e\ge1$, the reduced fixed locus of
$I_{n,e}$ is the finite disjoint union of the reduced
projective varieties of filtrations
\begin{equation}\label{total:eq:filtration}
 \begin{gathered}
 F_0=\Q\bfone\subseteq F_1\subseteq\cdots
       \subseteq F_e=\Q^n,\\
 F_i\circled F_j\subseteq F_{i+j}\quad \text{and}\quad 
 \sum_{r=0}^{e-1}(n-\dim F_r)=e,
 \end{gathered}
\end{equation}
where $F_r=\Q^n$ for $r\ge e$.
The positive terms of $c_r=n-\dim F_r$,
$r\ge1$, form a partition of $e-(n-1)$,
with each part at most $n-1$.
\end{proposition}

\begin{proof}
The weight decomposition of $A_{n,e,\Q}$ is
$\bigoplus_{r=0}^{e-1}t^r\Q^n$.
Over any base with trivial $\mathbb G_m$-action,
an invariant subbundle and its locally free
quotient decompose into weight subbundles;
see \cite[Tag~0EKL]{StacksProject}.
Hence every invariant subbundle has the form
\[
 S=\bigoplus_{r=0}^{e-1}t^rF_r,
\]
where each $F_r$ is a subbundle of the trivial
rank-$n$ bundle. For fixed ranks $f_r$, these
are parametrized by
$\prod_{r=0}^{e-1}\Gr(f_r,\Q^n)$.

The unit and reduction conditions give
$F_0=\Q\bfone$, while $t$-stability gives
$F_r\subseteq F_{r+1}$.
For $i+j<e$, multiplication is
$(t^ix)\circled(t^jy)=t^{i+j}(x\circled y)$,
so closure is exactly
$F_i\circled F_j\subseteq F_{i+j}$.
Products of degree at least $e$ vanish.
Finally, the codimension of $S$ is
$\sum_r(n-f_r)$.

These are closed conditions on tautological
bundles over the product of Grassmannians.
\par
The ranks of the weight subbundles are locally constant. Fixing
these ranks therefore gives disjoint open and closed pieces of the
fixed-point scheme. On such a piece, the inclusions and product
conditions just described are precisely the vanishing of maps to
the tautological quotient bundles. This explains both why the
filtration varieties are projective and why their classes may be
added without overlapping pieces.

The constructions are inverse in families,
giving the asserted identification after
reduction.

The term $F_0$ contributes $n-1$ to the
codimension sum. The remaining codimensions
are nonincreasing integers between zero and
$n-1$, with sum $e-(n-1)$.
Deleting their zero tail gives the stated
partition. In particular, the fixed locus
is empty when $e<n-1$.
\end{proof}

For $n=10$ and $e=17$, these partitions have
sum $17-9=8$. There are twenty-two possibilities,
whose filtration dimensions are listed in
Section~\ref{total:sec-profiles}.
The partition $(6,2)$ gives dimensions
$(1,4,8,10)$. Write $U=F_1$ and $V=F_2$.
Its only multiplication condition not already
implied by the flag is $U^{\circled2}\subseteq V$.

Let $\mathscr C$ be the closed subscheme of
the flag variety of four-planes inside
eight-planes in $\Z^{10}$ along with the conditions
$\bfone\in U$ and $U^{\circled2}\subseteq V$.
These are vanishing conditions for the maps
from the scalar line to $\mathcal O^{10}/U$
and from $\Sym^2U$ to $\mathcal O^{10}/V$,
so $\mathscr C$ is projective over $\Z$.
For a field $k$, set
$\mathcal C_k=(\mathscr C_k)_{\mathrm{red}}$
and write
\begin{equation}\label{total:eq:critical-incidence}
 \mathcal C(k)=\mathcal C_k(k)
 =
 \left\{(U,V):
 \begin{array}{l}
 \bfone\in U\subset V\subset k^{10},\\
 \dim U=4,\quad\dim V=8,\quad
 U^{\circled2}\subseteq V
 \end{array}\right\}.
\end{equation}
We write $\mathcal C=\mathcal C_\Q$ when
taking cohomology. This is the reduced
fixed-locus piece with profile $(6,2)$.

Recall that $\mathcal C$ parametrizes flags
$\bfone\in U\subset V\subset\Q^{10}$ with
$\dim U=4$, $\dim V=8$, and
$U^{\circled2}\subseteq V$.
The smooth elliptic-quartic locus $\cE_4$
is an open subvariety of $\mathcal C$.
We now show that its contribution accounts
for the entire $S_{12}$-part of
$\chi_c(\mathcal C)$.

\begin{proposition}\label{total:prop:critical-augmentation}
In both realizations one has $[\chi_c(\mathcal C)]_{S_{12}}=-B_4(\LL)S_{12}$, and
consequently $\varepsilon_{12}(\chi_c^\ell(\mathcal C))=-B_4(1)=56$.
\end{proposition}

\begin{proof}
We prove the result in three steps. The flags are stratified according to the
number of independent quadratic relations among the ten coordinate evaluations.
In the first step we show that the $S_{12}$-part vanishes on every stratum
outside the elliptic locus and outside the common-plane locus. In the second
step, the common-plane locus is identified with an explicit variety, built on a
smaller ambient space. In the third step, a count of parameters shows that this
variety has zero $S_{12}$-part as well.

Let $R=U^{\circled2}$ and $r=\dim R$, and let $K_U$ be the kernel of the
multiplication map $\Sym^2U\to\Q^{10}$ which sends $uv$ to $u\circled v$; set
$a=\dim K_U=10-r$. Since $\bfone\in U$, every $u\in U$ is of the form
$\bfone\circled u$, and it follows that $U\subseteq R$. The defining condition
of the flag gives $R\subseteq V$, hence $r\le8$ and $a\ge2$.

For a fixed $U$, the spaces $V$ that occur are precisely the eight-planes
containing $R$, that is, the $(8-r)$-planes $V/R$ in $\Q^{10}/R$. On a stratum
on which $R$ has constant dimension, and is therefore a vector subbundle, these
choices form a Grassmannian bundle with fiber
$\Gr(8-r,\Q^{10}/R)\simeq\Gr(a-2,a)$. We may thus study the possible spaces $U$
first, and then account for the choices of $V$ by the bundle formula.

To interpret $K_U$, let $\ell_i:U\to\Q$ be the $i$-th coordinate evaluation and
put $P_i=[\ell_i]\in\Pp(U^\vee)$. Each $\ell_i$ is nonzero because
$\ell_i(\bfone)=1$, and the $\ell_i$ span $U^\vee$; hence the ten points $P_i$
span $\Pp(U^\vee)\simeq\Pp^3$. The elements of $K_U$ are exactly the quadratic
forms vanishing at all of these points, so that $a$ is the number of independent
quadratic relations among the coordinate evaluations.

We stratify the $U$-locus by the first independent quadruple of evaluations,
with respect to a fixed ordering of the quadruples.
Lemma~\ref{lem:canonical-frame} identifies each stratum with the corresponding
normalized projective configurations together with an avoided hyperplane, which
is the form in which the boundary results proved earlier apply.

Suppose first that $a\ge3$ and that the quadrics in $K_U$ have no common plane.
Proposition~\ref{prop:higher-kernel-boundary} then gives a zero $S_{12}$-part,
including the Grassmannian choices of $V$ above. If $a=2$, the quadrics form a
pencil, and Proposition~\ref{prop:pencil-incidence-boundary} shows that its
contribution vanishes unless the pencil cuts out a smooth elliptic quartic and
the ten marked points are distinct. This remaining locus is $\cE_4$. Here $r=8$,
so $V=R$ is uniquely determined, and
Corollary~\ref{cor:unrestricted-S12} gives
$[\chi_c(\cE_4)]_{S_{12}}=-B_4(\LL)S_{12}$. It remains to treat the common-plane
locus with $a\ge3$.

Assume therefore that every quadric in $K_U$ vanishes on a plane
$\Pi=\{\lambda=0\}$. Then every such quadric is divisible by $\lambda$, and we
may write $K_U=\lambda W$ for an $a$-dimensional space $W$ of linear forms on
$\Pp(U^\vee)$. Since the space of linear forms has dimension four, $a\le4$. If
$a=4$, then $W$ is the whole space of linear forms and the common zero set of
$K_U$ is the single plane $\Pi$; this is impossible, since the points $P_i$ lie
in that zero set and span $\Pp^3$. Therefore $a=3$.

The three independent linear forms in $W$ have a unique common zero $q$, and the
reduced common zero set of $K_U$ is $\Pi\cup\{q\}$. Moreover $q\notin\Pi$, since
otherwise all the $P_i$ would again lie in $\Pi$. Observe also that $\Pi$ is
unique: if all quadrics of $K_U$ vanished on a second plane as well, each of them
would be a scalar multiple of the product of the two plane equations,
contradicting $\dim K_U=3$. A pair $(\Pi,q)$ thus determines a well-defined
partition of the labels into $I=\{i:P_i\in\Pi\}$ and $J=\{i:P_i=q\}$, and
distinct label partitions give disjoint pieces. Both sets are nonempty, since
the points $P_i$ span $\Pp^3$: if all of them lay in $\Pi$, or if all of them
were equal to $q$, this would fail.

The normalization $\ell_i(\bfone)=1$ is useful here, since projectively equal
evaluations with this normalization are equal as linear functionals. In
particular, every vector of $U$ has a common coordinate value on $J$. Viewed as
an element of $U$, the form $\lambda$ vanishes on $I$ and takes a common nonzero
value $c$ on $J$; thus $\lambda=c\bfone_J$, and $\bfone_J\in U$. Subtracting from
a vector its common value on $J$ times $\bfone_J$ leaves a vector supported on
$I$, and therefore $U=U_I\oplus\Q\bfone_J$, where $U_I=U\cap\Q^I$ and
$\Q^I\subset\Q^{10}$ denotes the subspace of vectors vanishing outside $I$. We
have $\dim U_I=3$ and $\bfone_I\in U_I$. Products between the two summands
vanish, since their supports are disjoint, and $\bfone_J\circled\bfone_J=\bfone_J$;
hence $R=U_I^{\circled2}\oplus\Q\bfone_J$. As $a=3$ means that $\dim R=7$, it
follows that $\dim U_I^{\circled2}=6$.

Conversely, let $U_I\subseteq\Q^I$ be a three-plane containing $\bfone_I$ with
$\dim U_I^{\circled2}=6$, and set $U=U_I\oplus\Q\bfone_J$. Choose a basis
$x_1,x_2,x_3$ of $U_I$ and write $y=\bfone_J$. The three elements $yx_i$ of
$\Sym^2U$ are killed by coordinatewise multiplication, the six products coming
from $\Sym^2U_I$ have independent images, and the image of $y^2$ has support
disjoint from theirs. It follows that $K_U$ is spanned by $yx_1,yx_2,yx_3$, and
that its common zero set is the plane $y=0$ together with the point
$[0:0:0:1]$. This recovers exactly the common-plane configuration with label
partition $(I,J)$.

These two constructions identify the $U$-locus with a variety: the forward map
is the coordinate projection to $\Q^I$, of constant rank three, and the inverse
is the direct sum with $\Q\bfone_J$. Both maps are regular.

Let $m=|I|$. The equality $\dim U_I^{\circled2}=6$ requires $m\ge6$, since
$U_I^{\circled2}\subseteq\Q^I$, whereas $J\neq\varnothing$ gives $m\le9$. The
unital three-planes in $\Q^I$ form the Grassmannian $G_I=\Gr(2,\Q^I/\Q\bfone_I)$,
and the locus required here is $G_I\setminus D_I$, where $D_I$ is the closed
subvariety of $G_I$ consisting of those $U_I$ for which
$\dim U_I^{\circled2}\le5$; it is closed because it is defined by a rank
condition on the multiplication map.

We bound $\dim D_I$ by counting the parameters in a nonzero quadratic relation.
Choose three coordinate evaluations that are independent on $U_I$, and use the
unique basis of $U_I$ in which they are the three coordinate vertices of
$\Pp^2$. With respect to this basis, $\bfone_I$ is the sum of the three basis
vectors, and hence every other evaluation point lies in the affine plane
$X_1+X_2+X_3=1$. A quadratic relation must vanish at the three coordinate
vertices, and is therefore of the form
$\alpha X_1X_2+\beta X_1X_3+\gamma X_2X_3$; the nonzero relations up to scalar
form a $\Pp^2$. Once a relation is chosen, each of the remaining $m-3$ evaluation
points must lie on its affine conic, and thus contributes at most one parameter;
the resulting incidence surjects onto $D_I$ on this chart. Note that a nonzero
homogeneous quadratic form cannot vanish identically on the affine plane
$X_1+X_2+X_3=1$: by homogeneity it would then vanish on the dense open set
$X_1+X_2+X_3\neq0$, and hence be zero. The incidence thus has a two-dimensional
parameter space for the relation and at most one parameter for each remaining
label, and since finitely many choices of the three evaluations cover $G_I$, we
obtain $\dim D_I\le2+(m-3)=m-1\le8$.

For these spaces $U$ we have $a=3$, and the fiber of choices of $V$ is a
$\Pp^2$. The class of the piece indexed by $(I,J)$ is therefore
$[\Pp^2]([G_I]-[D_I])$. The Grassmannian class is a polynomial in $\LL$, whereas
$\dim D_I\le8$, and Lemma~\ref{lem:low-dimensional-class} therefore shows that
this expression has zero $S_{12}$-part. Here we argue with classes rather than
with dimensions, since the dimension of $G_I\setminus D_I$ itself need not be at
most ten. Indeed, the term $[G_I]$ is Tate by its Schubert decomposition, while
$[D_I]$ has a base of dimension at most eight, and multiplying either term by
$[\Pp^2]=1+\LL+\LL^2$ introduces only Tate twists. Their difference therefore
has zero $S_{12}$-part in the alternating compactly supported Euler class, which
is the assertion needed here.

Summing over the finitely many label partitions proves the same assertion for
the whole common-plane locus. We have thus treated the complement of $\cE_4$ in
$\mathcal C$, and its $S_{12}$-part is zero, so that additivity gives
$[\chi_c(\mathcal C)]_{S_{12}}=-B_4(\LL)S_{12}$. Finally,
$\varepsilon_{12}(\chi_c^\ell(\mathcal C))=-B_4(1)=56$.
\end{proof}
\section{The remaining $21$ profiles}\label{total:sec-profiles}

\par
Recall that the \emph{profile} of a homogeneous lattice is the sequence of
positive codimensions $10-\dim F_i$, for $i\ge1$, with the final zero terms
omitted. We call $(6,2)$ the critical profile because
it is the one contributing the elliptic-quartic term. The preceding section identifies a non-Tate contribution coming from a twist of $S_{12}$ from
the fixed locus corresponding to the profile $(6,2)$.
The full irreducible count includes twenty-one other profiles,
and we must show that their contributions cannot cancel it.
We prove that none of these profiles contains a Tate twist of
$S_{12}$ in its compactly supported cohomology.
Most cases reduce to Grassmannians or spaces of isotropic
subspaces for quadratic forms. In the remaining cases, we
bound the dimension of the spaces over which these bundles
vary. The bounds are at most ten, whereas $S_{12}$ has Hodge
level and Hodge--Tate spread eleven. We then apply the
loop-rotation identity to deduce that $g_{10}(p^{17})$ is
not eventually polynomial in $p$.

Put $A=\Q^{10}$, with coordinatewise multiplication.
For subspaces of $\Q^N$, write
\[
 BC=\Span_\Q\{b\circled c:b\in B,\ c\in C\},\]and\[
 U^j=\Span_\Q\{u_1\circled\cdots\circled u_j:u_i\in U\}.
\]

\par
The \emph{profile} of a homogeneous lattice is the sequence of
positive codimensions $10-\dim F_i$, for $i\ge1$, with the final zero
terms omitted. Since the spaces $F_i$ are nested, these codimensions
are nonincreasing. Repeated parts therefore mean repeated spaces
in consecutive degrees. We call $(6,2)$ the critical profile because
it is the one contributing the elliptic-quartic term; the other
profiles are called noncritical.

For a partition $c=(c_1,\ldots,c_l)$ of $8$, let
$\mathcal T_c$ parametrize filtrations
$F_0=\Q\bfone\subseteq F_1\subseteq\cdots\subseteq F_l
\subseteq A$ with $\dim F_i=10-c_i$ and
$F_iF_j\subseteq F_{i+j}$, where $F_i=A$ for $i>l$.
Thus only products with $i,j\ge1$ and $i+j\le l$
impose conditions.

\par
The parameter space $\mathcal T_c$ is the reduced closed subvariety
of the corresponding partial flag variety defined by these product
inclusions. For example, the inclusion $F_iF_j\subseteq F_{i+j}$
means that the multiplication map from the two tautological
subbundles has zero image in the quotient bundle $A/F_{i+j}$.
Repeated dimensions in a flag force equality of the corresponding
spaces. This explains why repeated parts of $c$ give the algebra
and stability conditions used below.

We first treat conditions of the form $U^2\subseteq T$,
where $T$ is a hyperplane. Recall that a subspace $P$ is totally isotropic for a symmetric
bilinear form $b$ if $b(x,y)=0$ for every $x,y\in P$.

\begin{lemma}\label{revprelim:split-og-tate}
Let $W$ be a split nondegenerate quadratic space over $\Q$.
The variety $\operatorname{OG}(a,W)$ of totally isotropic
$a$-planes has only Tate cohomology.
This includes both components when $\dim W=2a$.
\par
Here "split" means that $W$ is an orthogonal sum of hyperbolic planes,
with one additional nondegenerate line if $\dim W$ is odd. A
hyperbolic plane has a basis $e,f$ with $b(e,e)=b(f,f)=0$ and
$b(e,f)=1$. The variety $\operatorname{OG}(a,W)$ is a closed
subvariety of $\Gr(a,W)$: its defining condition is that the form
restrict to zero on the tautological subbundle.

\end{lemma}

\begin{proof}
Each connected component is a projective homogeneous space
for the split special orthogonal group. The Bruhat
decomposition for its parabolic quotient gives a paving
by affine spaces defined over $\Q$; see
\cite[\S21h]{MilneAlgebraicGroups}.
Localization therefore gives the assertion.
In the even-dimensional maximal case, apply this to
each of the two components.
\end{proof}

Let $E\to B$ be a vector bundle and $L\to B$ a
line bundle. A symmetric bilinear form on $E$
with values in $L$ is an $\cO_B$-linear map
\[
 b:E\otimes_{\cO_B}E\longrightarrow L,
\]such that $b(u,v)=b(v,u)$.
\begin{lemma}\label{lem:relative-quadratic-flags}
Let $E\to B$ be a vector bundle with a symmetric bilinear
form taking values in a line bundle, and suppose
$\dim B\le d$. Let $Z\to B$ parametrize its totally isotropic
$a$-planes. Every simple constituent of $H_c^*(Z)$ is a
subquotient of a Tate twist of the cohomology of a variety
of dimension at most $d$.

Consequently its Hodge level and individual Hodge--Tate
spread are at most $d$. If $d\le10$, no Tate twist of
$S_{12}$ occurs.
\end{lemma}

\begin{proof}
We trivialize the line bundle in which the form takes
values, and stratify $B$ by the rank of the resulting
map $E\to E^\vee$.
\par
The strata are given their reduced induced structures. On a
constant-rank stratum, elementary row operations on an invertible
minor identify the kernel and image with locally free summands.
Thus the radical used below is a vector bundle. We may replace a
finite open cover by a finite disjoint decomposition into locally
closed pieces, so all subsequent local choices can be combined by
localization.
 On each rank stratum, its kernel
\[
 R=\{v\in E:b(v,w)=0\text{ for every }w\in E\}
\]
is a vector subbundle, called the radical.
Locally choose a complementary subbundle $M$,
so that $E=R\oplus M$. The restriction of the
form to $M$ is nondegenerate, because its entire
radical has been removed.

After a further finite decomposition, we may
trivialize $R$ and choose an orthogonal basis
$m_1,\ldots,m_r$ of $M$, with
$b(m_i,m_i)=a_i$ invertible and
$b(m_i,m_j)=0$ for $i\ne j$.
This is the usual diagonalization of a symmetric
form, carried out locally where each chosen
diagonal coefficient is invertible.

For an invertible function $a_i$, adjoining a
square root $u_i$ gives a finite \'etale cover:
the equation is $u_i^2=a_i$, and its derivative
$2u_i$ is invertible. Take the fiber product
of these covers and also adjoin $v$ with
$v^2=-1$. Denote the resulting cover by
$B'\to B_0$, where $B_0$ is the piece under
consideration. Rescaling $m_i$ by $u_i^{-1}$
makes every diagonal coefficient equal to one.
Using $v$, each pair of these coordinates
becomes a hyperbolic plane. Thus, over $B'$,
the form is isometric to
\[
 E_{B'}=R\oplus(M_0\otimes_\Q\cO_{B'}),
\]
where $R$ is trivial and $M_0$ is a fixed
split nondegenerate quadratic space over $\Q$.

We now describe the isotropic $a$-planes for
this form. Fix a point of $B'$ and an isotropic
plane $P$, and set $D=P\cap R$ and $Q=\operatorname{im}(P\longrightarrow M_0)$. Stratify by $c=\dim D$. Then $\dim Q=a-c$.
The form vanishes on $R$, so $P$ is isotropic
exactly when $Q$ is isotropic in $M_0$.
There is no restriction on the $c$-plane
$D\subseteq R$.

For fixed $D$ and $Q$, the projection
$P/D\to Q$ is an isomorphism. Consequently
$P/D$ is the graph of a unique linear map $\phi:Q\longrightarrow R/D$.
Conversely, every such map gives the isotropic
plane
\[
 P_\phi=
 \{(r,q)\in R\oplus Q:r\bmod D=\phi(q)\}.
\]
It has intersection $D$ with $R$ and image
$Q$ in $M_0$. Thus the choices of $P$ with
fixed $D,Q$ form the vector space
$\operatorname{Hom}(Q,R/D)$.

Writing $\rho=\operatorname{rank}R$,  the stratum
with intersection dimension $c$ is a vector
bundle of rank $(a-c)(\rho-c)$ over
\[
 B'\times\Gr(c,\rho)
       \times\operatorname{OG}(a-c,M_0).
\]
The last two factors have Tate cohomology.
The vector-bundle formula and K\"unneth
therefore show that every simple constituent
of the cohomology of this stratum comes from
a Tate twist of $H_c^j(B')$.
Localization over the finitely many values
of $c$ gives the same conclusion for
$Z'=Z\times_{B_0}B'$.

Finally, $p:Z'\to Z|_{B_0}$ is finite \'etale.
Its pullback and trace satisfy
$\operatorname{Tr}\circ p^*=(\deg p)\operatorname{id}$.
With rational coefficients, pullback therefore
identifies $H_c^i(Z|_{B_0})$ with a direct
summand of $H_c^i(Z')$. These maps respect
the Hodge structures and the arithmetic
Galois action. Applying localization once
more to the pieces $B_0$ proves the asserted
description of the constituents of $H_c^*(Z)$.

Each finite cover $B'$ has dimension at most
$d$. The dimension bounds established earlier
therefore give Hodge level and individual
Hodge--Tate spread at most $d$.
Since Tate twists preserve these quantities
and $S_{12}$ has level and spread eleven,
its Tate twists are excluded when $d\le10$.
\end{proof}

\begin{lemma}\label{total:lem-one-hyperplane}
Let $N\ge2$ and $1\le d\le N-1$. Define
\[
 X_{N,d}=
 \{(U,T):\bfone\in U\subseteq T\subseteq\Q^N,\
   \dim U=d,\ \dim T=N-1,\ U^2\subseteq T\}.
\]
Every simple constituent of $H_c^*(X_{N,d})$ is a
subquotient of a Tate twist of the cohomology of a variety
of dimension at most $N-2$. In particular, no Tate twist
of $S_{12}$ occurs if $N\le12$.
\end{lemma}

\begin{proof}
Write $T=\ker\lambda$. The hyperplanes containing
$\bfone$ form
\[
 B=\Pp\{\lambda\in(\Q^N)^\vee:\lambda(\bfone)=0\}
   \simeq\Pp^{N-2}.
\]
The form $b_\lambda(x,y)=\lambda(x\circled y)$
takes values in $\cO_B(1)$. On $T$, the vector $\bfone$
belongs to its radical, so the form descends to
$T/\Q\bfone$. The condition $U^2\subseteq T$ says
exactly that $U/\Q\bfone$ is a totally isotropic
$(d-1)$-plane in this quotient.
Apply Lemma~\ref{lem:relative-quadratic-flags}.
\end{proof}
Let $\pi=\{I_1,\ldots,I_h\}$ be a partition of
$\{1,\ldots,N\}$ into nonempty disjoint blocks.
Its coordinate-partition algebra is
\[
 H_\pi=
 \{x\in\Q^N:x_i=x_j
   \text{ whenever }i,j\text{ belong to the same block}\}.
\]
Thus a vector in $H_\pi$ has one common value on
$I_1$, another on $I_2$, and so on. For example,
the partition $\{\{1,3\},\{2,4,5\}\}$ gives
$H_\pi=\{(a,b,a,b,b):a,b\in\Q\}$.
Coordinatewise addition and multiplication preserve
these equalities, so $H_\pi$ is a unital subalgebra
of $\Q^N$.

For a block $I$, let $\bfone_I$ denote the vector
whose $i$th coordinate is $1$ if $i\in I$ and
$0$ otherwise. Every vector in $H_\pi$ has a unique
expression
\[
 x=a_1\bfone_{I_1}+\cdots+a_h\bfone_{I_h},
\]
where $a_j$ is its common coordinate value on $I_j$.
Hence the block indicators form a basis of $H_\pi$,
and $\dim H_\pi=h$. We may
identify $H_\pi$ with $\Q^h$ as an algebra.

\par
For a subspace $U\subseteq H$, write $\Q[U]$ for the smallest
unital subalgebra of $H$ containing $U$; it consists of finite
$\Q$-linear combinations of products of elements of $U$, including
the empty product $\bfone$. A subspace $V\subseteq\Q^N$ is
$H$-stable if $h\circled v\in V$ for every $h\in H$ and $v\in V$.

\begin{lemma}\label{total:lem-partition-algebras}
Every unital subalgebra of $\Q^N$ is a
coordinate-partition algebra. In particular, there
are finitely many such algebras. Given an algebra $H$, set
\[
 A_d(H)=
 \{U\subseteq H:\bfone\in U,\ \dim U=d,\ \Q[U]=H\}.
\]
Then $A_d(H)$ has only Tate cohomology.
The same holds for the varieties of $H$-stable spaces.
\end{lemma}
\begin{proof}
The classification follows from
\cite[Lemma~2.7]{MirandolaZemor2015}.
In particular, $H$ has only finitely many
proper unital subalgebras, say $H_1,\ldots,H_m$.

To study $A_d(H)$, begin with the Grassmannian
$G=\Gr(d-1,H/\Q\bfone)$ of all unital $d$-planes
in $H$. Such a plane fails to generate $H$
precisely when it is contained in one of the
$H_i$. Thus, setting
$Y_i=\Gr(d-1,H_i/\Q\bfone)$, we have
$A_d(H)=G\setminus Y$, where $Y=\bigcup_iY_i$.
For every nonempty set of indices $J$,
\[
 \bigcap_{j\in J}Y_j
 =
 \Gr\left(d-1,
   \left(\bigcap_{j\in J}H_j\right)/\Q\bfone\right),
\]
or the intersection is empty.
Every such intersection therefore has Tate
cohomology, by the Schubert decomposition.

We first show that $Y$ has Tate cohomology.
For two closed subvarieties, the
compact-support Mayer--Vietoris sequence contains
\[
 \cdots\longrightarrow H_c^{i-1}(Y_1\cap Y_2)
 \longrightarrow H_c^i(Y_1\cup Y_2)
 \longrightarrow H_c^i(Y_1)\oplus H_c^i(Y_2)
 \longrightarrow\cdots.
\]
By exactness, every simple constituent of the
middle group occurs in one of the adjacent
groups. Hence the union has only Tate
constituents whenever both pieces and their
intersection do. Applying this argument
inductively proves the assertion for $Y$.
At each step, the intersection of the new
piece with the preceding union is itself a
union of intersections of the $Y_i$, so the
same induction applies.

Now use the localization sequence
\[
 \cdots\longrightarrow H_c^{i-1}(Y)
 \longrightarrow H_c^i(A_d(H))
 \longrightarrow H_c^i(G)
 \longrightarrow\cdots.
\]
The adjacent groups have only Tate constituents,
and exactness gives the same conclusion for
$H_c^i(A_d(H))$.

For the assertion about $H$-stable spaces,
the block idempotents separate the choices
on the individual coordinate blocks.
Indeed, if the blocks of $H$ are
$I_1,\ldots,I_h$, stability gives $V=\bigoplus_{j=1}^h V_j$, where
$V_j=\bfone_{I_j}V\subseteq\Q^{I_j}$.
The condition $H\subseteq V$ is equivalent
to $\bfone_{I_j}\in V_j$ for every $j$.
Thus, for prescribed dimensions
$v_j=\dim V_j$, the choices form
$\prod_j\Gr(v_j-1,|I_j|-1)$.
These are products of Grassmannians and
therefore have Tate cohomology.
\par
If an $H$-stable space $V$ is not required to contain $H$, the same
decomposition gives $\prod_j\Gr(v_j,|I_j|)$ instead. Taking the
finite union over the possible block dimensions proves the
assertion for all $H$-stable spaces. The version with
$\Gr(v_j-1,|I_j|-1)$ is the one used when $H\subseteq V$.

\end{proof}

\begin{lemma}\label{total:lem-generated-algebra}
Let $\bfone\in B\subseteq C\subseteq\Q^N$ and set
$H=\Q[B]$. Then $BC\subseteq C$ if and only if
$C$ is $H$-stable. In this case $H\subseteq C$
and $B^2\subseteq C$.

For fixed $H$ and prescribed dimensions, the choices
of $B$ generating $H$ and of $H$-stable $C$ containing
$H$ are independent and have only Tate cohomology.
\end{lemma}

\begin{proof}
If multiplication by $B$ preserves $C$, so does
multiplication by every sum of products of elements
of $B$. These elements form $H$.
Since $\bfone\in C$, this also gives $H\subseteq C$.
The converse is immediate.
For fixed $H$, the parameter space is the product
of $A_{\dim B}(H)$ with the $H$-stable-space variety
in Lemma~\ref{total:lem-partition-algebras}.
\end{proof}

For a subspace $R\subseteq\Q^N$, set
$\operatorname{Stab}(R)=\{a\in\Q^N:aR\subseteq R\}$.
This is a unital subalgebra. Thus $\operatorname{Stab}(R)$ consists of the vectors whose
coordinatewise multiplication maps preserve $R$. The notation
refers to this algebra of multiplication operators, with the
vector $\bfone$ acting as the identity.

\begin{lemma}\label{total:lem-hyperplane-stabilizer}
Let $T=\ker\lambda$ contain $\bfone$, and set
$S=\{i:\lambda_i\ne0\}$ and $s=|S|$. Then
\[
 H_S:=\operatorname{Stab}(T)
 =\{x\in\Q^N:x_i\text{ is constant for }i\in S\}
\]and $\dim H_S=N+1-s$. Further, $H_S\subseteq T$ and
$\operatorname{rad}(b_\lambda|_T)=H_S$. The hyperplanes with support $S$ form
\[
 B_S=
 \{[\lambda_i]_{i\in S}:
       \textstyle\sum_{i\in S}\lambda_i=0,\
       \lambda_i\ne0\text{ for }i\in S\}.
\]
Here $s\ge2$, and $B_S$ is a hyperplane-arrangement
complement in $\Pp^{s-2}$ with only Tate cohomology.
A totally isotropic $d$-plane for $b_\lambda$ satisfies
\begin{equation}\label{total:eq-isotropic-support-bound}
 d\le N-s+\lfloor s/2\rfloor.
\end{equation}
\end{lemma}

\begin{proof}
The condition $xT\subseteq T$ says that
$y\mapsto\lambda(x\circled y)$ is a scalar multiple
of $\lambda$. Thus $\lambda_i x_i=c\lambda_i$
for every $i$. This gives the description of $H_S$.
It also gives
$\lambda(x)=c\sum_{i\in S}\lambda_i=0$,
so $H_S\subseteq T$.
The same calculation describes the radical of
the restricted form.

The assertion about $B_S$ follows by removing
coordinate hyperplanes from
$\sum_{i\in S}\lambda_i=0$ in $\Pp^{s-1}$.
All their intersections are projective linear
spaces, so localization gives Tate cohomology.

Finally, the radical of $b_\lambda$ on $\Q^N$
has dimension $N-s$. Its nondegenerate quotient
has dimension $s$, and an isotropic subspace
of that quotient has dimension at most
$\lfloor s/2\rfloor$. This proves
\eqref{total:eq-isotropic-support-bound}.
\end{proof}

\begin{lemma}\label{total:lem-pure-hyperplane-tail}
Let $N\ge2$, $1\le d\le N-1$, and $r\ge1$.
Consider multiplicative filtrations with $F_1=U$,
$F_2=\cdots=F_{r+1}=T$, $\dim U=d$, and
$\dim T=N-1$.
Their cohomology has Hodge level and individual
Hodge--Tate spread at most $N-2$.
If $r\ge2$, it has only Tate cohomology.
\end{lemma}

\begin{proof}
Recall that $F_1=U$, that $F_2,\ldots,F_{r+1}$
are all equal to $T$, and that every later term
is $\Q^N$. Thus only products whose indices
sum to at most $r+1$ impose a condition.

For $r=1$, the proper terms are $U,T$.
The only required product inclusion is
$F_1F_1\subseteq F_2$, namely $U^2\subseteq T$.
The parameter space is therefore $X_{N,d}$,
and Lemma~\ref{total:lem-one-hyperplane} applies.

For $r=2$, the proper terms are $U,T,T$.
Besides $U^2\subseteq T$, we require
$F_1F_2\subseteq F_3$, or $UT\subseteq T$.
This says that multiplication by every element
of $U$ preserves $T$.

Write $T=\ker\lambda$ and fix the support $S$
of $\lambda$. By
Lemma~\ref{total:lem-hyperplane-stabilizer},
the condition $UT\subseteq T$ is equivalent
to $U\subseteq H_S$. Since $H_S$ is an algebra
contained in $T$, this also gives
$U^2\subseteq H_S\subseteq T$.
Thus no separate square condition remains.

For fixed $S$, the algebra $H_S$ is fixed
and has dimension $N+1-s$, where $s=|S|$.
We may therefore choose $T\in B_S$ and,
independently, a unital $d$-plane in $H_S$.
The resulting parameter space is
\[
 B_S\times\Gr(d-1,H_S/\Q\bfone)
 \simeq B_S\times\Gr(d-1,N-s).
\]
It is empty if $d>N+1-s$.
Both factors have Tate cohomology.

For $r\ge3$, the term $F_4$ is still $T$.
Hence $F_2F_2\subseteq F_4$ requires
$T^2\subseteq T$. Since $T$ contains $\bfone$,
it is a unital subalgebra, and therefore one
of finitely many coordinate-partition
hyperplanes. For each such $T$, any unital
$d$-plane $U\subseteq T$ is allowed:
all products among $U$ and $T$ already lie
in $T$. Its choices form $\Gr(d-1,N-2)$.
Thus these cases also have Tate cohomology.
\end{proof}

\begin{lemma}\label{total:lem-codim-two-hyperplane-tail}
Let $N\ge5$ and $1\le d\le N-2$.
Consider multiplicative filtrations with proper
terms $U,V,T,\ldots,T$, where $T$ occurs $k\ge2$
times, $\bfone\in U\subseteq V\subseteq T\subseteq\Q^N$,
and $(\dim U,\dim V,\dim T)=(d,N-2,N-1)$.
Every simple cohomology constituent is a subquotient
of a Tate twist of the cohomology of a variety of
dimension at most $N-3$.
In particular, no Tate twist of $S_{12}$ occurs
if $N\le13$.
\end{lemma}

\begin{proof}
For $k=2$, the conditions reduce to $U^2\subseteq V$, $UT\subseteq T$ and $V^2\subseteq T$. Write $T=\ker\lambda$ and fix its support $S$.
The last condition makes $V$ an isotropic
$(N-2)$-plane for $b_\lambda$.
By \eqref{total:eq-isotropic-support-bound},
$N-2\le N-s+\lfloor s/2\rfloor$, so $2\le s\le4$. We have that $U\subseteq H_S$.

If $s=2$, then $B_S$ is a point and
$T=H_S\simeq\Q^{N-1}$ as an algebra.
The remaining condition is $U^2\subseteq V$,
giving $X_{N-1,d}$.
Lemma~\ref{total:lem-one-hyperplane} gives
the bound $N-3$.

If $s=3$, the form on $T/H_S$ is a
nondegenerate form on a line.
It has no nonzero isotropic vectors, so $V=H_S$.
The choices of $U$ form $\Gr(d-1,N-3)$ over
the one-dimensional base $B_S$.

If $s=4$, the form on $T/H_S$ is nondegenerate
of dimension two. An isotropic $(N-2)$-plane
$V$ must contain $H_S$ and choose an isotropic
line in this quotient.
These lines form a finite \'etale double cover
of $B_S$, of dimension two.
Over this cover, $U$ is any unital $d$-plane
in $H_S$, with choices $\Gr(d-1,N-4)$.
Its square lies in $H_S\subseteq V$.
Thus the required constituent bound follows
from the bundle formula. The double cover
need not itself have Tate cohomology.

For $k=3$, the additional condition is
$VT\subseteq T$. It forces $V\subseteq H_S$,
so only $s=2,3$ remain.
For $k\ge4$, the condition $T^2\subseteq T$
also appears, forcing $s=2$.
The preceding descriptions remain valid.
Localization over the finite support decomposition
proves the assertion.
\end{proof}

\begin{lemma}\label{total:lem-kneser-parameter-bound}
Let $1\le u\le q\le N$, and let
$\bfone\in U\subseteq\Q^N$ satisfy
$\dim U=u$ and $r=\dim U^2\le q$. Set $H=\operatorname{Stab}(U^2)$, $h=\dim H$,
$W=HU$, and $d=\dim W$. Then
\begin{equation}\label{total:eq-kneser-constraints}
 r\ge2d-h\quad \text{and}\quad \max(u,h)\le d\le r\le q.
\end{equation}
Fix the coordinate blocks of $H$, of sizes
$n_1,\ldots,n_h$, and the dimensions $w_j$ of
the corresponding summands of $W$.
The locus of these $U$ has dimension at most
\begin{equation}\label{revkneser:parameter-bound}
 \sum_{j=1}^h(w_j-1)(n_j-w_j)+(u-1)(d-u)
 \le\Phi_{N,u}(h,d),
\end{equation}
where
\[
 \Phi_{N,u}(h,d)
 =(d-h)(N-d)+(u-1)(d-u).
\]
Fixing these ranks and algebras gives a finite
locally closed stratification.
\end{lemma}

\begin{proof}
Put $R=U^2$. Since $\bfone\in U$ and $HR=R$,
we have $U,H\subseteq W\subseteq R$ and
$W^2=H^2U^2=R$.
Apply \cite[Theorem~3.3]{MirandolaZemor2015}
to $W,W$ to obtain $r\ge2d-h$.
This proves \eqref{total:eq-kneser-constraints}.

\par
The reason for enlarging $U$ to $W=HU$ is that multiplication by
$H$ then preserves $W$, while the square remains $R$. Indeed,
$H$ contains $\bfone$, so $H^2=H$ and
$W^2=H^2U^2=HR=R$. The stabilizer in the cited inequality is
therefore precisely the algebra $H$ already chosen.

For fixed $H$, the choices of $W$ form
$\prod_j\Gr(w_j-1,n_j-1)$.
For fixed $W$, the unital $u$-planes form
$\Gr(u-1,d-1)$.
The dimension of this incidence is the first
expression in \eqref{revkneser:parameter-bound}.

\par
Here every $w_j$ is at least one, since $W$ contains the block
indicator $\bfone_{I_j}$. The factors have dimensions
$(w_j-1)(n_j-w_j)$ and $(u-1)(d-u)$, respectively.
We count all such pairs $(U,W)$, allowing pairs that do not have
the prescribed square or stabilizer. This can only increase the
dimension and hence gives an upper bound for the required locus.

Since
$\sum_j(w_j-1)=d-h$ and
$\sum_j(n_j-w_j)=N-d$, it is at most
$\Phi_{N,u}(h,d)$.

To apply this bound to the actual $U$-locus,
first fix the rank of $\Sym^2U\to\Q^N$.
Its image $R$ then varies as a vector subbundle.
The stabilizer is the kernel of $\Q^N\to\operatorname{Hom}(R,\Q^N/R)$ sending
$a$ to the linear map $x\mapsto a\circled x\bmod R$.
On constant-rank strata it varies regularly
and takes values among finitely many
coordinate-partition algebras.
Fixing $H$ and the ranks of its block projections
on $U$ makes $W=HU$ vary regularly as well.
The graph of $U\mapsto W$ lies in the incidence
just counted. This proves both the dimension
bound and the stratification assertion.
\end{proof}

\begin{lemma}\label{total:lem-small-squares}
The loci
\[
 \begin{aligned}
 D_5&=\{U\subseteq A:\bfone\in U,\ \dim U=5,\
                         \dim U^2\le7\},\\
 D_6&=\{U\subseteq A:\bfone\in U,\ \dim U=6,\
                         \dim U^2\le7\}
 \end{aligned}
\]
satisfy $\dim D_5\le10$ and $\dim D_6\le5$.
\end{lemma}

\begin{proof}
In Lemma~\ref{total:lem-kneser-parameter-bound},
take $N=10$ and $q=7$.
Then $u\le d\le7$ and $h\ge2d-7$.
For fixed $d$, the bound $\Phi_{10,u}(h,d)$
decreases with $h$, giving
\[
 \begin{array}{c|c|c}
 u&d&\Phi_{10,u}(2d-7,d)\\\hline
 5&5,6,7&10,8,8\\
 6&6,7&4,5.
 \end{array}
\]
Take the maximum over the finitely many strata.
\end{proof}

\begin{proposition}\label{total:prop-large-first-space}
The profiles $(5,3)$ and $(4,3,1)$ contain no
Tate twist of $S_{12}$ or $S_{12,\ell}$ in
compactly supported cohomology.
\end{proposition}

\begin{proof}
For $(5,3)$, the proper terms have dimensions
$(5,7)$ and the only condition is $U^2\subseteq V$.
On the stratum where $r=\dim U^2\le7$, the choices
of $V$ form $\Gr(7-r,A/U^2)$.
Its base lies in $D_5$ and has dimension at most ten.

For $(4,3,1)$, the proper dimensions are $(6,7,9)$,
with conditions $U^2\subseteq V$ and $UV\subseteq T$.
If $\dim U^2=7$, then $V=U^2$ and the base of
choices of $U$ lies in $D_6$, of dimension at most five.
If $\dim U^2=6$, then $U^2=U$, so $U$ is one of
finitely many partition algebras; the choices of
$V$ form $\Pp(A/U)=\Pp^3$.

In either case, stratify by $s=\dim UV$.
The hyperplanes $T$ containing $UV$ form
$\Pp((A/UV)^\vee)$, or the empty set if $s=10$.
Since $\bfone\in U$, we have $V\subseteq UV$,
so this also imposes $V\subseteq T$.
The bundle formula and
Lemma~\ref{revprelim:relative-hodgelevel}
give the required exclusions.
\end{proof}

The next argument treats three-step flags.
When the first space is two-dimensional, its
products are controlled by four elementary
moment equations.

\begin{lemma}\label{total:lem-cubic-moment-base}
For $s\ge3$, let $M_s$ parametrize pairs
$([\lambda],P)$, where
$[\lambda]\in\Pp((\Q^s)^\vee)$,
$P$ is a two-plane containing $\bfone$, and
$\lambda(P^3)=0$. Then
\[
 \dim M_s\le\max\{s-3,2s-7\}.
\]
\end{lemma}

\begin{proof}
Write $P=\langle\bfone,z\rangle$.
Stratify by the partition of the coordinate labels
on which the values of $z$ agree, and let $v\ge2$
be the number of blocks.
Replacing $z$ by $az+b\bfone$ does not change $P$.
Normalize its values on two specified blocks to
$0$ and $1$.

\par
More precisely, two choices $z,z'$ spanning $P$ with $\bfone$
satisfy $z'=az+b\bfone$ with $a\ne0$. On a fixed equality
partition, choose two of its blocks in a fixed order. Their
values are distinct, so there is a unique such change giving
values $0$ and $1$ on those two blocks. The remaining block
values are then genuine coordinates for $P$ on this stratum.

 The remaining distinct block values
then vary in an open subset of $\A^{v-2}$.

The condition on $\lambda$ is
\[
 \sum_{i=1}^s\lambda_i z_i^j=0
\]for $0\le j\le3$.
The coefficient matrix has rank $\min(4,v)$,
by the Vandermonde determinant.
Thus the projective space of possible $\lambda$
is empty or has dimension $s-\min(4,v)-1$.
The stratum has dimension at most
\[
 v-2+s-\min(4,v)-1
 =
 \begin{cases}
 s-3,&2\le v\le3,\\
 s+v-7\le2s-7,&v\ge4.
 \end{cases}
\]
There are finitely many equality partitions.
\end{proof}

\begin{lemma}\label{total:lem-three-step-moments}
Let $N\ge4$ and $2\le d\le N-2$. Define
\[
 Y_{N,d}=\left\{(U,V,T):
 \begin{gathered}
 \bfone\in U\subseteq V\subseteq T\subseteq\Q^N,\\
 (\dim U,\dim V,\dim T)=(d,N-2,N-1),\\
 U^2\subseteq V,\qquad UV\subseteq T
 \end{gathered}\right\}.
\]
Every simple constituent of $H_c^*(Y_{N,d})$
is a subquotient of a Tate twist of the cohomology
of a variety of dimension at most
\[
 L(N,d)=\max\{N-3,2N-2d-3\}.
\]
In particular, no Tate twist of $S_{12}$ occurs
if $L(N,d)\le10$.
\end{lemma}

\begin{proof}
Write $T=\ker\lambda$ and fix its support $S$,
of size $s$. Put
$P=\operatorname{pr}_S(U)$ and $t=\dim P$.
Under the ordinary coordinate pairing,
$UV\subseteq T$ means
\[
 \operatorname{diag}(\lambda)U\subseteq V^\perp.
\]
The two sides have dimensions $t$ and two,
respectively. Since $\bfone_S\in P$, we have
$t=1$ or $2$. These are locally closed rank
conditions.

Suppose first that $t=2$.
The inclusion is then an equality, so
\[
 V=(\operatorname{diag}(\lambda)P)^\perp
\]
is uniquely determined.
The condition $U^2\subseteq V$ says exactly
$\lambda(P^3)=0$. If
$P=\langle\bfone_S,z\rangle$, these are
\begin{equation}\label{total:eq-cubic-moments}
 \sum_{i\in S}\lambda_i z_i^j=0.
\end{equation}
They also ensure $U\subseteq V\subseteq T$.

\par
To see the equivalence, a vector $u_1\circled u_2$ lies in $V$
exactly when $\lambda(u_1\circled u_2\circled u_3)=0$ for every
$u_3\in U$. The restrictions of the $u_i$ to $S$ fill $P$, so
these are precisely the cubic moment conditions. Taking one of
the $u_i$ equal to $\bfone$ also gives $U\subseteq V$; taking
$u_3=\bfone$ in the definition of $V$ gives $V\subseteq T$.

The case $s=2$ is empty, since then
$P=\Q^2$ and $\lambda(P)=0$ forces $\lambda=0$.

For $s\ge3$, the pair $([\lambda],P)$ lies
in the open part of $M_s$ where every supported
coefficient is nonzero.
Also $D=U\cap\Q^{S^c}$ has dimension $d-2$,
so $s\le N-d+2$.
Lemma~\ref{total:lem-cubic-moment-base} gives
the bound
\[
 \dim\{([\lambda],P)\}
 \le\max\{s-3,2s-7\}\le2N-2d-3.
\]

Over this pair base, choose
$D\in\Gr(d-2,\Q^{S^c})$.
Modulo $D$, a lift $U$ is the graph of a map
$\phi:P\to\Q^{S^c}/D$ satisfying
\[
 \phi(\bfone_S)=\bfone_{S^c}\bmod D.
\]
These maps form an affine torsor of rank
$N-s-d+2$: a prescribed map on the line
$\Q\bfone_S$ extends locally to $P$.

\par
The difference of two extensions vanishes on $\Q\bfone_S$,
so these extensions form a torsor under
$\Hom(P/\Q\bfone_S,\Q^{S^c}/D)$. The first bundle has rank one
and the second has rank $N-s-d+2$. This gives the stated rank
and also proves Zariski local triviality of the choices of lifts.

There are no further conditions, since the
multiplication equations depend only on the
supported coordinates.
Grassmannian and affine bundles therefore add
only Tate twists of the cohomology of the pair base.

Now suppose $t=1$. Put
$E=\Q\bfone_S\oplus\Q^{S^c}$ and $M=N+1-s$. Then $E=H_S$ is a fixed coordinate-partition
algebra and $U\subseteq E$.
Since $E$ stabilizes $T$, the condition
$UV\subseteq T$ is automatic.

If $E\subseteq V$, the condition $U^2\subseteq V$
is automatic too. The choices are
$U\in\Gr(d-1,M-1)$ and a hyperplane $V/E$
in $T/E$. These give Grassmannian and projective
bundles over $B_S$, and hence Tate cohomology.

\par
This case is empty when $s=2$, because then $E=T$ and an
$(N-2)$-plane cannot contain $E$. For $s\ge3$, the quotient
$T/E$ has rank $s-2$, so its hyperplanes form a projective
bundle with fiber $\Pp^{s-3}$. This is the projective factor
in the preceding description.

Otherwise, set $W=V\cap E$.
It is a hyperplane in $E$, and $(U,W)$ belongs
to $X_{M,d}$ after identifying $E$ with $\Q^M$.
Conversely, every such pair extends to a flag:
the choices of $V/W$ are the complements to
the line $E/W$ in $T/W$.
They form an affine torsor of rank
$\dim(T/E)=s-2$.
Thus this stratum is an affine bundle over
$B_S\times X_{M,d}$.

The variety $B_S$ has only Tate cohomology.
Lemma~\ref{total:lem-one-hyperplane} therefore
gives the constituent bound $M-2\le N-3$.
If $d=M$, this second stratum is empty.
Combining the two projection-rank cases and
the finitely many supports proves the lemma.
\end{proof}

\begin{lemma}\label{total:lem-two-plane-moments}
Let $N\ge3$ and $2\le v\le N-1$.
The flags $\bfone\in U\subseteq V\subseteq T\subseteq\Q^N$
with \[(\dim U,\dim V,\dim T)=(2,v,N-1),\]
$U^2\subseteq V$, and $UV\subseteq T$ have the
constituent bound of
Lemma~\ref{total:lem-three-step-moments}
with base dimension $\max\{N-3,2N-7\}$. In particular, no Tate twist of $S_{12}$
occurs if $N\le8$.
\end{lemma}

\begin{proof}
Write $T=\ker\lambda$.
The product conditions imply $\lambda(U^3)=0$,
so $(U,[\lambda])$ lies in $M_N$.
Over this base, set
$K=(\operatorname{diag}(\lambda)U)^\perp$.
The moment condition gives $U^2\subseteq K$,
and $\bfone\in U$ gives $K\subseteq T$.

Stratify by $q=\dim U^2$ and
$t=\dim\operatorname{diag}(\lambda)U$.
On each stratum these spaces vary as vector
bundles, and the admissible $V$ form
$\Gr(v-q,K/U^2)$, or the empty set.
Apply the bundle formula and
Lemma~\ref{total:lem-cubic-moment-base}.
\end{proof}

\begin{proposition}\label{total:prop-521}
The profile $(5,2,1)$ contains no Tate twist
of $S_{12}$ or $S_{12,\ell}$ in compactly
supported cohomology.
\end{proposition}

\begin{proof}
Its proper dimensions are $(5,8,9)$, and its
conditions are $U^2\subseteq V$ and
$UV\subseteq T$. Thus it is $Y_{10,5}$.
Lemma~\ref{total:lem-three-step-moments}
gives $L(10,5)=7$.
\end{proof}

It remains to treat the profiles with repeated
terms. Equalities among consecutive spaces
often force a space to be an algebra, or force
the next space to be stable under that algebra.

\begin{proposition}\label{total:prop-plateaux}
For every partition $c$ of $8$ other than
$(8)$, $(7,1)$, $(6,2)$, $(5,3)$, $(5,2,1)$,
and $(4,3,1)$, the compactly supported cohomology
of $\mathcal T_c$ contains no Tate twist of
$S_{12}$ or $S_{12,\ell}$.
\end{proposition}

\begin{proof}
First consider the seven profiles $(4,4)$,
$(3,3,2)$, $(3,3,1,1)$, $(2,2,2,2)$,
$(2,2,2,1,1)$, $(2,2,1,1,1,1)$, and $(1^8)$. Here $1^r$ denotes $r$ successive parts equal
to one. In each case $F_1=F_2=U$, so
$U^2\subseteq U$ and $U$ is one of finitely
many coordinate-partition algebras.

For $(4,4)$, $(2,2,2,2)$, and $(1^8)$
there are no further choices.
For $(3,3,2)$, the final space $V$ is an
arbitrary eight-plane containing the seven-plane
$U$, with choices $\Pp^2$.
For $(3,3,1,1)$ and $(2,2,2,1,1)$, the
remaining condition is $UV\subseteq V$.
Lemma~\ref{total:lem-partition-algebras}
gives products of block Grassmannians.
For $(2,2,1,1,1,1)$, the condition is
$V^2\subseteq V$, so both spaces are partition
algebras. All seven profiles therefore have
Tate cohomology.

The five profiles $(8-r,1^r)$, with $2\le r\le6$,
have a first space followed by a hyperplane
repeated at least twice.
Lemma~\ref{total:lem-pure-hyperplane-tail}
gives Tate cohomology for these as well.

For $(4,2,2)$, the proper terms are $U,V,V$,
of dimensions $6,8,8$. The conditions reduce
to $UV\subseteq V$, which also implies
$U^2\subseteq V$.
Fix $H=\Q[U]$. By
Lemma~\ref{total:lem-generated-algebra},
the choices of $U$ generating $H$ and of
$H$-stable $V$ containing $H$ are independent
and have Tate cohomology.
There are finitely many possible $H$.

For $(3,2,2,1)$, the proper terms are
$U,V,V,W$, of dimensions $7,8,8,9$.
The conditions reduce to $UV\subseteq V$ and $V^2\subseteq W$. Again set $H=\Q[U]$. Then $H\subseteq V$,
so $h=\dim H$ is seven or eight.
For fixed $H$, omit the remaining product
equations. The choices are contained in the
incidence with $U\in\Gr(6,h-1)$, $V/H\in\Gr(8-h,10-h)$ and $W/V\in\Pp^1$. Its dimension is
\[
 6(h-7)+2(8-h)+1
 =
 \begin{cases}
 3,&h=7,\\
 7,&h=8.
 \end{cases}
\]
The actual locus has dimension at most seven,
so Lemma~\ref{lem:dimension-no-S12} applies.

Finally, $(4,2,1,1)$ and $(3,2,1,1,1)$
have proper dimensions $(6,8,9,9)$ and
$(7,8,9,9,9)$.
Apply
Lemma~\ref{total:lem-codim-two-hyperplane-tail}
with $(N,d,k)=(10,6,2)$ and $(10,7,3)$.
Both have constituent bound seven.

These groups account for all sixteen profiles
in the statement. Localization over their
finite decompositions proves the assertion.
\par
In each decomposition used here, the ranks of the multiplication
maps are fixed before taking a Grassmannian or projective bundle.
Their images and quotients are therefore vector bundles. The
bundle formulas apply on each such stratum. Localization then
shows that every simple constituent for the whole profile occurs
among those of its strata; it cannot introduce a new simple
constituent. Thus the argument excludes the twists in each
cohomological degree, as asserted.
\end{proof}

\begin{proposition}\label{total:prop-all-noncritical}
For every partition $c$ of $8$ other than
$(6,2)$, the compactly supported cohomology
of $\mathcal T_c$ contains no Tate twist
of $S_{12}$ or $S_{12,\ell}$.
\end{proposition}

\begin{proof}
For $(8)$, the only proper term is a unital
two-plane, with parameter space $\Pp^8$.
For $(7,1)$, the proper dimensions are $(3,9)$
and the only condition is $F_1^2\subseteq F_2$.
This is $X_{10,3}$, so
Lemma~\ref{total:lem-one-hyperplane} applies.

Proposition~\ref{total:prop-large-first-space}
treats $(5,3)$ and $(4,3,1)$, and
Proposition~\ref{total:prop-521} treats
$(5,2,1)$. The sixteen remaining noncritical
profiles are covered by
Proposition~\ref{total:prop-plateaux}.
These are all twenty-one partitions other
than $(6,2)$.
\end{proof}

\begin{theorem}\label{total:thm-irreducible-nonpolynomial}
Let $I_{10,17}$ be the projective parameter
variety over $\Q$ defined in the preceding
section. Then
\[
 \varepsilon_{12}\bigl(\chi_c^\ell(I_{10,17})\bigr)=56.
\]
Consequently no polynomial in $\Q[T]$ agrees
with $g_{10}(p^{17})$ for every sufficiently
large prime $p$.
\end{theorem}

\begin{proof}
The loop-rotation identity
\eqref{total:eq:epsilon-fixed} and
Proposition~\ref{total:prop:fixed-filtrations}
give
\[
 \varepsilon_{12}\bigl(\chi_c^\ell(I_{10,17})\bigr)
 =
 \sum_{c\vdash8}
 \varepsilon_{12}\bigl(\chi_c^\ell(\mathcal T_c)\bigr).
\]
By Proposition~\ref{total:prop-all-noncritical},
only $c=(6,2)$ can contribute.
Proposition~\ref{total:prop:critical-augmentation}
gives its contribution as $-B_4(1)=56$.

For sufficiently large primes,
Lemma~\ref{total:lem:projective-count} gives
$g_{10}(p^{17})=\#\mathscr I_{10,17}(\F_p)$.
If these counts agreed with a polynomial
$P(p)$, the trace criterion of
Lemma~\ref{total:lem-trace-criterion} would give
$\chi_c^\ell(I_{10,17})=P(\LL)$.
The right side is a virtual Tate class and
has $\varepsilon_{12}$-value zero, contradicting
the value $56$.
\end{proof}
\section{Lower-rank irreducible counts}
\label{total:sec-low-rank}

To pass from irreducible subrings to arbitrary subrings,
we must also consider irreducible factors of ranks less
than ten. We show that, up to colength seventeen, these
lower-rank spaces have zero $\varepsilon_{12}$-value.
This will ensure that the contribution found in rank ten
survives when we sum over all decompositions into
irreducible factors.

As before, we work with the graded fixed loci.
Most of them have dimension at most ten, which excludes
every Tate twist of $S_{12}$. Some have larger dimension
but are Grassmannian bundles over smaller bases, or are
covered by the hyperplane and moment calculations of the
preceding section. The estimates below keep track of
both the choices of the first space $U$ and the choices
of the spaces containing its square.

\begin{proposition}\label{total:low-rank-vanishing}
For $1\le n\le9$ and $0\le e\le17$, we have
\[
 \varepsilon_{12}\bigl(\chi_c^\ell(I_{n,e})\bigr)=0.
\]
For $n\le6$, the same assertion holds for every $e\ge0$.
\end{proposition}

We first record the dimension estimates used in the proof.
Write $U=F_1$, $u=\dim U$, $R=U^2$, and $q=\dim R$.
Since $\bfone\in U$, we have $U\subseteq R$.
Every term from $F_2$ onward contains $R$.
On a constant-square-rank stratum, omitting the remaining
multiplication conditions therefore gives a partial flag
bundle in $\Q^n/R$.

If the distinct dimensions in this quotient are
$d_1<\cdots<d_l$, its relative dimension is
\begin{equation}\label{total:eq-low-flag-dimension}
 \sum_{j=1}^l(d_j-d_{j-1})(n-q-d_j)
 \le\binom{n-q}{2},\qquad d_0=0.
\end{equation}
Indeed, choose the first subspace and then choose each
successive quotient subspace. The summands are the
corresponding Grassmannian dimensions.
The upper bound is the dimension of a complete flag
variety in $\Q^{n-q}$.
Further multiplication conditions define closed loci,
so these are also upper bounds for the dimensions of
the multiplicative loci.

For unital three-planes, we shall use
\begin{equation}\label{total:eq-conic-bad-locus}
 \dim\{U\subseteq\Q^n:\bfone\in U,\ \dim U=3,\
                           \dim U^2\le5\}\le n-1.
\end{equation}
This is the conic incidence argument used in the proof
of Proposition~\ref{total:prop:critical-augmentation}.
Choose three independent coordinate evaluations and
normalize them to the coordinate vertices of $\Pp^2$.
A nonzero quadratic relation through these vertices
is parametrized by $\Pp^2$.
Each of the remaining $n-3$ evaluation points lies
on its affine conic and contributes at most one
parameter. The resulting incidence covers the locus
in \eqref{total:eq-conic-bad-locus}, giving the bound
$2+(n-3)=n-1$.

We also use the Kneser estimate of
Lemma~\ref{total:lem-kneser-parameter-bound}.
For square rank at most $q$, its integers $h,d$
satisfy $\max(u,h)\le d\le q$ and $h\ge2d-q$.
For fixed $d$, the bound $\Phi_{n,u}(h,d)$
decreases with $h$. Thus we may take
$h=\max\{1,2d-q\}$ and check the finitely many
integers $u\le d\le q$.
Only two of the bounds needed below require an
additional geometric argument.

\begin{lemma}\label{total:lem-low-quadratic-kernels}
Let $U\subseteq\Q^9$ be a unital four-plane.
The loci with $\dim U^2=6$ and $\dim U^2=7$
have dimension at most eight and ten, respectively.
\end{lemma}

\begin{proof}
Choose four independent coordinate evaluations
and normalize them as in
Lemma~\ref{lem:canonical-frame}.
Four evaluation points are then the coordinate
vertices of $\Pp^3$, and the other five lie in
the affine chart where the coordinate sum is one.
Put $K=\ker(\Sym^2U\to\Q^9)$ and $a=\dim K$.
For square ranks six and seven, we have $a=4$
and $a=3$, respectively.
The kernel lies in the six-dimensional space
of quadrics through the four vertices.

If its common zero set is finite, choose
$K\in\Gr(a,6)$ and then choose the five remaining
points in that finite set.
This gives the bound $a(6-a)$, namely eight
for $a=4$ and nine for $a=3$.

Suppose next that the quadrics have a curve
in their common zero set but no common plane.
The possibilities and their incidences were
treated in Lemma~\ref{lem:quadratic-base-curves}
and Proposition~\ref{prop:higher-kernel-boundary}.
We recall how the number of additional labels
enters that calculation.

For a line or planar conic $C$, let $D_k$
be the dimension of its family through $k$
of the designated vertices, and let $m$
be the dimension of the space of quadrics
through all four vertices and $C$.
Choosing $K$ contributes $a(m-a)$ parameters.
At least $m-a$ of the five additional labels
must lie off $C$ to make $K$ the exact kernel.
Those points lie in the finite residual base;
each remaining point contributes at most one
parameter. The resulting bound is
\[
 D_k+5+(a-1)(m-a).
\]
For a line, $(D_k,m)=(4-2k,3+k)$ with
$0\le k\le2$; for a planar conic,
$(D_k,m)=(8-2k,1+k)$ with $2\le k\le3$.
Substitution gives at most eight when $a=4$
and at most nine when $a=3$.

A cubic base occurs only for $a=3$.
Its family through the four vertices has
dimension at most four, and the five additional
points give a total bound of nine.
A pair of skew lines occurs only for $a=4$.
Each line contains two of the four vertices,
so there are finitely many such pairs;
the remaining points contribute at most five
parameters.

Finally, suppose that the quadrics have a
common plane. The argument in the proof of
Proposition~\ref{total:prop:critical-augmentation}
applies with nine labels.
It forces $a=3$ and gives
$U=U_I\oplus\Q\bfone_J$, where $I,J$
are nonempty and $U_I$ is a unital
three-plane in $\Q^I$.
For each label partition, this locus is
contained in $\Gr(2,|I|-1)$.
Since $|I|\le8$, its dimension is at most
$2(|I|-3)\le10$.

Taking the maximum over these possibilities
gives the two asserted bounds.

\end{proof}

Together with the Kneser estimate, this gives
the following bounds for the square-rank loci
needed below. Each column specifies $(u,q)$.
\begin{equation}\label{total:eq-low-rank-square-bounds}
\begin{array}{c|cccccc}
 n&(4,5)&(4,6)&(4,7)&(5,6)&(5,7)&(6,7)\\\hline
 8&4&8&\text{--}&4&\text{--}&\text{--}\\
 9&5&8&10&4&8&5
\end{array}
\end{equation}
The dashes mark cases that will not be needed.
For example, when $(u,q)=(4,5)$, the Kneser
inequalities allow $(h,d)=(3,4),(4,4),(5,5)$,
whose bounds are $n-4,0,3$.
This gives four in rank eight and five in rank nine.
The other Kneser entries are obtained in the same way.
In rank eight the maxima for $(u,q)=(4,6)$
and $(5,6)$ are $\max\{8,6,6\}=8$ and
$\max\{3,4\}=4$, respectively. In rank nine, the maxima for
$(5,6)$, $(5,7)$, and $(6,7)$ are
$\max\{4,4\}=4$, $\max\{8,7,8\}=8$, and
$\max\{3,5\}=5$. The entries for the four-planes of square
ranks six and seven in rank nine use
Lemma~\ref{total:lem-low-quadratic-kernels}, rather than the
weaker Kneser estimates.

\begin{proof}[Proof of Proposition~\ref{total:low-rank-vanishing}]
We prove that every graded fixed locus under
consideration contains no Tate twist of $S_{12}$
in its individual cohomology groups, in either
realization. Equation~\eqref{total:eq:epsilon-fixed}
then gives the asserted Euler-class vanishing
for $I_{n,e}$.

In rank one, $I_{1,0}$ is a point and $I_{1,e}$
is empty for $e>0$.
For $n\ge2$, scalar reduction gives a surjection
$\cO^n/L\to k^n/k\bfone$ for every irreducible
lattice $L$. Hence its colength is at least
$n-1$, and $I_{n,e}$ is empty if $e<n-1$.

For $n\le6$, every graded profile is a closed
subvariety of a partial flag variety in
$\Q^n/\Q\bfone$. Its dimension is at most
$(n-1)(n-2)/2\le10$.
Lemma~\ref{lem:dimension-no-S12} therefore
applies for every colength.

Assume now that $7\le n\le9$ and $e\le17$.
The positive codimensions
$c_i=n-\dim F_i$, for $i\ge1$, form a partition
of $e-(n-1)$.
We call $(c_2,c_3,\ldots)$ its tail.
Since $c_1=n-u$, the tail has sum at most
$18-2n+u$. Indeed, its sum is
$e-(n-1)-(n-u)=e-2n+1+u$. The bound follows from $e\le17$.
The parts in the tail are positive and nonincreasing, and each
is at most $c_1$. Thus the lists below are lists of partitions
subject to this sum bound. Equal successive parts represent the
same subspace, so they do not add choices to the corresponding
flag variety.

Two cases can be treated uniformly.
If $F_2=\Q^n$, the only choice is the unital
space $U$, so the profile is a Grassmannian.
This includes the empty profile.
If $F_2$ is a hyperplane, every later proper
term equals that hyperplane.
Lemma~\ref{total:lem-pure-hyperplane-tail}
applies. We may therefore restrict the remaining
case analysis to $q\le\dim F_2\le n-2$.

We shall also repeatedly use the case $q=u$.
Then $U^2=U$, so $U$ is one of finitely many
coordinate-partition algebras.
If $n-u\le5$, the remaining flag lies in a
quotient of dimension at most five.
Its multiplicative locus has dimension at most
$\binom52=10$ by
\eqref{total:eq-low-flag-dimension}.

Consider first rank seven.
If $u=1$, then $U=\Q\bfone$ and the tail
has sum at most five.
A tail of length at most two gives an
unconstrained partial flag variety: products
involving $F_1$ impose only the existing
inclusions, and products of two later terms
have degree at least four, where the
filtration is already full.

After the hyperplane cases treated above,
the longer tails are
$(3,1,1)$, $(2,2,1)$, $(2,1,1)$, and
$(2,1,1,1)$.
For the first three, the only additional
condition is $F_2^2\subseteq F_4$.
They give $X_{7,4}$ or $X_{7,5}$, so
Lemma~\ref{total:lem-one-hyperplane} applies.
For $(2,1,1,1)$, put $A=F_2$ and
$T=F_3=F_4=F_5$.
The conditions are $A^2\subseteq T$ and
$AT\subseteq T$.
This is the incidence of
Lemma~\ref{total:lem-pure-hyperplane-tail}
with $(N,d,r)=(7,5,2)$.

Suppose $u=2$.
Writing $U=\langle\bfone,x\rangle$ gives
$U^2=\langle\bfone,x,x^2\rangle$, so
$q=2$ or $3$.
The case $q=2$ was covered by the finite-algebra
observation. For $q=3$, the $U$-base is
$\Pp^5$ with finitely many algebra points removed.
The quotient $\Q^7/R$ has dimension four.
Its complete flag variety has dimension six,
while every proper partial flag variety has
dimension at most five.

A complete flag in this quotient requires
tail codimensions $3,2,1$.
Their sum exhausts the tail budget of six,
so the only possible eleven-dimensional
ambient incidence has profile
$c=(5,3,2,1)$, at colength seventeen.
Its base is geometrically irreducible of
dimension five and its flag fiber is
geometrically irreducible of dimension six. Here the base is the complement of finitely many points in
$\Pp^5$, namely the unital two-planes which are already algebras.
On the square-rank-three locus, $R$ is a rank-three vector
subbundle. The incidence is the complete flag bundle of its
rank-four quotient. This bundle is Zariski locally trivial with
irreducible fiber, so its total space is geometrically
irreducible and has dimension $5+6=11$.

The condition $UF_2\subseteq F_3$ is a proper
closed condition on this incidence.
To see this, choose distinct rational numbers
$x_1,\ldots,x_7$ and put $x=(x_1,\ldots,x_7)$.
The Vandermonde determinant shows that
$\bfone,x,\ldots,x^6$ are independent.
Take
\begin{equation}\label{revseven:eq-exceptional-profile}
 \begin{aligned}
 U&=\langle\bfone,x\rangle,\\
 F_2&=\langle\bfone,x,x^2,x^3\rangle,\\
 F_3&=\langle\bfone,x,x^2,x^3,x^5\rangle,
 \end{aligned}
\end{equation}
and extend $F_3$ to any six-plane $F_4$.
This is a flag in the ambient incidence,
but $x^4\in UF_2$ does not belong to $F_3$.
Thus the multiplicative locus is contained
in a proper closed subset of an irreducible
eleven-dimensional variety, and has dimension
at most ten.
Every other profile with $u=2,q=3$ already
has ambient dimension at most $5+5=10$.

For $u\ge3$, the cases $q=u$ have been treated.
The remaining pairs are $(u,q)=(3,4),(3,5)$,
and $(4,5)$.
For the first two, \eqref{total:eq-conic-bad-locus}
bounds the $U$-base by six; the extension flags
have dimensions at most three and one,
respectively.
For $(4,5)$, the Kneser bound is three and
the extension flag has dimension at most one.
All these loci have dimension at most nine.
This completes rank seven.

Now take rank eight.
For $u\ge4$, the cases $q=u$ again have
dimension at most ten.
The remaining pairs are $(4,5),(4,6),(5,6)$.
The bounds in
\eqref{total:eq-low-rank-square-bounds},
together with
\eqref{total:eq-low-flag-dimension},
give total dimensions at most seven, nine,
and five, respectively.

Let $u=3$.
The tail has sum at most five.
For the one-term tail $(2)$, the choices
of $F_2$ are Grassmannian bundles over
square-rank strata in $\Gr(2,7)$.
Each base has dimension at most ten, so
Lemma~\ref{revprelim:relative-hodgelevel}
applies.
The tail $(2,1)$ gives $Y_{8,3}$, with
constituent bound seven by
Lemma~\ref{total:lem-three-step-moments}.
For $(2,2)$, the equation $UF_2\subseteq F_2$
allows us to apply
Lemma~\ref{total:lem-generated-algebra}.
The tails $(2,1,1)$ and $(2,1,1,1)$ are
covered by
Lemma~\ref{total:lem-codim-two-hyperplane-tail},
with bound five.

The remaining tail beginning with two is
$(2,2,1)$.
Its proper terms are $U,V,V,T$, of dimensions
$3,6,6,7$, and $UV\subseteq V$.
Put $H=\Q[U]$.
Then $H\subseteq V$, and there are finitely
many possible $H$.
For fixed $h=\dim H$, with $3\le h\le6$,
omit the remaining product conditions.
Choosing a unital three-plane in $H$,
a six-plane containing $H$, and then a
hyperplane containing that six-plane gives
the dimension bound
$2(h-3)+2(6-h)+1=7$.

If the tail begins with at least three,
then $\dim F_2\le5$ and $q\le5$.
The case $q=3$ is a finite-algebra case.
For $q=4$, the Kneser estimate bounds the
$U$-base by five.
The tail budget permits at most one further
distinct space after $F_2$, and
\eqref{total:eq-low-flag-dimension}
bounds the extension choices by five. In greater detail, a tail beginning with at least three and having
sum at most five is one of $(3)$, $(3,1)$, $(3,1,1)$,
$(3,2)$, $(4)$, $(4,1)$, and $(5)$.
When $q=4$, the last case is empty, since it would require
$R\subseteq F_2$ with $\dim F_2=3$.
In the rank-four quotient, the largest remaining flag has
subspace dimensions $(1,3)$ or $(1,2)$, both of dimension five.
This gives the stated bound.

For $q=5$, the conic estimate bounds the
base by seven. Here $F_2=R$, and the remaining
choices have dimension at most two.
Thus these loci have dimensions at most ten
and nine.

If $u=2$, the tail has sum at most four.
The square rank is two or three.
The rank-two locus consists of finitely many
partition algebras, and its complement in
$\Pp^6$ has Tate cohomology by localization.
Consequently, tails of length one give
Grassmannian bundles with Tate cohomology.
After the hyperplane cases, the longer tails
are $(2,1),(3,1),(2,2)$, and $(2,1,1)$.
Lemma~\ref{total:lem-two-plane-moments}
treats the first two, with bound nine.
Lemma~\ref{total:lem-generated-algebra}
treats $(2,2)$, and
Lemma~\ref{total:lem-codim-two-hyperplane-tail}
treats $(2,1,1)$.

Finally, if $u=1$, the tail has sum at most
three. Outside the hyperplane cases it has
length at most two.
As in rank seven, all remaining product
conditions are automatic, so the varieties
are partial flag varieties.
This completes rank eight.

It remains to consider rank nine.
For $u\ge5$, the finite-algebra cases have
already been treated.
The remaining pairs are $(5,6),(5,7),(6,7)$.
Adding the complete-flag dimensions
$\binom{9-q}{2}$ to the bounds in
\eqref{total:eq-low-rank-square-bounds}
gives total dimensions seven, nine, and six.

For $u=4$, the tail has sum at most four.
Outside the hyperplane cases, the possible
profiles are
\[
 (5,2),\ (5,3),\ (5,4),\ (5,2,1),\
 (5,3,1),\ (5,2,2),\ (5,2,1,1).
\]
For a second space of dimension $v$, its
choices over a square-rank-$q$ base have
dimension $(v-q)(9-v)$.
Using the bounds above, the three two-step
profiles have dimensions at most ten, eight,
and five, respectively.
Repeating the second space, as in $(5,2,2)$,
adds no parameter; the extra product
conditions define a closed locus in the
same dimension-ten incidence.
For $(5,3,1)$, a hyperplane containing
the six-plane $F_2$ adds two parameters
to the dimension-eight incidence.
Thus this profile also has dimension at
most ten.

The profile $(5,2,1)$ is $Y_{9,4}$ and
has constituent bound seven by
Lemma~\ref{total:lem-three-step-moments}.
The profile $(5,2,1,1)$ has proper dimensions
$(4,7,8,8)$ and is covered by
Lemma~\ref{total:lem-codim-two-hyperplane-tail},
with bound six.

For $u=3$, the remaining profiles are
$(6,2),(6,3)$, and $(6,2,1)$.
To treat the first two, put
$G=\Gr(2,8)$ and let $D\subseteq G$ be the
closed locus with $\dim U^2\le5$.
By \eqref{total:eq-conic-bad-locus},
$\dim D\le8$.
The Grassmannian $G$ has Tate cohomology,
so localization excludes every Tate twist
of $S_{12}$ from the cohomology of
$G\setminus D$, the square-rank-six locus.
The lower-square-rank strata lie in $D$
and have dimension at most eight. We stratify $D$ by the exact value of the square rank before
forming these bundles. On each stratum, the image of the
multiplication map is a vector subbundle, so the quotient by
this image is a vector bundle. Its Grassmannian parametrizes
precisely the second spaces containing $U^2$. These are two-step
profiles, so there are no further multiplication conditions to
cut down these Grassmannian bundles.

Over each of these strata, the second-space
choices are Grassmannian bundles.
The bundle formula therefore gives the
required exclusion for both two-step profiles.
The third profile is $Y_{9,3}$, with
constituent bound nine.

For $u=2$, the only remaining profile is
$(7,2)$.
Its $U$-base is $\Pp^7$, with square rank
two at finitely many partition algebras
and square rank three on their complement.
Both strata have Tate cohomology, and the
second-space choices are Grassmannian bundles.
For $u=1$, the tail has sum at most one,
so the profile was already treated among
the Grassmannian and hyperplane cases.

This exhausts the profiles in ranks seven,
eight, and nine.
The dimension criterion and the cited bundle
and incidence lemmas exclude every Tate twist
of $S_{12}$ from their cohomology.
Applying \eqref{total:eq:epsilon-fixed}
proves the proposition.
\end{proof}

\section{Ordinary total counts}
\label{total:sec:ordinary}

An arbitrary subring decomposes uniquely into
irreducible subrings supported on disjoint
sets of coordinates.
We express this decomposition as an identity
of compactly supported Euler classes.
The preceding lower-rank vanishing result
will then remove the contributions from
proper decompositions in rank ten and
colength seventeen.

One further input is needed.
The known formulas for indices up to $p^8$
show that the corresponding Euler classes
are virtual Tate.
Since two factors of colength at least nine
would already have total colength at least
eighteen, every decomposition at colength
seventeen has at most one factor outside
this range. This is what allows us to use
the Tate-twist identity for $\varepsilon_{12}$.

We work in $K_\ell$ and write
$\mathsf F_{n,e}=\chi_c^\ell(Q_{n,e})$ and
$\mathsf G_{n,e}=\chi_c^\ell(I_{n,e})$, where
$Q_{n,e}=(\mathscr Q_{n,e,\Q})_{\mathrm{red}}$.
Thus $Q_{n,e}$ parametrizes all unital
equal-characteristic subalgebras, while
$I_{n,e}$ imposes scalar reduction.
Put $a_n(e)=\varepsilon_{12}(\mathsf G_{n,e})$.
Recall from \eqref{eq:epsilon-L-1} that
\begin{equation}\label{total:eq:Tate-factor}
 \varepsilon_{12}\bigl(P(\LL)W\bigr)
 =P(1)\varepsilon_{12}(W)
\end{equation}
for every Laurent polynomial $P$ and
$W\in K_\ell$.

Let $\Pi_n$ denote the set of partitions of
the labelled set $\{1,\ldots,n\}$.

\begin{proposition}\label{total:prop:partition-identity}
For $n\ge1$ and $e\ge0$,
\begin{equation}\label{total:eq:partition-count}
 f_n(p^e)=
 \sum_{\pi\in\Pi_n}
 \ \sum_{\substack{e_B\ge0\ (B\in\pi)\\
                         \sum_Be_B=e}}
       \prod_{B\in\pi}g_{|B|}(p^{e_B}).
\end{equation}
For every sufficiently large prime $p$,
\begin{equation}\label{total:eq:ordinary-point-count}
 f_n(p^e)=\#\mathscr Q_{n,e}(\F_p).
\end{equation}
The corresponding identity in $K_\ell$ is
\begin{equation}\label{total:eq:partition-representations}
 \mathsf F_{n,e}=
 \sum_{\pi\in\Pi_n}
 \ \sum_{\substack{e_B\ge0\ (B\in\pi)\\
                         \sum_Be_B=e}}
       \bigotimes_{B\in\pi}\mathsf G_{|B|,e_B}.
\end{equation}
\end{proposition}

\begin{proof}
The decomposition over $\Z_p$ is Liu's
irreducible decomposition
\cite[Theorem~3.4]{Liu}; see also
\cite[Theorem~2.6]{AKKM}.
We explain why the same decomposition works
over $k[[t]]$.

Let $\cO$ be either valuation ring, with residue field $k$ and uniformizer
$\varpi$, and let $R\subseteq\cO^n$ be a unital subalgebra of finite colength.
Reducing coordinates modulo $\varpi$ carries $R$ to a $k$-subalgebra
$\overline R\subseteq k^n$, which contains $\bfone$ because $R$ does.

The subalgebras of $k^n$ which arise in this way have a very restricted shape. As
a subring of a product of copies of $k$, the algebra $\overline R$ is reduced, and
since it is finite-dimensional over $k$ it is a product of finite field extensions
of $k$. Projection to a single coordinate is a $k$-algebra homomorphism to $k$,
hence injective on each of these factors, so that each factor is $k$ itself. It
follows that $\overline R$ consists precisely of the vectors which are constant on
the blocks of a partition $\pi$ of the set $\{1,\ldots,n\}$; such an algebra is
called a coordinate-partition algebra.

The partition is determined by $\overline R$, since two indices $i$ and $j$ lie in
the same block exactly when $x_i=x_j$ for every $x\in\overline R$. This is the
precise sense in which the blocks record which coordinates agree on all of
$\overline R$, and it is the uniqueness asserted in
\cite[Lemma~2.7]{MirandolaZemor2015}. The irreducible case, in which
$\overline R=k\bfone$, is the partition with a single block.

Choose $b$ with $\varpi^b\cO^n\subseteq R$.
The reduction map
$R/\varpi^b\cO^n\to\overline R$
has nilpotent kernel. Its kernel consists of the classes of elements of
$R\cap\varpi\cO^n$. A product of $b$ such elements lies in
$\varpi^b\cO^n$, so the $b$th power of this kernel is zero.
This is the nilpotence needed for the idempotent-lifting
statement.

Each block indicator therefore lifts uniquely
to an idempotent, by
\cite[Tag~00J9]{StacksProject}.
In the ambient ring
$(\cO/\varpi^b)^n$, this lift is the
constant block indicator.
Since $R$ contains $\varpi^b\cO^n$,
the indicator $\bfone_B$ itself belongs to $R$.

We find that $R$ decomposes as a product
$R=\prod_{B\in\pi}R_B$ of subalgebras $R_B\subseteq\cO^B$, one for each block $B$,
and correspondingly the quotient splits as a direct sum,
$\cO^n/R\simeq\bigoplus_{B\in\pi}\cO^B/R_B$. Each factor has scalar reduction, and the
colengths add. Conversely, the partition
and its irreducible factors recover $R$. The factor $R_B$ is $\bfone_BR$, viewed on the coordinates in
$B$; its identity is $\bfone_B$. The labels determine its
embedding in $\cO^n$. Thus no ordering of the blocks is chosen,
and no extra factorial occurs in the partition formula.

Counting proves
\eqref{total:eq:partition-count} over $\Z_p$,
using the integral--$p$-adic correspondence,
and gives the same formula over $\F_p[[t]]$.

For fixed $n,e$, there are finitely many
partitions and colength assignments.
Lemma~\ref{total:lem:projective-count}
identifies the mixed- and equal-characteristic
irreducible counts in every term outside
a finite set of primes.
Excluding the union of these finite sets
identifies the total counts as well.
The equal-characteristic total is
$\#\mathscr Q_{n,e}(\F_p)$, proving
\eqref{total:eq:ordinary-point-count}.

Finally, spread the finitely many varieties
in \eqref{total:eq:partition-representations}
over a common $\Z[1/N]$.
After enlarging $N$, their Euler-class
Frobenius traces agree with their point
counts at every prime outside $N\ell$.
The trace of a tensor product is the
product of the traces.
The equal-characteristic partition formula
therefore equates the traces of the two
sides of
\eqref{total:eq:partition-representations}.
Lemma~\ref{total:lem-trace-criterion}
gives the identity in $K_\ell$.

This last argument requires the equality of counts over the
finite fields for all sufficiently large primes. It does not
require an isomorphism between the parameter schemes for
families over arbitrary base schemes. The resulting identity
is an identity of virtual Galois representations, which is the
form used below.
\end{proof}

\begin{lemma}\label{total:lem:small-indices-Tate}
For every $n\ge1$ and $0\le e\le8$, the
classes $\mathsf F_{n,e}$ and
$\mathsf G_{n,e}$ are virtual Tate.
In particular, $a_n(e)=0$ in this range.
\end{lemma}

\begin{proof}
For fixed $n$, the formulas in
\cite[Proposition~1.2 and Theorem~1.3]{AKKM}
give a polynomial $P_{n,e}$ satisfying
$f_n(p^e)=P_{n,e}(p)$ for $0\le e\le8$.
By \eqref{total:eq:ordinary-point-count}
and the trace criterion,
$\mathsf F_{n,e}=P_{n,e}(\LL)$.

We recover $\mathsf G_{n,e}$ by induction
on $n$. In rank one, the only nonempty
space is a point at colength zero.
For larger $n$, isolate the one-block term
$\mathsf G_{n,e}$ in
\eqref{total:eq:partition-representations}.
Every other term is a tensor product of
irreducible classes of smaller ranks and
colengths at most eight.
These are virtual Tate by induction.
Subtracting them from $\mathsf F_{n,e}$
proves the assertion for $\mathsf G_{n,e}$.
The final claim follows because
$\varepsilon_{12}$ vanishes on virtual
Tate classes.

Only the Euler classes are asserted to be virtual Tate here.
Contributions of non-Tate constituents in different
cohomological degrees could cancel in an Euler class; the
polynomial point-count formulas alone do not exclude this.
The induction and the final argument use the virtual classes
throughout.

\end{proof}

\begin{proof}[Proof of Theorem~\ref{thm:total-main}]
Part~\textup{(i)} is
Theorem~\ref{total:thm-irreducible-nonpolynomial},
which gives $a_{10}(17)=56$.

Apply \eqref{total:eq:partition-representations}
with $(n,e)=(10,17)$.
In a proper-partition term, every block has
rank at most nine.
If all its colengths are at most eight,
the term is virtual Tate by
Lemma~\ref{total:lem:small-indices-Tate}
and has zero $\varepsilon_{12}$-value.

Otherwise, exactly one factor has colength
at least nine. The product of all the other
factors is a virtual Tate class $P(\LL)$.
The remaining factor has rank at most nine
and colength at most seventeen, so its
$\varepsilon_{12}$-value is zero by
Proposition~\ref{total:low-rank-vanishing}.
Equation~\eqref{total:eq:Tate-factor}
therefore makes the whole term vanish
under $\varepsilon_{12}$.

The restriction to colength seventeen is used at this step:
it leaves at most one factor whose Euler class is not known to
be virtual Tate. Therefore the other factors may be collected
into the single polynomial $P(\LL)$ before applying
\eqref{total:eq:Tate-factor}. The argument does not require
$\varepsilon_{12}$ to preserve arbitrary products.

Only the one-block term remains, giving
\begin{equation}\label{total:eq:ordinary-total-56}
 \varepsilon_{12}(\mathsf F_{10,17})
 =\varepsilon_{12}(\mathsf G_{10,17})
 =a_{10}(17)=56.
\end{equation}

Suppose that a polynomial $P\in\Q[T]$
satisfies $f_{10}(p^{17})=P(p)$ for every
sufficiently large prime $p$.
By \eqref{total:eq:ordinary-point-count}
and Lemma~\ref{total:lem-trace-criterion},
we would have
$\mathsf F_{10,17}=P(\LL)$.
Its $\varepsilon_{12}$-value would then
be zero, contradicting
\eqref{total:eq:ordinary-total-56}.
This proves part~\textup{(ii)}.
\end{proof}

\bibliographystyle{amsplain}
\bibliography{references}

\end{document}